\documentclass[11pt,a4paper]{amsart}
\usepackage[T1]{fontenc}
\usepackage{lmodern,cite}
\usepackage[margin=1in]{geometry}
\ifdefined\pdfglyphtounicode
  \InputIfFileExists{glyphtounicode-cmex.tex}{}{}
\fi
\usepackage{amsmath,amssymb,mathtools}

\usepackage[expansion=false]{microtype}
\usepackage{needspace,etoolbox}
\usepackage[hidelinks]{hyperref}
\hypersetup{
  pdftitle={Totally geodesic hypersurfaces and paths of positively curved metrics},
  pdfauthor={Kefeng Liu, Ziran Liu, Shing-Tung Yau}
}
\allowdisplaybreaks[2]
\numberwithin{equation}{section}
\newtheorem{theorem}{Theorem}[section]
\newtheorem{proposition}[theorem]{Proposition}
\newtheorem{corollary}[theorem]{Corollary}
\newtheorem{lemma}[theorem]{Lemma}
\theoremstyle{definition}
\newtheorem{remark}[theorem]{Remark}
\newtheorem{example}[theorem]{Example}
\BeforeBeginEnvironment{theorem}{\Needspace{8\baselineskip}}
\BeforeBeginEnvironment{proposition}{\Needspace{8\baselineskip}}
\BeforeBeginEnvironment{corollary}{\Needspace{8\baselineskip}}
\BeforeBeginEnvironment{lemma}{\Needspace{8\baselineskip}}
\BeforeBeginEnvironment{example}{\Needspace{8\baselineskip}}
\BeforeBeginEnvironment{remark}{\Needspace{8\baselineskip}}
\newcommand{\R}{\mathbb R}
\newcommand{\Z}{\mathbb Z}
\newcommand{\II}{\mathrm{II}}
\newcommand{\cR}{\mathcal R}
\newcommand{\Ric}{\operatorname{Ric}}
\newcommand{\Hess}{\operatorname{Hess}}
\newcommand{\tr}{\operatorname{tr}}
\newcommand{\dist}{\operatorname{dist}}
\newcommand{\RP}{\mathbb{RP}}
\newcommand{\CP}{\mathbb{CP}}
\newcommand{\Diff}{\operatorname{Diff}}

\title[Totally geodesic hypersurfaces]{Totally geodesic hypersurfaces and paths of positively curved metrics}

\author{Kefeng Liu}
\address[K. Liu]
{Mathematical Sciences Research Center,\newline Chongqing University of Technology, Chongqing 400054, China}
\email{kefengliu@cqut.edu.cn}

\author{Ziran Liu}
\address[Z. Liu]
{Shanghai Institute for Mathematics and Interdisciplinary Sciences (SIMIS), Shanghai, 200433, China}
\address[Z. Liu]
{Research Institute of Intelligent Complex Systems, Fudan University, Shanghai, 200433, China}
\email{zliu@simis.cn}

\author{Shing-Tung Yau}
\address[S.-T. Yau]
{Yau Mathematical Sciences Center, Tsinghua University, Beijing, 100084, China}
\email{styau@mail.tsinghua.edu.cn}

\date{}
\begin{document}
\begin{abstract}
A closed connected Riemannian manifold $(M^m,g)$, $m\ge2$, admits
an isometric totally geodesic hypersurface embedding in a complete
manifold of positive sectional curvature without boundary if and
only if it has a connected cover of degree $1$ or $2$ diffeomorphic
to $S^m$ on which the lifted metric can be joined to a round metric
through positively curved metrics. For $n\ge6$, the homotopy sphere
$D^n\cup_\varphi(-D^n)$ admits a positively curved metric with a
closed embedded totally geodesic hypersurface if and only if the
unit round metric $q$ on $S^{n-1}$ can be joined to $\varphi^*q$
through positively curved metrics. If $[\varphi]\ne0$ in $\Theta_n$,
every such path contains a metric with global pinching ratio at
most $1/4-\epsilon_n$, where $\epsilon_n>0$ depends only on $n$.
In the space of positively curved metrics on $S^6$ with global
pinching ratio greater than $1/4-\epsilon_7$, exactly $28$ path
components contain round metrics.
\end{abstract}
\maketitle

\section{Introduction}

Let $(M^m,g)$ be a closed connected Riemannian manifold, $m\ge2$,
with positive sectional curvature. We ask when $(M,g)$ admits an
isometric totally geodesic embedding as a hypersurface in a complete
connected manifold of positive sectional curvature. There is no
local obstruction: on a sufficiently small neighborhood of
$M\times\{0\}$, the metric
\[
                       dt^2+\cos^2t\,g
\]
has positive sectional curvature and makes the middle slice totally
geodesic. The requirement that the ambient manifold be complete
is therefore essential. We consider two questions:
\begin{enumerate}
\item Which positively curved metrics on $M$ admit such a complete
realization?
\item Which smooth homotopy spheres admit a positively curved metric
with a closed totally geodesic hypersurface, and how does their
smooth structure constrain deformations of the induced metric?
\end{enumerate}

The topology of the ambient manifold is subject to strong restrictions.
Frankel's intersection theorem \cite[Theorem~1]{Frankel} implies that
two closed totally geodesic hypersurfaces in a complete connected
positively curved manifold cannot be disjoint. Wu
\cite[Theorem~4]{Wu} proved a topological sphere theorem for a
compact simply connected manifold with nonnegative sectional
curvature that is positively curved near an orientable closed totally
geodesic hypersurface. Cutting along the hypersurface gives compact
manifolds with convex boundary, which we call caps. Under these
curvature assumptions, Wu's convex-boundary theorem identifies
each cap with a standard disk \cite[Theorem~2]{Wu}. The distance
to the boundary and the smoothing theorem of Greene and Wu
\cite{GreeneWu} provide the basic convexity argument.

Let $\cR^{\sec>0}(M)$ denote the space of smooth Riemannian metrics
on $M$ with positive sectional curvature, equipped with the
$C^\infty$ topology. All paths of metrics are continuous in this
topology. We write $h_0\leadsto h_1$ when two metrics can be joined
by such a path in the specified space, and we denote the unit round
metric on a standard sphere by $q$. A hypersurface is \emph{two-sided}
if its normal line bundle is trivial, and \emph{one-sided} otherwise.
We also use the notion of strongly positive curvature, studied
systematically by Bettiol and Mendes \cite{BM}:
a metric has \emph{strongly positive curvature} if, at each point,
one can add a four-form to its curvature operator to obtain a positive
definite operator on two-vectors. Replacing positive definiteness by
positive semidefiniteness defines strongly nonnegative curvature.

\begin{theorem}\label{thm:realization}
Let $(M^m,g)$, $m\ge2$, be a closed connected Riemannian manifold.
The following conditions are equivalent.
\begin{enumerate}
\item There exist a complete connected Riemannian manifold
$(N^{m+1},G)$ without boundary, with $\sec_G>0$, and an isometric
totally geodesic embedding
\[
                         (M,g)\hookrightarrow(N,G).
\]
\item There is a connected covering $\pi:\widetilde M\to M$ of
degree $d\in\{1,2\}$ such that $\widetilde M$ is diffeomorphic to
$S^m$ and there is a path
\[
 g_t\in\cR^{\sec>0}(\widetilde M),\qquad 0\le t\le1,
\]
with $g_0=\pi^*g$ and $g_1$ a round metric.
\end{enumerate}
Moreover, if $d=1$, the manifold $N$ can be chosen diffeomorphic to
$S^{m+1}$, with $M$ embedded as a two-sided hypersurface.

If $d=2$, let $\tau$ be the nonidentity deck transformation.
Append a path of constant rescalings so that the round endpoint
$g_1$ has sectional curvature $1$, and choose an isometry
$b:(S^m,q)\to(\widetilde M,g_1)$. Then $N$ can be chosen to be
\[
 N_b=D^{m+1}/\bigl(x\sim b^{-1}\tau b(x),\ x\in\partial D^{m+1}\bigr),
\]
with a metric $G$ for which
$j(\pi b(x))=[x]$ is a one-sided isometric totally geodesic
embedding of $(M,g)$.

The equivalence and these choices of $N$ remain valid if $G$ in
\textup{(i)} and every $g_t$ in \textup{(ii)} are required to have
strongly positive curvature.
\end{theorem}

For a simply connected $M$, the covering in \textup{(ii)} has degree
$1$. Thus $M$ must be diffeomorphic to $S^m$, and its given metric
must be deformable to a round metric through positively curved
metrics. In particular, a smooth homotopy $7$-sphere admits some
metric with such an embedding in dimension $8$ if and only if its
Eells--Kuiper invariant vanishes
(Corollary~\ref{cor:seven-hypersurface}). The smooth structure of
the ambient manifold is described by the next result.

To determine the smooth structure, one must also keep track of the
boundary parametrizations of these caps. Even when both caps are
diffeomorphic to disks, their union need not be diffeomorphic to the
standard sphere. In dimensions at least $6$, the obstruction is the
class of the gluing diffeomorphism in the group of homotopy spheres
\cite{Cerf,KM}. Choi, Kim, and Park \cite{CKP} state a smooth
strengthening of Wu's theorem; the smooth conclusion also appears
as a question in \cite[after Theorem~5.7]{RodriguezVazquez}.
We express the compatibility of the two disk parametrizations as a
condition on paths of positively curved metrics. The relation to the
smooth pair assertion in \cite{CKP} is discussed in
Section~\ref{sec:realization}.

Let $\Diff^+(S^{n-1})$ be the group of orientation-preserving smooth
diffeomorphisms of $S^{n-1}$, and let $\pi_0\Diff^+(S^{n-1})$ be
its group of isotopy classes. We write $\Theta_n$ for the group of
oriented diffeomorphism classes of smooth homotopy $n$-spheres,
with connected sum as the group operation. For $n\ge6$, gluing two
disks gives the standard isomorphism \cite{Cerf,KM}
\[
 \pi_0\Diff^+(S^{n-1})\longrightarrow\Theta_n,
 \qquad [\varphi]\longmapsto[\Sigma_\varphi],
 \qquad \Sigma_\varphi=D^n\cup_\varphi(-D^n).
\]
Here $-D^n$ has the opposite orientation, and a boundary point $x$
of the first disk is identified with $\varphi(x)$ on the second.
The image of the disk boundaries is a distinguished embedded copy
of $S^{n-1}$ in $\Sigma_\varphi$.

Using this isomorphism, define
\begin{equation}\label{eq:stabilizer}
 E_n=\{[\varphi]\in\Theta_n:
 q\leadsto\varphi^*q\text{ in }\cR^{\sec>0}(S^{n-1})\}.
\end{equation}
An isotopy of $\varphi$ gives a path of round pullback metrics,
so the definition depends only on its isotopy class.

\begin{theorem}\label{thm:clutch}
Let $n\ge6$ and $\varphi\in\Diff^+(S^{n-1})$. The following
conditions are equivalent.
\begin{enumerate}
\item $[\varphi]\in E_n$.
\item $\Sigma_\varphi$ admits a metric of positive sectional curvature
with a closed connected embedded totally geodesic hypersurface.
\item $\Sigma_\varphi$ admits a metric of positive sectional curvature
for which the common boundary of the two disks is totally geodesic
and isometric to $(S^{n-1},q)$.
\end{enumerate}
The equivalence also holds if condition \textup{(ii)} is replaced
by the existence of a nonnegatively curved metric and a hypersurface
satisfying the hypotheses of Corollary~\ref{cor:original-pair}.
\end{theorem}

Pullback of metrics induces an action of $\Theta_n$ on the set of
path components of $\cR^{\sec>0}(S^{n-1})$. Let $\mathcal C_q$
denote the component containing $q$. By definition, $E_n$ consists
of the classes whose pullback maps preserve $\mathcal C_q$; in other
words, $E_n$ is its stabilizer. It follows that $E_n$ is a subgroup
and that the components containing a round metric are indexed by
$\Theta_n/E_n$ (Corollary~\ref{cor:stabilizer}). Consequently, the
assertion that every complete simply connected positively curved
$n$-manifold without boundary with a closed totally geodesic
hypersurface is
diffeomorphic, together with that hypersurface, to
$(S^n,S^{n-1})$ is equivalent to $E_n=\{0\}$.

A prescribed one-sided embedding also depends on the boundary
parametrization. Let $n\ge6$. For a connected double cover
$\pi:\widetilde M\to M^{n-1}$ and a fixed diffeomorphism
$b:S^{n-1}\to\widetilde M$, Proposition~\ref{prop:marked-double-cover}
characterizes realization in the corresponding disk quotient by
\[
                         q\leadsto b^*\pi^*g.
\]
Once one marking works, changing it by
$\varphi\in\Diff^+(S^{n-1})$ preserves this property precisely
when $[\varphi]\in E_n$.
The round projective case is treated in
Proposition~\ref{thm:projective}, which also computes the smooth
class of the universal cover. If the parametrization of that
hypersurface is allowed to vary, diffeomorphisms commuting with
the antipodal map enter the criterion.

The path condition in \eqref{eq:stabilizer} has a quantitative
version. For a positively curved metric $g$ on a closed manifold,
let
\[
 p(g)=\frac{\min\sec_g}{\max\sec_g},
\]
where both extrema are taken over all points and tangent two-planes.
This is the \emph{global pinching ratio}. For $a=[\varphi]\in\Theta_n$,
define
\begin{equation}\label{eq:width}
 w_n(a)=\sup_{\gamma}\min_{0\le t\le1}p(\gamma_t),
\end{equation}
where the supremum is over all paths in
$\cR^{\sec>0}(S^{n-1})$ from $q$ to $\varphi^*q$. We set
$w_n(a)=0$ if there is no such path. Thus $w_n(a)$ is the best
global pinching ratio that can be maintained along a path with
these endpoints. It is independent of the representative
$\varphi$ and of the choice of round metric.

One has $w_n(0)=1$, and $w_n(a)>0$ if and only if $a\in E_n$.
Moreover,
\[
 w_n(-a)=w_n(a),\qquad
 w_n(a+b)\ge\min\{w_n(a),w_n(b)\}.
\]
Hence, for $0\le\delta<1$, the sets
$E_n(\delta)=\{a\in\Theta_n:w_n(a)>\delta\}$ form a decreasing
family of subgroups (Proposition~\ref{prop:width-laws}).

\begin{theorem}\label{thm:width}
For every $n\ge6$, there is a constant $\epsilon_n>0$, depending
only on $n$, such that
\[
 w_n(a)\le\tfrac14-\epsilon_n
 \qquad\text{for every }a\in\Theta_n\setminus\{0\}.
\]
\end{theorem}

The proof gives a statement about all path components in this
pinching range. For $n\ge6$, use the same constant $\epsilon_n$ and set
\[
 \begin{aligned}
 \mathcal P_n&=\bigl\{g\in\cR^{\sec>0}(S^{n-1}):
                         p(g)>\tfrac14-\epsilon_n\bigr\},\\
 \mathcal Q_n&=\bigl\{h\in\cR^{\sec>0}(S^{n-1}):\sec_h\equiv1\bigr\}.
 \end{aligned}
\]

\begin{corollary}\label{cor:pinched-components}
Let $n\ge6$. The constant $\epsilon_n$ in Theorem~\ref{thm:width}
can be chosen so that the following assertions hold.
\begin{enumerate}
\item The pullback action of $\Theta_n$ on $\pi_0\mathcal P_n$ is free.
\item Exactly $|\Theta_n|$ path components of $\mathcal P_n$ contain
a round metric. In particular, $\mathcal P_7$ has at least $28$
path components, exactly $28$ of which contain round metrics.
\item Let $g\in\cR^{\sec>0}(S^{n-1})$ and
$\varphi\in\Diff^+(S^{n-1})$ with $[\varphi]\ne0$. Every path
$\gamma$ in $\cR^{\sec>0}(S^{n-1})$ from $g$ to $\varphi^*g$
satisfies
\[
                  \min_{0\le t\le1}p(\gamma_t)
                         \le\tfrac14-\epsilon_n.
\]
\end{enumerate}
\end{corollary}

The same Ricci-flow argument makes the realization criterion
topological for metrics sufficiently close to global quarter pinching.

\begin{corollary}\label{thm:pin-realization}
For every $m\ge4$, there is a constant $\eta_m\in(0,1/8)$ with
the following property. Let $(M^m,g)$ be a closed connected
positively curved Riemannian manifold with
\[
                         p(g)>\tfrac14-\eta_m.
\]
Then the following conditions are equivalent.
\begin{enumerate}
\item $(M,g)$ admits an isometric totally geodesic embedding as a
hypersurface in a complete connected positively curved manifold
without boundary.
\item The universal cover of $M$ is a homotopy sphere and
$|\pi_1(M)|\le2$.
\end{enumerate}
The ambient manifold and the embedded hypersurface can be chosen
diffeomorphic as a pair to $(S^{m+1},S^m)$ if $\pi_1(M)=0$,
and to $(\RP^{m+1},\RP^m)$ if $|\pi_1(M)|=2$.
\end{corollary}

The proof adapts the compactness argument of Petersen and Tao
\cite{PT} for almost quarter-pinched manifolds.
The injectivity-radius estimate of Petrunin and Tuschmann
\cite{PetruninTuschmann} and the Ricci-flow theorems of Brendle and
Schoen \cite{BSweak,BS} give a dimension-dependent neighborhood of
the quarter-pinching threshold in which metrics on homotopy spheres
flow to round metrics through metrics of positive sectional curvature.
After the flow enters the strictly quarter-pinched region, the
continuity theorem of Farrell, Gang, Knopf, and Ontaneda
\cite[Theorem~1]{FGKO} gives continuous round limits on the fixed
manifold. Rescaling these limits to sectional curvature $1$
defines a continuous retraction from $\mathcal P_n$ onto $\mathcal Q_n$.
This retraction commutes with pullback by diffeomorphisms. The
mapping class group acts by translation on the components of
$\mathcal Q_n$, which proves Corollary~\ref{cor:pinched-components}.
The continuous choice of round isometries in
\cite[Lemma~1]{FGKO} also gives a product description of
$\mathcal P_n$ (Remark~\ref{rem:round-product}).

The argument also applies to compact parameter spaces. It gives
an extension criterion for families of pullback metrics
(Corollary~\ref{cor:family-width}) and a reduction of the structure
group of a sphere bundle to an orthogonal group under the same
pinching bound (Corollary~\ref{cor:sphere-bundle}).
Corollary~\ref{cor:complex-realization} treats dimensions $2$ and $3$
and the corresponding realization criterion under nonnegative
complex sectional curvature. In dimension $7$, the group
$\Theta_7\cong\Z/28$ reduces the vanishing of $E_7$ to the two
conditions $w_7(14)=w_7(4)=0$. More generally,
Corollary~\ref{cor:width-seven} determines when $E_7(\delta)$ is
trivial and expresses the largest width of a nonzero class in terms
of these two widths.

For an individual homotopy sphere, the supremum of $p(g)$ over its
positively curved metrics is a smooth invariant. For each $n\ge6$,
Petersen and Tao's theorem gives a dimension-dependent gap below
$1/4$ for this supremum on every exotic homotopy $n$-sphere that
admits positive sectional curvature. This consequence is recorded in
Remark~\ref{rem:individual-pinching}.

\subsection*{Convex caps and prescribed collars}

The geometric input is a cap theorem that keeps track of the
boundary parametrization. Let $(W^n,G)$, $n\ge3$, be compact and
connected, with positive sectional curvature and nonempty weakly
convex boundary. Theorem~\ref{thm:cap} gives a diffeomorphism
$B:D^n\to W$. If $h$ is the induced boundary metric and
$b=B|_{S^{n-1}}$, then $b^*h$ can be joined to $q$ through
positively curved metrics. We call $b$ a \emph{boundary marking}.
Its extension over the disk is the information needed to recover
the smooth structure when two caps are glued.

The theorem also applies under nonnegative sectional curvature.
Its hypothesis requires the boundary shape operator and the normal
curvature accumulated along each short inward normal geodesic to
have a positive definite sum; the precise condition is given in
Section~\ref{sec:caps}. Both terms may vanish at the boundary.
When the induced boundary metric has positive sectional curvature,
the same path conclusion holds.
If a compact group acts isometrically on $W$, the disk
parametrization is equivariant for an orthogonal action, and the
path of boundary metrics is invariant under that action. Strongly
nonnegative curvature of $G$ and strongly positive curvature of
$h$ give a path of strongly positively curved boundary metrics.

Conversely, a positively curved path from $q$ to $h$ produces a
positively curved metric on $D^n$ whose boundary is totally geodesic
and has metric $h$ in the standard boundary parametrization
(Theorem~\ref{thm:construction}). The construction is continuous
for compact parameter families. It also allows one to prescribe a
smooth collar metric $dt^2+k(t)$ near the boundary, provided
\[
 k(0)=h,\qquad k'(0)=0,\qquad -\tfrac12 k''(0)>0.
\]
This is a boundary application of local flexibility for open
differential relations \cite[Theorem~1.2 and Addendum~3.4]{BarHanke}.
Theorem~\ref{thm:germ} gives an explicit interpolation with curvature
estimates. In particular, any positive self-adjoint normal Jacobi
operator can be prescribed independently of the induced metric.
Applying the construction to the disk parametrizations obtained by
cutting the original manifold gives a positively curved metric on
the same smooth pair. Under the hypotheses of
Corollary~\ref{cor:original-pair}, this replacement preserves the
hypersurface metric and any prescribed positively curved metric
near the hypersurface that induces that metric and makes the
hypersurface totally geodesic.

A single strictly convex regular parallel hypersurface is enough
to identify the cap as a disk
(Proposition~\ref{prop:onelevel}).
For $n\ge6$, a compact connected nonnegatively curved manifold with
nonempty weakly convex boundary is diffeomorphic to a disk if and
only if it is acyclic over $\mathbb Z/2$
(Proposition~\ref{thm:homdisk}). The proof straightens the boundary
collar and applies the soul theorem and Smale's $h$-cobordism
theorem \cite{CG,Milnor}. In the same dimensions, Perelman's theorem on the soul
conjecture \cite{Perelman}, followed by the $h$-cobordism argument,
gives the disk conclusion if all two-planes at one interior point
have positive sectional curvature.

\subsection*{Boundary geometry and scalar curvature}

The splitting theorem of Ichida and Kasue \cite{Ichida,Kasue}
describes a connected bordism of nonnegative sectional curvature
with two totally geodesic boundary components: it is a metric
product. Such a bordism cannot have positive sectional curvature.
Section~\ref{sec:boundary} records these consequences for totally
geodesic bordisms. Appendix~\ref{sec:boundary-distance} proves a
distance estimate allowing signed and unequal lower bounds for
the mean curvatures of the boundary components. Equality gives a
global warped-product decomposition when the boundary has exactly
two components and the lower bounds hold throughout each component
(Proposition~\ref{thm:band}); the equal-bound case is contained in
\cite[Theorem~B(2)]{Kasue}.

The examples in Section~\ref{sec:examples} distinguish weak
convexity from mean convexity. Cutting complex projective space
along a suitable geodesic sphere and perturbing the collar metrics
gives strictly mean-convex domains for which the disk conclusion
fails. The same calculation applies to
quaternionic projective space and the Cayley plane. The positive
metrics on $S^2\times S^2$ constructed by Burago and Qiu
\cite[Theorem~II.1.1]{BQ}, which converge smoothly to the unit round
product, give metrics arbitrarily close to round on $S^5$ containing
a minimal $S^2\times S^2$ with positive induced sectional curvature.
Hopf disk bundles provide another distinction: a round totally
geodesic boundary need not bound a disk under nonnegative
sectional curvature. These examples use Cheeger's quotient
construction and the strongly nonnegative curvature result of
Bettiol and Mendes \cite{Cheeger,BMnonneg}.
For the quaternionic quotients in \cite{LLY},
Section~\ref{sec:quaternionic} computes the two boundary shape
operators and the exact condition for convexity of the southern
boundary. It then derives the corresponding formula for an
orthogonal action of a compact Lie group.

Positive scalar curvature gives a comparison with bordism and
index theory. The relative spin bordism group
$R_n^{\mathrm{Spin}}$ and its extension theorem
\cite[Theorem~5.1]{RosenbergStolz} give the obstruction to extending
a positive-scalar-curvature metric over a disk with a prescribed
boundary parametrization. Changing that parametrization by
$\varphi$ adds the bordism class of $\Sigma_\varphi$; allowing the
parametrization to vary therefore amounts to taking a quotient by
the image of $\Theta_n$. For a cap, the obstruction vanishes in a
boundary parametrization that extends over the disk.
If $\alpha:\Theta_n\to KO_n$ denotes the real Dirac index, then
$E_n\subset\ker\alpha$. For $n\ge7$, the spin bordism
calculation for homotopy spheres \cite{ABP,KM}, together with
Frenck's action theorem \cite{Frenck}, identifies $\ker\alpha$
with the stabilizer of the round component in the space of
positive-scalar-curvature metrics. These statements and
their dimension restrictions are proved in
Section~\ref{sec:scalar}.

\subsection*{Organization and conventions}

Section~\ref{sec:caps} proves the cap theorem and its topological
consequences. Section~\ref{sec:construction} constructs caps with
prescribed boundary metrics and collars, and
Section~\ref{sec:clutching} proves the criterion for gluing homotopy
spheres. Section~\ref{sec:realization} proves the realization and
replacement theorems and treats the case of an Einstein ambient
metric. Section~\ref{sec:width} proves the pinching estimates and studies
the topology of the corresponding metric spaces and families.
Section~\ref{sec:boundary} treats totally geodesic bordisms, and
Section~\ref{sec:examples} gives the boundary examples. The quotient
calculations appear in Section~\ref{sec:quaternionic}, and the
scalar-curvature comparison in Section~\ref{sec:scalar}.
Appendix~\ref{sec:smoothing} gives the smoothing example used in
the discussion of \cite{CKP}. Appendix~\ref{sec:boundary-distance}
contains the boundary-distance comparison and its equality cases.

All manifolds and metrics are smooth. A closed manifold is compact
and has no boundary. On a boundary with outward unit normal $\nu$,
we use
\[
 \II(X,Y)=\langle\nabla_X\nu,Y\rangle,
 \qquad H=\operatorname{tr}\II.
\]
Thus weak convexity means $\II\ge0$. Our curvature convention is
$R_TX=R(X,T)T$, so that $\langle R_TX,X\rangle=K(X,T)$ for an
orthonormal pair.

\section{The boundary marking of a convex cap}\label{sec:caps}

We begin with a condition on the curvature along inward normal
geodesics. For a Riemannian manifold \((W^n,G)\) with smooth
boundary, let \(\nu\) be the outward unit normal to \(\partial W\),
and let \(S_yX=\nabla_X\nu\) be its shape operator at
\(y\in\partial W\). Write \(R_TX=R(X,T)T\). Along the inward normal
geodesic, use the notation
\[
 \gamma_y(s)=\exp_y(-s\nu_y),\qquad
 P_s:T_y\partial W\longrightarrow\dot\gamma_y(s)^\perp
\]
where \(P_s\) is parallel translation. Choose \(r_0>0\) so that
the inward normal exponential map defines a smooth collar on
\(0\le s\le r_0\). The boundary shape operator and the normal
curvature together define the self-adjoint endomorphism
\begin{equation}\label{eq:normal-integral}
 Q_y(r)=S_y+\int_0^r P_s^{-1}R_{\dot\gamma_y(s)}P_s\,ds ,
 \qquad 0<r\le r_0 .
\end{equation}
A \emph{boundary marking} is a diffeomorphism
\(b:S^{n-1}\to\partial W\). We will keep track of whether \(b\)
extends to a diffeomorphism \(D^n\to W\), since this distinction
matters when two caps are glued along their boundaries.

Recall that strongly positive curvature means that a four-form can
be added to the curvature operator at each point to obtain a positive
definite operator on \(\Lambda^2TW\). Replacing positive definiteness
by positive semidefiniteness defines strongly nonnegative curvature.

\begin{theorem}\label{thm:cap}
Let \((W^n,G)\), \(n\ge3\), be compact and connected with nonempty
boundary. Suppose \(\sec_G\ge0\), \(\II\ge0\), and
\begin{equation}\label{eq:normal}
 Q_y(r)>0 \qquad (y\in\partial W,\ 0<r\le r_0).
\end{equation}
Then there is a diffeomorphism \(B:D^n\to W\) with the following
properties. Write \(b=B|_{S^{n-1}}\), and let \(h\) be the induced
metric on \(\partial W\).
\begin{enumerate}
\item If \(\sec_h>0\), then \(b^*h\) can be joined to the unit round
metric \(q\) by a path in \(\cR^{\sec>0}(S^{n-1})\).
\item If \(G\) has strongly nonnegative curvature and \(h\) has
strongly positive curvature, this path can be chosen to consist of
metrics with strongly positive curvature.
\end{enumerate}
If a compact group \(K\) acts isometrically on \(W\), there is an
orthogonal action of \(K\) on \(D^n\) for which \(B\) is equivariant.
The path in either assertion can then be chosen \(K\)-invariant.
\end{theorem}

\begin{proof}
We first construct a strictly convex function that agrees with a
function of the distance near the boundary. Put
\(d(x)=\dist(x,\partial W)\), and fix an interior point \(x\) and a
unit-speed minimizing segment \(\gamma:[0,l]\to W\) from the
boundary to \(x\). Thus \(l=d(x)\) and \(\dot\gamma(0)=-\nu\).
Write \(T=\dot\gamma\). For \(X\in T_xW\), let
\[
 X=E_X(l)+\lambda_X T(l),\qquad D_s E_X=0,\qquad
 V_X(s)=E_X(s)+(s/l)\lambda_X T(s).
\]
Here \(E_X\perp T\). We construct a smooth family of curves from
\(\partial W\) to \(\exp_xX\) whose variational field is \(V_X\).
Extend the metric smoothly across the boundary so that the local
exponential maps below are defined, and set
\(\widetilde\gamma_X(s)=\exp_{\gamma(s)}V_X(s)\). This curve has the
required terminal point. To put its initial point on \(\partial W\),
let \(a(X)=\exp^{\partial W}_{\gamma(0)}E_X(0)\). In a coordinate
chart \(y\) about \(\gamma(0)\), define
\[
 y(\gamma_X(s))=y(\widetilde\gamma_X(s))+
 \chi(s)\{y(a(X))-y(\widetilde\gamma_X(0))\},
\]
with \(\chi(0)=1\) and \(\chi\) supported in a short initial
interval. The term in braces is \(O(|X|^2)\), since the two endpoint
maps have the same differential at \(X=0\). Thus
\(\partial_\varepsilon\gamma_{\varepsilon X}|_0=V_X\).
For small \(X\), the initial portion of \(\gamma_X\) remains in \(W\)
because \(\gamma\) meets the boundary transversely and points inward.
Its remaining portion stays in the interior by compactness, and its
velocity is nonzero. Consequently,
\(\phi(\exp_x X)=\operatorname{Length}(\gamma_X)\) is smooth and
\(d\le\phi\), with equality at \(x\).

The first and second variations of length along \(\varepsilon X\) give
\begin{align*}
 d\phi(X)&=[\langle V_X,T\rangle]_0^l=\lambda_X,\\
 \Hess\phi(X,X)
 &= [\langle D_\varepsilon\partial_\varepsilon
          \gamma_{\varepsilon X}|_0,T\rangle]_0^l\\
 &\quad+\int_0^l
      (|D_s E_X|^2-\langle R(E_X,T)T,E_X\rangle)\,ds\\
 &= -\II(E_X(0),E_X(0))
          -\int_0^l\langle R(E_X,T)T,E_X\rangle\,ds .
\end{align*}
The terminal curve is geodesic. At the initial endpoint,
\(T(0)=-\nu\), and the normal acceleration is
\(-\II(E_X(0),E_X(0))\nu\).
The parallel field in the integral is the perpendicular part of
\(V_X\), as required by the second variation of length.

For \(0<r\le r_0\), put \(\mu(r)=
\min_{y\in\partial W}\lambda_{\min}(Q_y(r))\).
Compactness gives \(\mu(r)>0\), and \(\sec_G\ge0\) makes \(\mu\)
nondecreasing. Taking \(r=\min(l,r_0)\) in the preceding formula
gives \(-\Hess\phi(X,X)\ge\mu(r)|E_X(0)|^2\). The lower support
\(e^{-\phi}\) of \(u=e^{-d}\) therefore satisfies at \(x\)
\[
 \Hess(e^{-\phi})(X,X)
 =e^{-l}\bigl(\lambda_X^2-\Hess\phi(X,X)\bigr)
 \ge e^{-l}\min\{1,\mu(\min(l,r_0))\}|X|^2.
\]
The lower bound is uniform on compact subsets of the interior.
On a sufficiently small geodesically convex normal ball, subtract
from \(u\) a small positive multiple of the squared distance from
the center. The resulting function has lower supports with positive
Hessian at every point. If its restriction to a geodesic exceeded
one of its chords, the difference would have a positive interior
maximum. A touching lower support would then have a local maximum
after subtraction of the same chord, contradicting its positive
second derivative. The resulting function is therefore convex.
Thus \(u\) is locally the sum of a convex function and a smooth
function with positive Hessian, which is the strict convexity
required by the approximation theorem below.

We next smooth \(u\) while leaving it unchanged near the boundary.
Choose \(0<a<b\) in the smooth distance collar,
\(e^{-b}<c_0<e^{-a}\), and \(0<\eta<1\). Put
\[
 U=(1-\eta)u+\eta c_0,\qquad
 4\varepsilon<\min\{
      \eta(e^{-a}-c_0),\eta(c_0-e^{-b}),1-e^{-a}\}.
\]
Apply Greene and Wu's smooth approximation theorem
\cite[Proposition~2.2]{GreeneWu} to obtain \(u_0\) with positive Hessian and
\(|u_0-U|<\varepsilon\) in the interior. Let
\(\beta_\varepsilon\) be the convolution of the absolute value
with a nonnegative even smooth kernel of integral one supported
in \([-\varepsilon,\varepsilon]\). Thus
\(\beta_\varepsilon=|\cdot|\) outside that interval and
\(0\le\beta_\varepsilon-|\cdot|\le\varepsilon\).
Use the function
\[
 F=\begin{cases}
 u,&d\le a,\\
 \tfrac12(u+u_0+\beta_\varepsilon(u-u_0)),& a\le d\le b,\\
 u_0,& d\ge b.
 \end{cases}
\]
Near \(d=a\) we have \(u-u_0>3\varepsilon\), whereas near \(d=b\)
we have \(u_0-u>3\varepsilon\). Thus the formulas agree in
neighborhoods of both levels, and \(F\) is smooth. With \(v=u-u_0\),
its Hessian on \(a\le d\le b\) is
\[
 \Hess F=
 \tfrac{1+\beta_\varepsilon'(v)}2\Hess u+
 \tfrac{1-\beta_\varepsilon'(v)}2\Hess u_0+
 \tfrac{\beta_\varepsilon''(v)}2\,dv\otimes dv.
\]
This Hessian is positive definite since \(|\beta_\varepsilon'|\le1\) and
\(\beta_\varepsilon''\ge0\). For \(d\ge a\), both \(u,U\) are
at most \(e^{-a}\), so \(F\le e^{-a}+3\varepsilon/2<1\).
Near the boundary \(F=e^{-d}\), hence \(\partial_\nu F=1\).

If a compact group acts isometrically, average \(F\) over the group.
Its Hessian remains positive definite in the interior, and it still equals \(e^{-d}\)
near the boundary. Every critical point is a nondegenerate minimum.
There are finitely many critical points, since they are isolated
and none lies near the boundary. As the level increases past a
minimum, a new component of the sublevel set appears. Two such
components could merge only at a critical point of positive index.
Since \(W\) is connected, \(F\) therefore has exactly one minimum.
Apply an affine change of scale so that its minimum is \(0\) and
its boundary value is \(1\).

We now use the level sets of \(F\) to construct the disk
parametrization. In a Morse chart \(\Psi\) at its minimum,
\(F(\Psi(x))=|x|^2\). In the equivariant case, the unique minimum
is fixed by the group. Use exponential coordinates there; the
group acts orthogonally in these coordinates, and
\[
 F(x)=\langle A(x)x,x\rangle,\qquad
 A(x)=\int_0^1(1-t)D^2 F(tx)\,dt .
\]
The positive definite square root of \(A(x)\) satisfies
\(A(kx)^{1/2}=k A(x)^{1/2}k^{-1}\) for the orthogonal action.
Thus \(x\mapsto A(x)^{1/2}x\) gives an equivariant Morse chart.
Join the radial field \(x/(2|x|^2)\) of this chart to
\(\nabla F/|\nabla F|^2\) with a cutoff depending on \(F\).
The resulting field \(Y\) satisfies \(YF=1\). Choose \(\rho_0>0\)
so small that \(F^{-1}([0,\rho_0^2])\) is contained in the Morse
chart and \(Y\) agrees with the radial field near its boundary.
Define
\[
 B(rv)=
 \begin{cases}
 \Psi(rv),&0\le r\le \rho_0,\\
 \operatorname{Fl}^{\,r^2-\rho_0^2}_Y(\Psi(\rho_0v)),&\rho_0\le r\le 1 .
 \end{cases}
\]
The formulas agree near \(\rho_0\), since \(Y\) is radial there.
Between any two levels away from the minimum, the flow gives
mutually inverse diffeomorphisms. This remains true up to the
boundary. Moreover, \(F(B(rv))=r^2\), so \(B\) is transverse to
every positive level, including the boundary. It follows that
\(B\) is a diffeomorphism. The initial Morse chart may be chosen
with either orientation.

It remains to construct the path of boundary metrics. Let \(A\)
denote the second fundamental form of an interior level of \(F\),
with normal pointing in the direction of increasing \(F\).
For an orthonormal tangent pair \(U,V\), we have
\begin{align*}
 A(U,V)&=\Hess F(U,V)/|\nabla F|,\\
 K_{\rm level}(U,V)&=K_G(U,V)+A(U,U)A(V,V)-A(U,V)^2>0 .
\end{align*}
The strict inequality follows from \(A>0\). If the eigenvalues of
the shape operator are \(\lambda_i\), its contribution to the
curvature operator on two-vectors has eigenvalues
\(\lambda_i\lambda_j>0\), \(i<j\). Thus, when \(G\) has strongly
nonnegative curvature, restriction of its correcting four-form
shows that each interior level has strongly positive curvature.
The normalized level metrics
\[
             r^{-2}(v\mapsto B(rv))^*G
\]
extend smoothly to \(r=0\). Indeed, near zero their value on
\(\xi,\eta\in T_vS^{n-1}\) is \((\Psi^*G)_{rv}(\xi,\eta)\).
The limiting metric is the restriction of the inner product
\((\Psi^*G)_0\) to the coordinate sphere. To join it to \(q\), set
\(H_u=(1-u)(\Psi^*G)_0+uI\), \(0\le u\le1\), and restrict these
inner products to \(S^{n-1}\). For the flat metric \(H_u\), the
function \(P(x)=|x|^2\) has Hessian \(2I\). Hence its level
\(P=1\) has second fundamental form
\((2I)|_{TS^{n-1}}/|\nabla^{H_u}P|_{H_u}\) and positive curvature
operator by the Gauss equation. Concatenating this path with the
normalized level metrics gives the required path from \(b^*h\)
to \(q\). In the equivariant case, every level metric and every
inner product \(H_u\) is invariant under the orthogonal action.
\end{proof}

The condition \eqref{eq:normal} can also be expressed in terms of
kernels. Under the assumptions \(\sec_G\ge0\) and \(S_y\ge0\),
\[
 \ker Q_y(r)=\ker S_y\ \cap\
 \bigcap_{0\le s\le r}P_s^{-1}\ker R_{\dot\gamma_y(s)} .
\]
Indeed a continuous nonnegative integrand with zero integral vanishes
identically. Thus \(\ker S_y\cap\ker R_{\nu_y}=0\) is sufficient for
\eqref{eq:normal}. If \(\sec_G>0\), weak convexity also gives
positive boundary curvature by the Gauss equation. The integral
condition can hold even when
\(S_y=R_{\nu_y}=0\) on the whole boundary. For example take
\[
 G=dr^2+f(r)^2q,\quad f(r)=\sin r-\tfrac13\sin^3r,\quad
 0\le r\le\pi/2.
\]
The odd extension of \(f\) has \(f'(0)=1\), so the center is smooth.
Since \(f'=\cos^3r\), the two curvature functions are
\[
 -\frac{f''}{f}=\frac{3\cos^2r}{1-\frac13\sin^2r},\qquad
 \frac{1-(f')^2}{f^2}
 =\frac{1+\cos^2r+\cos^4r}{(1-\frac13\sin^2r)^2}.
\]
At \(r=\pi/2\) both \(f'\) and \(f''\) vanish, while the radial
curvature on each short inward segment is positive in its interior.

Nonnegative sectional curvature and a round totally geodesic
boundary alone do not imply that the manifold is a disk. For example,
the quotient of
\(S^{n-1}\times[-1,1]\) by \((x,t)\mapsto(-x,-t)\) has such a boundary
and retracts onto \(\RP^{n-1}\).

\subsection*{A single parallel hypersurface}
For the disk conclusion, the normal curvature need not become positive
arbitrarily close to the boundary. It is enough that its accumulated
contribution make one regular parallel hypersurface strictly convex.
To formulate this observation, let \(r=d(\,\cdot\,,\partial W)\) in a
smooth distance collar. Along
the inward normal from \(y\) use parallel frames and write
\[
 \widehat R_y(r)=P_r^{-1}R_{\dot\gamma_y(r)}P_r,\qquad
 B_y(r)=-P_r^{-1}(\Hess r|_{\dot\gamma^\perp})^\sharp P_r .
\]
Thus \(B_y(r)\) is the outward shape operator of \(\{d\ge r\}\),
transported to \(T_y\partial W\).

\begin{proposition}[One regular parallel hypersurface]\label{prop:onelevel}
Let \(W^n\) be compact and connected, \(n\ge3\), with \(\sec_G\ge0\)
and nonempty weakly convex boundary. If \(Q_y(r_*)>0\) for every
\(y\in\partial W\) at one common depth \(0<r_*\le r_0\), then
\(W\cong D^n\). If the metric \(h_r\) induced on every parallel hypersurface
\(\{d=r\}\), \(0\le r\le r_*\), has positive sectional curvature,
then there is a diffeomorphism \(B:D^n\to W\) whose boundary value
\(b\) satisfies \(b^*h_0\leadsto q\) in
\(\cR^{\sec>0}(S^{n-1})\).
If \(G\) is strongly nonnegative and every \(h_r\) is strongly
positive, the path can be chosen strongly positive.
\end{proposition}

\begin{proof}
The Riccati equation, with \(B_y(0)=S_y\), gives
\begin{equation}\label{eq:levelshape}
 B_y'=B_y^2+\widehat R_y,\qquad
 B_y(r)=Q_y(r)+\int_0^r B_y(s)^2\,ds .
\end{equation}
In particular \(B_y(r_*)>0\). Removing the open product collar
leaves a connected core with strictly convex boundary.
Theorem~\ref{thm:cap} identifies this remaining manifold with a disk
and provides its boundary parametrization. Reattaching the collar
extends the disk parametrization to \(r=0\). Normal projection
identifies the intervening level sets and gives a path from \(h_0\)
to \(h_{r_*}\). Concatenating it with the path from the theorem gives
\(b^*h_0\leadsto b_{r_*}^*h_{r_*}\leadsto q\).
\end{proof}

For the sectional-curvature assertion, the condition on the intrinsic curvature of the intermediate levels
can be checked directly from their normal curvature kernels. Equation~\eqref{eq:levelshape}
implies \(\ker B_y(r)\subset\ker Q_y(r)\). Conversely,
\(v\in\ker Q_y(r)\) implies \(S_yv=0\) and \(\widehat R_y(s)v=0\)
for \(s\le r\). Thus \(w(s)=B_y(s)v\) solves
\(w'=B_yw,\ w(0)=0\), and the kernels agree. For a tangent plane
\(\sigma\), Gauss gives
\[
 K_{h_r}(\sigma)=K_G(\sigma)+\det\bigl(B_y(r)|_{P_r^{-1}\sigma}\bigr).
\]
Here \(B_y(r)|_{P_r^{-1}\sigma}\) denotes the restriction of its
associated bilinear form to the two-plane \(P_r^{-1}\sigma\).
Since this form is nonnegative, its determinant vanishes precisely
when \(\sigma\cap P_r\ker Q_y(r)\ne0\). It therefore suffices to
check \(K_G(\sigma)>0\) on those planes.
For instance, a hemisphere whose equatorial collar has been
straightened by the following lemma has round parallel levels. Its
warping function is \(f=\cos\psi\), and hence
\[
          -f''/f=(\psi')^2+\psi''\tan\psi .
\]
The radial curvature vanishes on the product portion and becomes
positive farther in, so a single regular depth suffices.

\subsection*{The topology of a nonnegatively curved cap}
Without a normal-curvature positivity assumption, the topology of a
cap is related to the soul of a complete manifold obtained by adding
a cylindrical end. The first step is to make the metric a product
near its boundary while preserving nonnegative curvature.

\begin{lemma}[A product boundary collar]\label{lem:bend}
Let \((W,G)\) be a compact Riemannian manifold with smooth weakly
convex boundary and nonnegative sectional curvature. For every prescribed boundary collar, there is a metric
\(\widehat G\) on \(W\) such that:
\begin{enumerate}
\item \(\widehat G=G\) outside the collar and both metrics induce
the same metric on \(\partial W\);
\item \(\widehat G\) is a product near \(\partial W\) and has
nonnegative sectional curvature.
\end{enumerate}
If \(G\) has nonnegative curvature operator or strongly
nonnegative curvature, \(\widehat G\) may be chosen with that property.
\end{lemma}

\begin{proof}
Write \(G=dt^2+h_t\) on the collar, with \(t\) the inward distance,
and put
\(D=\tfrac12h_t^{-1}h_t'\). In a parallel frame,
\[
       D(0)\le0,\qquad D'=-D^2-R_{\partial_t}\le0 .
\]
Choose \(\psi=0\) near zero, with \(0\le\psi'\le1,\ \psi''\ge0\),
and \(\psi(s)=s-\delta\) past a small interval. One obtains \(\psi\)
by integrating a smooth nondecreasing cutoff. The metric
\(ds^2+h_{\psi(s)}\) is a product near \(s=0\) and, after translation
of the normal coordinate, agrees with the original metric at the
inner end. A change of collar coordinate identifies this lengthened
collar with the original one, fixing the boundary and the complement
of the prescribed collar.

At \(t=\psi(s)\) let \(JX=X\) on slice vectors and
\(J\partial_s=\psi'\partial_t\). The new shape operator is \(\psi'D\).
Substitution in the Gauss, Codazzi and radial equations gives
\begin{equation}\label{eq:bending}
 \mathcal R_{\rm new}
 =(\Lambda^2J)^*\mathcal R_{\rm old}(\Lambda^2J)
   +\begin{pmatrix}(1-(\psi')^2)\Lambda^2D&0\\[2pt]0&-\psi''D\end{pmatrix}
\end{equation}
with respect to the tangential and radial decomposition of
two-vectors. Both added diagonal terms are positive semidefinite.
Since \(\Lambda^2J\) takes a simple bivector to a simple bivector
or zero, the formula preserves nonnegative sectional curvature.
It also preserves a nonnegative curvature operator. For strongly
nonnegative curvature, pull the correcting four-form back by \(J\)
at each point and use the same formula.
\end{proof}

The cylindrical completion permits a homological criterion for the
underlying smooth cap. In the following statement,
\(\widetilde H_*\) denotes reduced homology.

\begin{proposition}[A homological disk criterion]\label{thm:homdisk}
Let \(W^n\), \(n\ge6\), be compact and connected with \(\sec_G\ge0\)
and nonempty weakly convex boundary. Then
\begin{equation}\label{eq:homdisk}
 W\cong D^n\quad\Longleftrightarrow\quad
                  \widetilde H_*(W;\mathbb F_2)=0.
\end{equation}
Moreover, if every tangent two-plane at some interior point has
positive sectional curvature, then \(W\cong D^n\).
\end{proposition}

\begin{proof}
Apply Lemma~\ref{lem:bend}, keeping any given interior point outside
the collar, and attach \([0,\infty)\times\partial W\). The complete
manifold \(X\) has \(\sec\ge0\). It retracts onto \(W\) and is
diffeomorphic to \(\operatorname{int}W\) by a change of collar
coordinate. For a soul \(S\) of \(X\), the soul theorem \cite{CG} gives
\[
        X\cong\nu S,\qquad
        H_*(W;\mathbb F_2)\cong H_*(S;\mathbb F_2).
\]
If \(\dim S=d>0\), its fundamental class is nonzero in
\(H_d(S;\mathbb F_2)\). Acyclicity therefore forces a point soul.
If every two-plane at some interior point has positive curvature,
Perelman's theorem \cite{Perelman} likewise implies that the soul
is a point.

To recover the compact cap from its interior, we compare the end
coming from the boundary collar with the end of the soul normal
bundle. In
\(\operatorname{int}W\cong\nu S\) take the image \(K\) of the unit
disk bundle, and put
\[
    C=W\setminus\operatorname{int}K,\qquad
    Y=C\setminus\partial W\cong\partial K\times[1,\infty).
\]
The inclusions \(\partial K\to Y\) and \(Y\to C\) are homotopy
equivalences; for the second, push the boundary slightly into a
collar. To obtain the same conclusion for \(\partial W\to C\),
choose successively a boundary collar
\(U_0\) open toward infinity in \(Y\), a radial tail
\(V=\partial K\times(R,\infty)\subset U_0\), and a smaller boundary
collar \(U_1\subset V\). In
\[
              U_1\longrightarrow V\longrightarrow U_0
                        \longrightarrow Y
\]
the composite of the first two maps and the composite of the last
two maps are homotopy equivalences. The middle map consequently has
both a left and a right homotopy inverse. It follows that
\(U_0\to Y\) is a homotopy equivalence. Pushing \(\partial W\) to a
collar level now gives
\(\partial W\simeq C\simeq\partial K\).

For a point soul, \(\partial K=S^{n-1}\), so \(C\) is a simply
connected smooth \(h\)-cobordism of dimension \(n\ge6\). It is a
product relative to \(\partial K\) \cite[Theorem~9.1]{Milnor}. This gives
\(W\cong D^n\). The disk has trivial reduced homology.
\end{proof}

\begin{remark}
Under the hypotheses of Proposition~\ref{thm:homdisk}, suppose only
that \(\partial W\) is connected. The comparison of ends in the
proof shows that the complement \(C\) of a suitable disk bundle
about a soul is an \(h\)-cobordism. If \(\partial W\) is simply
connected, the smooth \(h\)-cobordism theorem makes \(C\) a product.
In that case \(W\) is diffeomorphic to the disk bundle itself.
\end{remark}

\begin{corollary}[A homology-sphere hypersurface]\label{cor:homseam}
Let \(H^{n-1}\subset N^n\) be a closed embedded totally geodesic
hypersurface, \(n\ge6\), in a closed manifold with \(\sec\ge0\).
If both \(H\) and \(N\) are mod-two homology spheres, then
\(H\cong S^{n-1}\) and cutting \(N\) along \(H\) gives two smooth disks.
\end{corollary}
\begin{proof}
The normal line is trivial since \(H^1(H;\mathbb F_2)=0\). A
nonseparating hypersurface would meet a closed curve once, contrary
to \(H_{n-1}(N;\mathbb F_2)=0\). Write \(N=W_+\cup_H W_-\).
The connecting map in the Mayer--Vietoris sequence sends \([N]\)
to \([H]\). It is an isomorphism in top degree. Exactness now gives
\(\widetilde H_*(W_\pm;\mathbb F_2)=0\). Apply
Proposition~\ref{thm:homdisk} to the two pieces.
\end{proof}

Thus the topology of the cap can sometimes be determined even when
all normal planes are flat near the boundary. To obtain a path from
its boundary metric to a round metric, one may in addition use the
curvature assumption on parallel hypersurfaces in
Proposition~\ref{prop:onelevel}.

\section{Constructing the caps}\label{sec:construction}

We now construct a positively curved disk from a path of positively
curved metrics on its boundary sphere. The construction provides an
even collar, so that two such disks can be glued smoothly. We then
show how to replace this collar by a prescribed one.

\begin{theorem}\label{thm:construction}
Let \(n\ge3\), and let \(h_s\), \(0\le s\le1\), be a path in
\(\cR^{\sec>0}(S^{n-1})\) with \(h_0=q\) and \(h_1=h\).
Then \(D^n\) admits a metric \(G\) of positive sectional curvature
whose restriction to the standard boundary sphere is \(h\) and
which, in a collar of the boundary, has the form
\[
              dt^2+\rho(t)^2h,\qquad \rho(0)=1,\quad \rho(-t)=\rho(t).
\]
Here \(t\ge0\) is the inward normal coordinate, and \(\rho\) is
smooth and even. In particular, the boundary is totally geodesic.

If the paths vary continuously in the \(C^\infty\) topology over
a compact Hausdorff parameter space, the metrics \(G\) can be chosen
continuously in that topology, with a common function \(\rho\).
If every metric along each path has strongly positive curvature,
the disk metrics can be chosen with strongly positive curvature.
Every orthogonal transformation preserving all metrics along a path
also preserves the disk metric constructed from that path.
\end{theorem}

\begin{proof}
We first smooth the paths without changing their endpoints.
Reparametrize each path by a smooth function equal to \(0\) near
\(0\) and \(1\) near \(1\), and extend it constantly at both ends.
Writing \(p\) for the family parameter, set
\[
            \widehat h_{p,s}=\int \eta_\delta(u)h_{p,s-u}\,du ,
\]
where the nonnegative smooth kernel has integral one and support
in \((-\delta,\delta)\). For sufficiently small \(\delta\), this leaves the endpoints
fixed. Compactness gives uniform convergence in \(C^2(S^{n-1})\)
as \(\delta\downarrow0\). Since both curvature conditions are
open in the \(C^2\) topology, the smoothed metrics retain positive
sectional curvature and, when assumed, strongly positive curvature.
Differentiation in \(s\) acts on
the kernel and gives uniform bounds for the resulting derivatives
in every \(C^j(S^{n-1})\) norm.

In the strongly positive case, choose a correcting four-form near
each point in the product of the parameter space, the path interval,
and the sphere. Positivity persists on a neighborhood. A finite
subcover gives a common positive lower bound for the corrected
curvature operators. Denote a lower bound, reduced to at most \(1\),
by \(\kappa\). In the sectional-curvature case, let
\(\kappa\in(0,1]\) be a common lower bound for sectional curvature.
We write \(h_s\) for the smoothed metrics and suppress the parameter
\(p\) in the estimates below.

The main part of the construction is a metric on an annulus:
for \(1\le r\le e^L\), set
\[
 G=dr^2+f(r)^2h_{s(r)},\qquad f(r)=c\sqrt r,\qquad
                   s(r)=L^{-1}\log r .
\]
Write \(k=f^2h_s\), \(A=h_s^{-1}\partial_s h_s\). For angular
fields independent of \(r\), Koszul's formula gives
\begin{align*}
 S&=\tfrac12 k^{-1}k'=\frac{I+A/L}{2r},&
 \nabla_X\partial_r&=\nabla_{\partial_r}X=SX,\\
 \nabla_XY&=\nabla^k_XY-k(SX,Y)\partial_r,&
 \nabla_{\partial_r}\partial_r&=0 .
\end{align*}
Since the radial covariant derivative of the endomorphism \(S\)
is \(\partial_r S+[S,S]=\partial_r S\), the normal curvature
operator is obtained from
\begin{align*}
 \partial_r S&=-\frac{I+A/L}{2r^2}
                       +\frac{\partial_s A}{2L^2r^2},\\
 S^2&=\frac{I+2A/L+A^2/L^2}{4r^2},\\
 R_{\partial_r}=-\partial_r S-S^2
       &=\frac{1}{4r^2}\left(I-\frac{2\partial_s A+A^2}{L^2}\right).
\end{align*}
The terms of order \(L^{-1}\) cancel. This cancellation is the
reason for choosing \(f(r)=c\sqrt r\): the path changes the
positive radial term only at order \(L^{-2}\).
Take \(L\ge1\) with \(L^2\ge 2\sup\|2\partial_s A+A^2\|\).
The radial operator is then bounded below by \(1/(8r^2)\).
Divide an \(h_s\)-orthonormal frame by \(f\) to obtain an
orthonormal frame for the slice metric. In this frame, the
tangential block of the curvature operator is
\[
       f^{-2}\mathcal R_{h_s}-\Lambda^2 S,\qquad
       (\Lambda^2 S)(X\wedge Y)=SX\wedge SY .
\]
In particular \(C_1=(1+\sup\|A\|)^2/4\) bounds
\(r^2\|\Lambda^2 S\|\). The Codazzi equation expresses the mixed block, up to the
order of the curvature indices, in terms of
\[
 \big\langle(\nabla_X^{\rm slice} S)Y-
              (\nabla_Y^{\rm slice} S)X,Z\big\rangle_G .
\]
Since \(f\) is constant in the slice variables, the two slice
connections agree, and the norm of \(\nabla^{\rm slice}S\) is
at most \(\sup|\nabla^{h_s}A|/(2Lrf)\).
Thus the mixed block has norm at most \(C_2/(Lrf)\), with \(C_2\)
depending only on the dimension and that supremum. These
suprema are uniform over the given family. Take \(0<c<1/2\)
with \(2C_1c^2\le\kappa\) and enlarge \(L\) until
\(4C_2<L\sqrt{\kappa}\). Since \(f^2=c^2r\) and \(r\ge1\),
\[
       \frac{\kappa}{f^2}-\frac{C_1}{r^2}\ge\frac{\kappa}{2f^2},
       \qquad \frac{C_2^2}{L^2}<\frac{\kappa}{16}.
\]
Every two-plane contains a line tangent to the slice. Choose
a unit vector \(Y\) on that line and write an orthogonal second
vector as \(a\partial_r+X\). Then \(X,Y\) are tangent,
\(X\perp Y\), and the curvature of the simple two-vector
\((a\partial_r+X)\wedge Y\) has the lower bound
\[
 \frac{a^2}{8r^2}+\frac{\kappa|X|^2}{2f^2}
               -\frac{2C_2|a||X|}{Lrf}
 \ \ge\
 (1-\vartheta)
 \left(\frac{a^2}{8r^2}+\frac{\kappa|X|^2}{2f^2}\right),
 \qquad \vartheta=\frac{4C_2}{L\sqrt\kappa}<1 .
\]
For strongly positive curvature, add the tangential four-form
\(f^2\omega\), extended to vanish whenever one argument is radial. On the rescaled frame it replaces
\(f^{-2}\mathcal R_{h_s}\) by \(f^{-2}(\mathcal R_{h_s}+\omega)\).
The same inequality applies to \(\partial_r\wedge U+\xi\) for
arbitrary tangent \(U\) and tangential bivector \(\xi\), with
\((|a|,|X|)\) replaced by \((|U|,|\xi|)\).

It remains to close the inner end at a smooth center and the outer
end at a totally geodesic boundary. The angular metric is constant
near each end. We extend the warping function by regarding
\(v=(f')^2\) as a function of \(f\).
On the annulus \(v_1=c^4/(4f^2)\). At the inner end put
\(v_0=1-f^2\) and \(v=(1-\chi)v_0+\chi v_1\), with \(\chi\)
increasing from zero to one strictly inside \([c/2,c]\).
On this interval \(v_1\le c^2<1-c^2\le v_0\), hence
\[
  v'=(1-\chi)v'_0+\chi v'_1+\chi'(v_1-v_0)<0 .
\]
For \(f<c/2\), integration of \(du=df/\sqrt{1-f^2}\) gives
\(f=\sin u\), so \(du^2+\sin^2u\,q\) closes at a smooth center.
Translations of the radial coordinates identify the metrics at
the ends of these intervals.

At the outer end of the annulus,
\[
 v=\frac{c^2}{4e^L}\le\frac{\kappa}{2e^L}<\kappa,
\]
since \(C_1\ge1/4\) and \(2C_1c^2\le\kappa\).
Extend \(v\) with
negative derivative until its first zero \(F_*\), and choose the
extension to be affine near \(F_*\). For example, extend \(-v'\) positively and make
it constant shortly beyond the end, while \(v\) is still
positive. On both added regions the radial curvature is
\(-v'/(2f)>0\) and the tangential curvature is
\((K_{h_s}-v)/f^2>0\), using \(h_0=q\) at the center.
There are no mixed curvature terms on these added regions.
Adding the tangential four-form proves strongly positive curvature
there under the corresponding hypothesis.

Near the outer end write \(v=\lambda(F_*-f)\), with \(\lambda>0\).
In distance \(t\) from the boundary,
\[
 t=\int_f^{F_*}\frac{du}{\sqrt{\lambda(F_*-u)}}
   =2\sqrt{\frac{F_*-f}{\lambda}},
 \qquad f=F_*-\lambda t^2/4 .
\]
After multiplying \(G\) by \(F_*^{-2}\) and writing \(u=t/F_*\),
the collar becomes
\[
         du^2+\rho(u)^2h,\qquad \rho(u)=1-\lambda F_*u^2/4 .
\]
Its radial curvature at \(u=0\) is \(\lambda F_*/2\), and its
tangential block there is \(\mathcal R_h\). All choices of radial functions depend only on the uniform
estimates. Thus the same functions, and the same radial
identification with \(D^n\), work for the entire compact family.
The construction is continuous in the \(C^\infty\) topology and
commutes with every orthogonal symmetry of the given paths.
\end{proof}

\subsection*{Prescribing a collar}
The next result allows us to prescribe the metric on a smaller
collar. A collar germ is a metric defined for all sufficiently small
\(t\ge0\), where two such metrics define the same germ if they agree
after the collar is shortened. All derivatives below are taken in
the inward unit normal coordinate.

\begin{theorem}[Prescribed collar germ]\label{thm:germ}
Under the hypotheses of Theorem~\ref{thm:construction}, let
\(k(t)\) be a smooth family of metrics on \(S^{n-1}\), defined
for sufficiently small \(t\ge0\), such that
\begin{equation}\label{eq:germ-data}
       k(0)=h,\qquad k'(0)=0,\qquad -\tfrac12 k''(0)>0 .
\end{equation}
For every prescribed neighborhood of \(\partial D^n\), the disk
metric can be chosen to equal \(dt^2+k(t)\) near the boundary and
to agree with the metric of Theorem~\ref{thm:construction} outside
that neighborhood.

If the path in Theorem~\ref{thm:construction} consists of metrics
with strongly positive curvature, the modified disk metric can
also be chosen with strongly positive curvature. Both assertions
hold continuously for compact families, provided the prescribed
germs are represented on a common collar and depend continuously
on the parameter in the \(C^\infty\) topology.
\end{theorem}

\begin{proof}
Let \(k_0(t)=\rho(t)^2h\) be the angular metric on the constructed
cap and put \(D(t)=k(t)-k_0(t)\). For each fixed \(u\in[0,1]\), consider the interpolation
\[
 k_u=k_0+uD,\qquad S_u=\tfrac12 k_u^{-1}k_u'.
\]
At \(t=0\) both \(S_u\) and its angular covariant derivative
vanish. Set \(H=S^{n-1}\). By Gauss, Codazzi and the radial equation,
the curvature operator in \((\partial_t\wedge TH)\oplus\Lambda^2TH\)
at \(t=0\) is
\begin{equation}\label{eq:germ-blocks}
 \begin{pmatrix}
   -\frac12h^{-1}\bigl((1-u)k_0''(0)+u k''(0)\bigr)&0\\
   0&\mathcal R_h
 \end{pmatrix}.
\end{equation}
The normal block is uniformly positive definite. The tangential
projection of a simple two-vector is simple or zero, so the operator
has positive sectional curvature. In the strongly positive case,
add a correcting four-form for \(h\) in the tangential block.
Compactness gives a common positive lower bound for sectional
curvature, and for the corrected curvature operator in the strongly
positive case, for all \(u\in[0,1]\) and \(0\le t\le b\), after
choosing \(b\) sufficiently small.

Choose a smooth nonincreasing \(\chi:\R\to[0,1]\) equal to one
on \((-\infty,0]\) and zero on \([1,\infty)\). For \(L\ge1\)
put \(a=be^{-L}\) and set
\[
 u(t)=\chi\!\left(\frac{\log(t/a)}{L}\right),\qquad
 t|u'|\le\frac{\|\chi'\|_\infty}{L},\qquad
 t^2|u''|\le\frac{\|\chi'\|_\infty}{L}
                     +\frac{\|\chi''\|_\infty}{L^2}.
\]
Define the new angular metric to be \(k_0(t)+u(t)D(t)\).
At each \(t\), compare its derivatives of order at most \(2\)
with those of the interpolation in which \(u=u(t)\) is held
constant. For a fixed connection \(\nabla\) on the sphere,
the only additional terms are
\[
 u'D,\qquad u'\nabla D,\qquad 2u'D'+u''D .
\]
Taylor's formula gives
\(\|D(t)\|_{C^2}\le Ct^2\), \(\|D'(t)\|_{C^1}\le Ct\), with
the norms taken on \(H\). Thus the difference of the derivatives of order at most \(2\)
is bounded by \(C'/L\) on \(a<t<b\). The inverse metrics are
uniformly bounded, so the coordinate formula for curvature bounds
the change of curvature by \(C''/L\). Choose \(L\) large enough
that this is smaller than the positive lower bound obtained above.
The resulting metric has the required curvature, agrees with the
prescribed germ for \(t\le a\), and agrees with the original
metric for \(t\ge b\).
The constants are uniform over the stated compact families.
\end{proof}

\begin{corollary}[Replacement with a prescribed collar]\label{cor:seam}
Let \((W_+,G_+)\) and \((W_-,G_-)\) satisfy the hypotheses of
Theorem~\ref{thm:cap}, and suppose that their boundary metrics
\(g_+\) and \(g_-\) have positive sectional curvature. Let
\(f:(\partial W_+,g_+)\to(\partial W_-,g_-)\) be an isometry,
and denote by \(H\) the common boundary in
\(N=W_+\cup_fW_-\), with its induced metric \(h\).

Then \(N\) admits a metric of positive sectional curvature for
which \(H\) is totally geodesic and has induced metric \(h\).
More generally, any smooth collar germ \(dt^2+k(t)\), \(|t|<b\),
along \(H\) satisfying \eqref{eq:germ-data} can be prescribed.
In particular, the normal Jacobi operator \(R_\nu\) along \(H\)
can be prescribed to be any smooth positive definite
\(h\)-self-adjoint endomorphism \(B\) of \(TH\).

If \(G_+\) and \(G_-\) have strongly nonnegative curvature and
\(g_+\) and \(g_-\) have strongly positive curvature, the metric
on \(N\) can be chosen with strongly positive curvature.
\end{corollary}
\begin{proof}
Choose boundary markings \(b_+\) and \(b_-\) that extend to
diffeomorphisms of the disks, as provided by Theorem~\ref{thm:cap}.
Apply Theorem~\ref{thm:construction} to the two boundary paths,
using a common function \(\rho\). Write
\(h_\pm=b_\pm^*g_\pm\) for the marked boundary metrics. If \(f\)
is the attaching isometry, put \(\psi=b_-^{-1}fb_+\). The map
\(J(t,x)=(-t,\psi(x))\) satisfies
\[
 \psi^*h_-=h_+,\qquad
 J^*(dt^2+\rho(t)^2h_-)=dt^2+\rho(t)^2h_+ .
\]
In signed collar coordinates the last expression is one smooth
metric, with zero second fundamental form at \(t=0\). At that
slice the radial block has positive curvature and the tangential
block is the curvature of \(h_+\). The disk parametrizations can be made to preserve collars by the
collar uniqueness theorem, without changing their boundary values.
Consequently, the glued metric is defined on the original smooth
manifold \(N\), with \(H\) as its original embedded hypersurface.
For a prescribed germ, apply Theorem~\ref{thm:germ} to \(k(t)\)
on one side and to \(k(-t)\) on the other, transported by the
boundary markings. In signed coordinates their union is the given
smooth metric. For a prescribed \(B\) take
\[
 k(t)(X,Y)=h(X,Y)-t^2h(BX,Y).
\]
This is a metric for small \(|t|\), and \eqref{eq:germ-blocks}
gives \(R_\nu=B\).
\end{proof}

The equivariant versions of Theorems~\ref{thm:cap}
and~\ref{thm:construction} also characterize equivariant fillings.
Let a compact group \(K\) act isometrically on a closed connected
manifold \((M^{n-1},h)\), with \(n\ge3\). Then \((M,h)\) is the
weakly convex boundary of a compact connected positively curved
manifold on which the action extends isometrically if and only if
there is a \(K\)-equivariant diffeomorphism \(b:S^{n-1}\to M\),
for some orthogonal action of \(K\) on \(S^{n-1}\), such that
\(b^*h\) can be joined to \(q\) through \(K\)-invariant positively
curved metrics. When these conditions hold, the filling can be
chosen to have totally geodesic boundary. Requiring strongly
positive curvature in both the filling and the path gives the
corresponding characterization for that curvature condition.

\section{Clutching homotopy spheres}\label{sec:clutching}

Throughout this section, \(n\ge6\). Recall that
\(\Diff^+(S^{n-1})\) is the group of orientation-preserving
diffeomorphisms, and that \(\Theta_n\) is the group of oriented
diffeomorphism classes of smooth homotopy \(n\)-spheres, with
connected sum as the group operation. Gluing two disks gives
the isomorphism
\[
 \pi_0\Diff^+(S^{n-1})\longrightarrow\Theta_n,\qquad
         [\varphi]\longmapsto[\Sigma_\varphi],\qquad
         \Sigma_\varphi=D^n\cup_\varphi(-D^n)
\]
\cite[Introduction, Corollary~2]{Cerf}\cite{KM}.
Here \(-D^n\) has the opposite orientation, and \(\varphi\) maps
the boundary of the first disk to the boundary of the second;
both boundaries are parametrized by the same coordinate sphere.
The set \(E_n\) was defined in \eqref{eq:stabilizer} by the
existence of a path from \(q\) to \(\varphi^*q\).

An orientation-preserving boundary diffeomorphism that extends
over \(D^n\) represents the zero class in \(\Theta_n\), and is
therefore isotopic to the identity. It follows that the path
conclusion of Theorem~\ref{thm:cap} holds for every boundary
marking that extends over the disk. For a marking of the opposite
orientation, first compose with a round reflection.

\begin{proof}[Proof of Theorem~\ref{thm:clutch}]
Suppose that \(\Sigma_\varphi\) has a positively curved metric
containing a closed connected embedded totally geodesic
hypersurface. A closed connected hypersurface in a simply
connected closed manifold is two-sided and separates: otherwise,
a transverse arc can be completed to a loop with odd mod-two
intersection number. Cut along the hypersurface. Both resulting
manifolds satisfy Theorem~\ref{thm:cap} and are therefore disks.

Let \(b_+\) and \(b_-\) be the boundary parametrizations supplied
by that theorem, with the disk orientations chosen as \(D^n\)
and \(-D^n\). Set \(\psi=b_-^{-1}b_+\). The corresponding
boundary metrics satisfy \(h_+=\psi^*h_-\), and the two paths
given by the cap theorem yield
\[
             q\leadsto h_+=\psi^*h_-\leadsto\psi^*q .
\]
Since the disks were cut from \(\Sigma_\varphi\), the maps
\(\psi\) and \(\varphi\) represent the same class in \(\Theta_n\).
Hence \([\varphi]\in E_n\).

Conversely, suppose \([\varphi]\in E_n\). Apply
Theorem~\ref{thm:construction} to a path from \(q\) to
\(\varphi^*q\) and to the constant path at \(q\), using a common
even collar function. Gluing the two disks by \(\varphi\) gives
a smooth positively curved metric on \(\Sigma_\varphi\). The
common boundary is totally geodesic and has metric
\(\varphi^*q\), so it is isometric to the unit round sphere.
This also proves the remaining implication.

Under the nonnegative-curvature hypotheses in the final assertion
of the theorem, Corollary~\ref{cor:original-pair} first gives a
positively curved metric on the same smooth pair. The argument
above then applies.
\end{proof}

\begin{corollary}\label{cor:stabilizer}
The set \(E_n\) is the stabilizer of the path component containing
\(q\) under the pullback action of \(\Theta_n\) on
\(\pi_0\cR^{\sec>0}(S^{n-1})\). In particular, \(E_n\) is a
subgroup, and the path components containing round metrics are
indexed by \(\Theta_n/E_n\).

Moreover, the following are equivalent:
\begin{enumerate}
\item \(E_n=\{0\}\).
\item For every simply connected complete positively curved
\(n\)-manifold \(N\) without boundary and every closed connected
embedded totally
geodesic hypersurface \(H\subset N\), the pair \((N,H)\) is
diffeomorphic to \((S^n,S^{n-1})\).
\end{enumerate}
The equivalence remains valid if the curvature assumptions in the
second condition are replaced by those of
Corollary~\ref{cor:original-pair}.
\end{corollary}

\begin{proof}
An isotopy of a diffeomorphism induces a path of pullback metrics,
so pullback defines an action on path components. By definition,
\(E_n\) consists exactly of the classes preserving the component
of \(q\), and is therefore a subgroup. More explicitly, given
paths from \(q\) to \(\varphi^*q\) and from \(q\) to \(\psi^*q\),
concatenate the latter with the pullback of the former by \(\psi\).
Reversing a path and pulling it back by the inverse diffeomorphism
gives the path for the inverse class.

Pullback by \(\varphi^{-1}\) shows that \(\varphi^*q\) and
\(\psi^*q\) lie in the same component exactly when their classes
differ by an element of \(E_n\). Every round metric is a positive
constant multiple of a pullback of \(q\), which proves the
description of the components.

For the smooth-pair assertion, cut \(N\) along \(H\) into two
disks, as in the proof of Theorem~\ref{thm:realization}. Their
attaching class belongs to \(E_n\). If this class is zero, an
isotopy of the attaching map to the identity extends over a disk:
use the isotopy on a collar and make the extension the identity
near the center. This identifies \((N,H)\) with the standard
sphere and equator. Conversely, each class in \(E_n\) gives a
pair by Theorem~\ref{thm:clutch}; if every such pair is standard,
its homotopy-sphere class is zero. Corollary~\ref{cor:original-pair}
gives the same conclusion under the stated nonnegative-curvature
hypotheses.
\end{proof}

For strongly positive curvature, define
\[
 E_n^{\mathrm{spc}}=
 \{[\varphi]\in\Theta_n:q\leadsto\varphi^*q
       \text{ through strongly positively curved metrics}\}.
\]
The proof above shows that \(E_n^{\mathrm{spc}}\) is a subgroup of
\(\Theta_n\). It also identifies \(E_n^{\mathrm{spc}}\) with the
classes of homotopy spheres admitting a strongly positively curved
metric and a closed connected embedded totally geodesic
hypersurface. Indeed, the Gauss equation restricts a correcting
four-form to the hypersurface, while
Theorem~\ref{thm:construction} constructs the required disks with
strongly positive curvature and a common even collar.

\subsection*{Prescribed one-sided hypersurfaces}
Cutting along a one-sided hypersurface produces a manifold whose
boundary is the connected normal double cover of the hypersurface.
When this manifold is a disk, the original manifold is recovered
by identifying boundary points under the covering involution.
The boundary parametrization determines whether a prescribed
metric on the hypersurface has such a realization.

Let \((M^{n-1},g)\) be a closed connected Riemannian manifold, and
let \(\pi:\widetilde M\to M\) be a connected double cover with
\(\widetilde M\) diffeomorphic to \(S^{n-1}\). Write \(\tau\) for
the nonidentity deck transformation. For a diffeomorphism
\(b:S^{n-1}\to\widetilde M\), set
\begin{equation}\label{eq:one-sided-marking}
 \begin{split}
 h_b&=b^*\pi^*g,\qquad T_b=b^{-1}\tau b,\\
 P_b&=D^n/\{x\sim T_b(x):x\in\partial D^n\}.
 \end{split}
\end{equation}
The quotient is a closed smooth manifold. A neighborhood of the
image of its boundary is identified with
\[
 \bigl(S^{n-1}\times(-\eta,\eta)\bigr)
       /\bigl((x,t)\sim(T_bx,-t)\bigr),
\]
which specifies its smooth structure near that image. The map
\[
 j_b:M\longrightarrow P_b,\qquad j_b(\pi b(x))=[x],
\]
is a smooth embedding. Its normal line bundle is associated with
the connected double cover \(\pi\), so the hypersurface is
one-sided.

\begin{proposition}[A prescribed one-sided hypersurface]
\label{prop:marked-double-cover}
Let \(n\ge6\). For the data in \eqref{eq:one-sided-marking}, the
following conditions are equivalent.
\begin{enumerate}
\item There is a metric \(G\) of positive sectional curvature on
\(P_b\) for which
\[
                       j_b:(M,g)\longrightarrow(P_b,G)
\]
is an isometric totally geodesic embedding.
\item The metrics \(q\) and \(h_b\) lie in the same path component
of \(\cR^{\sec>0}(S^{n-1})\).
\end{enumerate}
The equivalence remains valid if \(G\) in \textup{(i)} and every
metric along the path in \textup{(ii)} are required to have strongly
positive curvature.
\end{proposition}

\begin{proof}
Suppose \textup{(i)} holds. Cutting \(P_b\) along \(j_b(M)\)
gives the original disk, with boundary metric \(h_b\) in its
standard coordinates. By Theorem~\ref{thm:cap}, there is a
boundary diffeomorphism \(d:S^{n-1}\to S^{n-1}\) that extends
over \(D^n\), together with a path
\[
                             q\leadsto d^*h_b .
\]
If \(d\) reverses orientation, precompose it with a round
reflection and pull back the path by that reflection. Thus we
may assume that \(d\) preserves orientation. Since \(n\ge6\),
the clutching isomorphism shows that \([d]=0\) in \(\Theta_n\),
and hence \(d\) is isotopic to the identity. Pulling back
\(h_b\) along such an isotopy joins \(d^*h_b\) to \(h_b\).
Concatenation proves \textup{(ii)}.

Conversely, a path in \textup{(ii)} gives, by
Theorem~\ref{thm:construction}, a positively curved metric on
\(D^n\) with boundary metric \(h_b\) and collar
\[
                dt^2+\rho(t)^2h_b,\qquad \rho(-t)=\rho(t).
\]
The identity \(T_b^*h_b=h_b\) implies that the extension of this
collar to signed values of \(t\) is invariant under
\((x,t)\mapsto(T_bx,-t)\). It therefore descends to a smooth
metric on \(P_b\). The central slice is totally geodesic, and
its induced metric is \(g\) under \(j_b\). This proves
\textup{(i)}.

For the strongly positive version, the Gauss equation restricts a
correcting four-form to the totally geodesic boundary of the cut
disk. Apply the strongly positive versions of
Theorems~\ref{thm:cap} and~\ref{thm:construction} in the two
arguments above.
\end{proof}

\begin{corollary}[Changing the boundary marking]
\label{cor:one-sided-markings}
Fix an orientation of \(\widetilde M\), and suppose that an
orientation-preserving marking \(b_0:S^{n-1}\to\widetilde M\)
satisfies the conditions of Proposition~\ref{prop:marked-double-cover}.
For \(\varphi\in\Diff^+(S^{n-1})\), the marking \(b_0\circ\varphi\)
satisfies those conditions if and only if \([\varphi]\in E_n\).

If the realization for \(b_0\) has strongly positive curvature,
then \(b_0\circ\varphi\) has a realization with strongly positive
curvature if and only if \([\varphi]\in E_n^{\mathrm{spc}}\).
\end{corollary}

\begin{proof}
Put \(h_0=b_0^*\pi^*g\). By the proposition, \(q\leadsto h_0\).
Pulling back this path by \(\varphi\) gives
\[
             \varphi^*q\leadsto\varphi^*h_0
                              =h_{b_0\circ\varphi} .
\]
Consequently, \(q\leadsto h_{b_0\circ\varphi}\) if and only if
\(q\leadsto\varphi^*q\), which is the defining condition for
\([\varphi]\in E_n\). The same argument with strongly positively
curved paths proves the second assertion.
\end{proof}

\subsection*{A one-sided projective hypersurface}
We apply the preceding criterion when the covering involution is
conjugate to the antipodal map. In this case the boundary marking
also determines the smooth class of the universal cover of the
ambient manifold.

Let \(A=-I\) on \(S^{n-1}\), \(n\ge6\), and let
\(\pi:S^{n-1}\to(\RP^{n-1},\bar q)\) be the unit round covering.
For \(a=[\varphi]\in\Theta_n\) put
\[
 T_\varphi=\varphi^{-1}A\varphi,\qquad
 P_\varphi=D^n/\{x\sim T_\varphi x\text{ on }\partial D^n\}.
\]
The image of the boundary is a one-sided hypersurface with
parametrization \(j_\varphi:\RP^{n-1}\to P_\varphi\) defined by
\[
                  j_\varphi(\pi\varphi x)=[x].
\]
A tubular neighborhood is the quotient of
\(S^{n-1}\times(-b,b)\) by
\((x,t)\mapsto(T_\varphi x,-t)\). An isotopy of \(\varphi\)
extends over a collar and induces a diffeomorphism of the pairs
with their specified hypersurface parametrizations. The coordinate
\(\varphi(x)\) identifies this tubular neighborhood with the usual
one in \(\RP^n\). Attaching the complementary disk by \(\varphi\)
therefore gives \(P_\varphi\cong\RP^n\#\Sigma_{\pm a}\), where
the sign depends on the orientation chosen for the disk.

\begin{proposition}[A prescribed round projective hypersurface]\label{thm:projective}
For the pair \((P_\varphi,j_\varphi)\) defined above, the following
are equivalent:
\begin{enumerate}
\item There is a positively curved metric \(G\) on \(P_\varphi\)
for which the prescribed map
\[
                  j_\varphi:(\RP^{n-1},\bar q)\longrightarrow(P_\varphi,G)
\]
is an isometric totally geodesic embedding.
\item \(a=[\varphi]\) belongs to \(E_n\).
\end{enumerate}
With a suitable choice of orientation, the universal cover satisfies
\begin{equation}\label{eq:projective-cover}
                   [\widetilde P_\varphi]=(1-(-1)^n)a
                   \quad\text{in }\Theta_n .
\end{equation}
If the metric in \textup{(i)} is required to have strongly positive
curvature, the corresponding condition is
\([\varphi]\in E_n^{\mathrm{spc}}\).
\end{proposition}

\begin{proof}
Apply Proposition~\ref{prop:marked-double-cover} with
\(b=\varphi\) and \(g=\bar q\). The boundary metric is
\[
                 h_\varphi=(\pi\varphi)^*\bar q=\varphi^*q,
\]
so the path condition is precisely \([\varphi]\in E_n\).
The strongly positive version follows from the same proposition.

To compute the universal cover, glue two disks by \(T_\varphi\).
The quotient map on each disk defines a map to \(P_\varphi\).
The two collar neighborhoods give the two sheets of a covering,
and van Kampen's theorem shows that its total space is simply
connected. Put \(s=\deg A=(-1)^n\). Changing coordinates on the
second disk by \(A^{-1}\) makes the attaching map orientation
preserving. Conjugation by \(A\) multiplies a clutching class by
\(s\), since applying \(A\) to both disks has degree \(s\) on their
union. Our choice of orientation gives
\[
 [A^{-1}T_\varphi]=[A^{-1}\varphi^{-1}A]+[\varphi]=-sa+a .
 \qedhere
\]
\end{proof}

\begin{example}
Let \(\Sigma_\varphi\) be a ten-dimensional Hitchin sphere with
\(\alpha(\Sigma_\varphi)\ne0\). The universal cover of
\(P_\varphi\) is diffeomorphic to
\(S^{10}\), by \eqref{eq:projective-cover}. Nevertheless, there is
no positively curved metric on \(P_\varphi\) for which
\(j_\varphi:(\RP^9,\bar q)\to P_\varphi\) is an isometric
totally geodesic embedding. Such a metric would imply
\(a\in E_{10}\), and Theorem~\ref{thm:clutch} would then give
positive scalar curvature on \(\Sigma_\varphi\), contrary to its
nonzero Dirac index \cite[pp.~44--46]{Hitchin}.
\end{example}

\begin{corollary}\label{cor:odd-projective}
Suppose that \(n\ge7\) is odd and that \(a=[\varphi]\in\Theta_n\)
has odd order. The following are equivalent:
\begin{enumerate}
\item \(P_\varphi\) admits a positively curved metric containing a
closed connected embedded totally geodesic hypersurface.
\item The universal cover of \(P_\varphi\) admits a positively curved
metric containing a closed connected embedded totally geodesic
hypersurface.
\item \(P_\varphi\) admits a positively curved metric for which
\(j_\varphi:(\RP^{n-1},\bar q)\to P_\varphi\) is an isometric
totally geodesic embedding.
\end{enumerate}
\end{corollary}
\begin{proof}
The first condition implies the second by lifting the metric and
taking a connected component of the inverse image of the
hypersurface. Under the second condition,
\eqref{eq:projective-cover} and Theorem~\ref{thm:clutch} give
\(2a\in E_n\). If \(a\) has odd order \(d\), choose an integer
\(k\) with \(2k\equiv1\pmod d\). Since \(E_n\) is a subgroup,
\(a=k(2a)\in E_n\), and Proposition~\ref{thm:projective} gives
the third condition. The third condition immediately implies
the first.

In particular, the result applies to the subgroup of order \(7\)
in \(\Theta_7\). Replacing \(E_n\) by \(E_n^{\mathrm{spc}}\) in the
proof gives
the corresponding equivalence for strongly positive curvature.
\end{proof}

\begin{remark}[Forgetting the parametrization]
Suppose that the image of \(j_\varphi\) is required to be totally
geodesic and intrinsically unit round, but that its parametrization
need not be an isometry from \((\RP^{n-1},\bar q)\). The relevant
subgroup is then the image of the diffeomorphisms commuting with
the antipodal map:
\[
 C_A=\{[c]\in\Theta_n : c\in\Diff^+(S^{n-1}),\ cA=Ac\}.
\]
The manifold \(P_\varphi\) admits a positively curved metric with
the stated properties on the image of \(j_\varphi\) if and only if
\begin{equation}\label{eq:free-projective}
                         a\in E_n+C_A .
\end{equation}
Indeed, every unit round metric on \(\RP^{n-1}\) has the form
\(u^*\bar q\) for a diffeomorphism \(u\) of \(\RP^{n-1}\). This follows
from the simply connected space form theorem, since a free orthogonal
involution is \(-I\). Lift \(u\) to \(c\) commuting with \(A\),
composing on the target with a round reflection if necessary to
preserve orientation. The boundary metric on the cut disk becomes
\((c\varphi)^*q\). Its cap criterion is \(a+[c]\in E_n\). Conversely
each such \(c\) descends to \(u\), and the even collar descends by
\(T_\varphi\).

For \(a\in E_n\), these smooth pairs, considered up to
diffeomorphisms preserving the orientation of the cut disk, are
indexed by \(E_n/(E_n\cap C_A)\). To see this, a disk
diffeomorphism with boundary value \(d\) induces a map of pairs
only if \(dT_\varphi=T_\psi d\).
Then \(c=\psi d\varphi^{-1}\) commutes with \(A\) and
\([c]=[\psi]-[\varphi]\). Conversely this identity of classes gives
\([d]=[\psi^{-1}c\varphi]=0\), so \(d\) extends over the disk,
as a product near the boundary. If the map of pairs is required to
restrict to an isometry of the marked round hypersurfaces, the
orientation-preserving lift \(c\) belongs to
\(\mathrm{SO}(n)\). In that case the models are indexed by \(E_n\)
itself. For \(n\) odd, conjugation by \(A\) negates the class,
so \(2C_A=0\).
\end{remark}

\section{Complete realization and the ambient smooth structure}\label{sec:realization}

The cap theorem and the construction of Section~\ref{sec:construction}
give the realization criterion. We prove it together with a
replacement result that keeps both the smooth manifold and its
embedded hypersurface fixed.

\begin{corollary}[Replacement on the original smooth pair]
\label{cor:original-pair}
Let $(N^{m+1},G)$, $m\ge2$, be complete, connected, and boundaryless,
with nonnegative sectional curvature. Suppose that $H\subset N$ is
a closed connected embedded totally geodesic hypersurface whose
induced metric $h$ has positive sectional curvature. Assume that
\eqref{eq:normal} holds on both sides of $H$, with $S=0$; for a
one-sided hypersurface, impose this condition on its unit normal
double cover. Then $N$ admits a metric of positive sectional
curvature inducing $h$ on $H$ and making $H$ totally geodesic.

More generally, any germ along $H$ of a positively curved metric
that induces $h$ and makes $H$ totally geodesic extends to such a
metric on $N$. If \(G\) has strongly nonnegative curvature and \(h\) has strongly
positive curvature, the new metric can be chosen with strongly
positive curvature. In the assertion with a prescribed germ, that
germ is also required to have strongly positive curvature.
\end{corollary}

Positive sectional curvature of \(G\) along \(H\) is a sufficient
condition for the curvature assumptions of the corollary.
In fact, since \(H\) is totally geodesic, the Gauss and Codazzi
equations give
\[
 \mathrm{Rm}_N(a\nu+X,Y,Y,a\nu+X)
   =a^2\langle R_\nu Y,Y\rangle+\mathrm{Rm}_H(X,Y,Y,X)
\]
for \(X,Y\) tangent. Here \(\mathrm{Rm}(U,V,W,Z)=
\langle R(U,V)W,Z\rangle\). Consequently, positive intrinsic sectional curvature and a positive
definite normal Jacobi operator imply positive sectional curvature
of \(G\) along \(H\).

\begin{proof}[Proof of Theorem~\ref{thm:realization} and Corollary~\ref{cor:original-pair}]
We write \(H\) for the hypersurface and \(h\) for its induced
metric in both statements.

\emph{Compactness.} We first show that \(N\) is compact. Otherwise,
choose a sequence of points escaping every compact set. Taking a
limit of minimizing segments from \(H\) to these points gives a
unit-speed normal ray \(\gamma\) satisfying
\(d(\gamma(t),H)=t\). For a unit parallel field $E$ perpendicular to
$\dot\gamma$, the normal index form on $[0,L]$ applied to
$(1-t/L)E$ is
\[
 \frac1L-\int_0^L(1-t/L)^2 K_N(E\wedge\dot\gamma)\,dt .
\]
The boundary term vanishes by total geodesy. Since $S=0$, the
normal-curvature condition gives, for every sufficiently short $d>0$,
\[
 c=\int_0^d K_N(E\wedge\dot\gamma)\,dt
   =\langle Q_{\gamma(0)}(d)E(0),E(0)\rangle>0.
\]
In the strictly positively curved case the same inequality is
immediate. For $L\ge2d$ the displayed index is at most $L^{-1}-c/4$,
contrary to minimality when $L>4/c$.

\emph{Cutting along the hypersurface.} Cut \(N\) along \(H\).
The boundary of the resulting compact manifold is the unit normal
double cover of \(H\), with the lifted metric and zero second
fundamental form. Since \(N\) is connected, each component of the
cut manifold meets the boundary. The normal-curvature assumption
allows us to apply Theorem~\ref{thm:cap} to every component. Thus
each component is a disk, with a boundary parametrization in which
the induced metric is joined to \(q\) through positively curved
metrics.

If \(H\) is two-sided, the cut manifold has two boundary copies
of \(H\). Since the boundary of each disk is connected, there
are exactly two disks. If \(H\) is one-sided, its unit normal
double cover is connected, and the cut manifold is one disk.
The covering involution \(\tau\) on this boundary is free: it
interchanges the two unit normals over each point of \(H\).
These conclusions prove necessity in Theorem~\ref{thm:realization}.
The strongly positive version follows from the corresponding
assertion of Theorem~\ref{thm:cap}.

\emph{Construction of the ambient manifold.} For sufficiency,
let $\pi:\widetilde H\to H$ be the cover in condition
\textup{(ii)}. Append a path of constant rescalings to the given
path so that its round endpoint $h_1$ has sectional curvature $1$.
Choose an isometry
\[
 b:(S^m,q)\longrightarrow(\widetilde H,h_1),
 \qquad h_b=b^*\pi^*h.
\]
Pulling back the path by $b$ and reversing it gives
$q\leadsto h_b$. Theorem~\ref{thm:construction} provides a
positively curved metric on $D^{m+1}$ with boundary metric $h_b$
and an even collar $dt^2+\rho(t)^2h_b$.

For a covering of degree $1$, glue two copies of this disk by
the identity on their boundaries. The resulting manifold is
diffeomorphic to $S^{m+1}$, and the common boundary, parametrized
by $\pi b$, is isometric to $(H,h)$ and totally geodesic.

For a covering of degree $2$, let $\tau$ be the deck involution
and put $T_b=b^{-1}\tau b$. Identify each boundary point $x$
with $T_bx$. Since $T_b^*h_b=h_b$, the free involution
\[
                       (x,t)\longmapsto(T_bx,-t)
\]
preserves the metric on the signed collar. This metric therefore
descends smoothly to the quotient, and the map
$j(\pi b(x))=[x]$ is an isometric totally geodesic embedding.
Its normal line bundle is the line bundle associated with the
connected double cover $\pi$; hence it is nontrivial. The image
of $j$ is therefore one-sided. Both constructions give strongly
positive curvature when the path has strongly positive curvature.

\emph{Replacement on the original manifold.} To prove
Corollary~\ref{cor:original-pair} in the two-sided case, use the
disk parametrizations obtained by cutting the original \(N\)
along \(H\). Construct the two new metrics with a common even
collar. The original attaching isometry then identifies their
collars smoothly, as in Corollary~\ref{cor:seam}. In the one-sided
case, use the original boundary involution in the quotient
construction. Thus the metric is changed on the given pair
\((N,H)\).

For a prescribed germ in the two-sided case, apply
Corollary~\ref{cor:seam}. In the one-sided case, pull the germ
back to the unit normal double cover and write it in Gaussian
coordinates as \(dt^2+k(t)\). The deck transformation is
\((x,t)\mapsto(\tau x,-t)\), so
\(\tau^*k(t)=k(-t)\). Apply Theorem~\ref{thm:germ} to the cut
disk in its original boundary parametrization. The identity
above ensures that the prescribed germ descends to the original
normal bundle of \(H\).
\end{proof}

The role of completeness can be seen from the local metric
\(dt^2+\cos^2t\,g\) on a short open tube about \(M\).
Its radial sectional curvatures are \(1\), and its tangential
sectional curvatures are \((K_g-\sin^2t)/\cos^2t\). The mixed
curvature terms vanish, so the metric has positive sectional
curvature for sufficiently small \(|t|\). The slice \(t=0\) is
totally geodesic, but the open tube is incomplete.

\begin{corollary}[Homotopy seven-spheres as hypersurfaces]
\label{cor:seven-hypersurface}
Let $M$ be a smooth homotopy seven-sphere, with either orientation.
The following are equivalent.
\begin{enumerate}
\item There exist a Riemannian metric $g$ on $M$, a complete connected
boundaryless Riemannian eight-manifold $(N,G)$ with $\sec_G>0$,
and an isometric embedding $(M,g)\hookrightarrow(N,G)$ whose image
is totally geodesic.
\item $M$ is diffeomorphic to $S^7$.
\item The Eells--Kuiper invariant satisfies $\mu(M)=0$ in
$\mathbb Q/\mathbb Z$.
\end{enumerate}
When these conditions hold, \(N\) can be chosen to be the unit
round sphere \(S^8\), with the image of \(M\) equal to an equator.
\end{corollary}

\begin{proof}
Since $M$ is simply connected, every connected covering of $M$
has degree one. Theorem~\ref{thm:realization} therefore implies
that the first condition forces $M$ to be diffeomorphic to $S^7$.
Conversely, pulling back the round equatorial metric by a
diffeomorphism $M\to S^7$ gives the required embedding in $S^8$.
Eells and Kuiper identify the oriented diffeomorphism classes of
homotopy seven-spheres by the isomorphism
\[
 \mu:\Theta_7\longrightarrow
       \tfrac1{28}\mathbb Z/\mathbb Z
\]
\cite[\S6, pp.~101--103]{EellsKuiper}. Since $\mu(S^7)=0$,
the second and third conditions are equivalent.
\end{proof}

For a homotopy $7$-sphere as the ambient manifold, the corresponding
question is the existence of a closed totally geodesic
$6$-dimensional hypersurface. By Theorem~\ref{thm:clutch}, this
holds precisely for the classes in $E_7$.

\subsection*{The smooth type of the ambient pair}
Set \(n=m+1\). In the two-sided case, the two disk
parametrizations determine an attaching diffeomorphism
\(\varphi:S^{n-1}\to S^{n-1}\). Thus the smooth structure of
the pair depends on the relative boundary parametrization.
In the one-sided case, the universal cover is obtained by gluing
two copies of the disk by \(\tau\). The quotient map on each copy
defines a map to \(N\), and the collar coordinates show that this
is a two-sheeted covering whose deck involution exchanges the
copies. Its total space is simply connected by van Kampen's
theorem, since both disks are simply connected and their common
boundary is connected.

For a compact simply connected ambient manifold of nonnegative
sectional curvature containing an orientable closed totally geodesic
hypersurface, positivity near the hypersurface gives the standard
topological sphere pair by Wu's theorem~\cite{Wu}; see also
\cite[Theorem~A]{CKP}.
Choi, Kim, and Park~\cite[Theorem~1]{CKP} assert the corresponding
classification as a smooth pair. Their proof on p.~571 first
joins a strictly convex approximation to a function of the distance
and then chooses angular coordinates on the two disks. These
steps involve different extension questions.

For the first step, the estimate for the approximation error
controls function values and vanishes to infinite order at the
joining level. It does not by itself control derivatives at that
level, even when the approximation is strictly convex;
Appendix~\ref{sec:smoothing} gives an example.
The smooth convex function in Theorem~\ref{thm:cap} agrees exactly
with a function of the distance on an open collar.

For the angular coordinates, let $b_+$ and $b_-$ be boundary
parametrizations that extend over the two disks. Choose their
orientations so that, after identifying both boundaries with the
hypersurface, the relative parametrization $b_-^{-1}b_+$ preserves
orientation. Choosing the same angular
coordinates on both sides requires this map to extend over a
disk. For $n\ge6$, that condition is
\[
                        [b_-^{-1}b_+]=0\quad\text{in }\Theta_n.
\]
Equality of the normal flow lines in a collar, as used on p.~571
of \cite{CKP}, gives a collar identification. Extension to the
center is a further requirement. For example, the radial
extension $F(rv)=r\psi(v)$ of an orientation-preserving boundary
diffeomorphism can be
differentiable at $0$ only if $\psi(v)=D_0F(v)$ for every unit
vector $v$. Thus a radial extension is smooth at the center only
for a linear boundary map, whereas an arbitrary smooth disk
extension exists precisely when $[\psi]=0$.

Corollary~\ref{cor:stabilizer} identifies the possible gluing
classes with $E_n$. Together with
Corollary~\ref{cor:original-pair}, it shows that the smooth pair
classification asserted in \cite[Theorem~1]{CKP} is equivalent,
for $n\ge6$, to $E_n=\{0\}$.

If there is an isometric reflection fixing the hypersurface
pointwise, it transports a disk parametrization on one side to the
other. The relative boundary diffeomorphism is then the identity
\cite{GorLyt}.

In the one-sided case, suppose that \(\tau\) extends to an
isometric involution of a disk satisfying the hypotheses of
Theorem~\ref{thm:cap}. The equivariant disk parametrization in
that theorem conjugates the involution to an orthogonal map.
A nonzero \(+1\) eigenspace would give a fixed point on the
boundary, contrary to the freeness of \(\tau\). Hence this
orthogonal map is \(-I\), and the quotient pair is
\((\RP^n,\RP^{n-1})\). This condition holds, for example, when
the boundary metric, in the chosen sphere parametrization, can
be joined to \(q\) through antipodal-invariant positively curved
metrics: Theorem~\ref{thm:construction} then provides an invariant
disk metric.

The Einstein equation supplies the reflection needed to identify
the disk markings. The analytic uniqueness and reflection
principle used here are classical; see
\cite[Proposition~5 and Remark~7]{Koiso}.

\begin{samepage}
\begin{corollary}[Einstein ambient metrics]\label{cor:einstein-realization}
Let $(N^{m+1},G)$, $m\ge2$, be complete, connected, and
boundaryless, with positive sectional curvature, and suppose
that $H\subset N$ is a closed connected embedded totally
geodesic hypersurface. If \(G\) is Einstein, then
\[
 (N,H)\cong
 \begin{cases}
 (S^{m+1},S^m),&\text{if \(H\) is two-sided},\\
 (\RP^{m+1},\RP^m),&\text{if \(H\) is one-sided}.
 \end{cases}
\]
Here \(\cong\) denotes a diffeomorphism of smooth pairs.
If the induced metric on \(H\) is also Einstein, then both
metrics have constant sectional curvature
\cite[Theorem~B(a)]{Koiso}.
\end{corollary}
\end{samepage}

\begin{proof}
The proof of Theorem~\ref{thm:realization} shows that $N$ is
compact. Its universal Riemannian cover $\widetilde N$ contains
a connected lift $\widetilde H$ of $H$ separating two disks
$W_+$ and $W_-$. In the two-sided case, \(N\) itself is simply connected; in
the one-sided case, the universal cover has degree \(2\). Write
$\Ric_{\widetilde G}=\lambda\widetilde G$.

Einstein metrics are analytic in harmonic coordinates
\cite[Theorem~5.2]{DK}. The hypersurface $\widetilde H$ is analytic because
it is locally the exponential image of its tangent hyperplane.
In analytic Gaussian coordinates, write
$\widetilde G=dt^2+h(t)$. The tangential Einstein equation is
\[
 h''=2\Ric_{h(t)}-2\lambda h
       +h'h^{-1}h'-\tfrac12\tr(h^{-1}h')h'.
\]
This equation is invariant under $t\mapsto-t$. The two families \(h(t)\) and \(h(-t)\) have the same initial
data because \(h'(0)=0\). Successive differentiation of the
Einstein equation shows that all their normal Taylor coefficients
agree. Indeed, the equation differentiated $j$
times expresses $h^{(j+2)}(0)$ in terms of normal derivatives
of order at most $j+1$ and their tangential derivatives.
Analyticity therefore gives $h(t)=h(-t)$, so the normal
reflection is a local isometry.

This local isometry extends globally on the complete simply
connected cover. To see this, a germ with value $y$ and
differential $A$ at $x$ continues on a normal ball by
$\exp_y\circ A\circ\exp_x^{-1}$. The analytic tensors
$\exp_x^*\widetilde G$ and
$(\exp_y\circ A)^*\widetilde G$ agree near zero and hence
on the whole connected tangent space, since completeness
defines both exponential maps everywhere. Thus the continuation
is an isometry on every sufficiently small normal ball.
Continue the germ along a path by covering the path with finitely
many such balls. A local isometry is determined by its value and
differential at one point. Applying this uniqueness on a
subdivision of a path homotopy shows that continuation is
independent of the path within its homotopy class. Simple
connectivity therefore gives a global isometry \(r\). Its square
has the identity germ along $\widetilde H$, and hence is the
identity. It fixes $\widetilde H$ pointwise and exchanges
$W_+$ and $W_-$. Choose a disk parametrization of \(W_+\) that preserves a
boundary collar, and use its composition with \(r\) to parametrize
\(W_-\). Their boundary values agree. They therefore identify
\((\widetilde N,\widetilde H)\) with the standard sphere and
equator.

Suppose now that $H$ is one-sided, and let $d$ be the deck
involution. It exchanges the disk sides. The conjugate
$drd^{-1}$ has the same local normal-reflection germ as $r$,
so $d$ and $r$ commute. The isometric involution $rd$ preserves
$W_+$ and restricts to the covering involution $\tau$ on its
boundary. The equivariant assertion of Theorem~\ref{thm:cap} provides
a disk parametrization conjugating \(rd\) to an orthogonal
involution. Its $+1$ eigenspace is zero because
$\tau$ is free on the boundary. It is therefore $-I$.
The quotient of the disk obtained by identifying antipodal
boundary points is the standard projective pair, proving
the one-sided assertion.

Finally, suppose the induced metric $h=h(0)$ is Einstein,
and write $\Ric_h=(m-1)\kappa h$, with $\kappa$ constant.
The scalar Gauss equation gives
\[
 m(m-1)\kappa
 =\operatorname{scal}_h
 =\operatorname{scal}_{\widetilde G}
          -2\Ric_{\widetilde G}(\nu,\nu)
 =(m-1)\lambda.
\]
Thus $\lambda=m\kappa$, and $\kappa>0$ by the positivity of
the induced sectional curvature. The Einstein metric
\[
 dt^2+\cos^2(\sqrt\kappa\,t)h
\]
has the same constant and the same Cauchy data. Analytic
uniqueness identifies it with the normal-exponential pullback
of $\widetilde G$ for
$|t|<t_0=\pi/(2\sqrt\kappa)$: both pullback tensors are
analytic there and agree near $t=0$. For a tangent two-plane
$\sigma$ its sectional curvature is
\[
 \kappa+\frac{K_h(\sigma)-\kappa}
                  {\cos^2(\sqrt\kappa\,t)}.
\]
Completeness extends all these normal geodesics to $t=t_0$.
Their images for $0\le t\le t_0$ form a compact set, on which
ambient sectional curvature is bounded. The displayed formula
forces $K_h(\sigma)=\kappa$ for every $\sigma$. The ambient
metric is consequently of constant curvature near
$\widetilde H$, and analyticity extends that identity
throughout $\widetilde N$, and hence $N$. This is the totally
geodesic case of Koiso's theorem~\cite[Theorem~B(a)]{Koiso}.
\end{proof}

\section{Pinching along paths of metrics}\label{sec:width}

Throughout this section, $n\ge6$ unless otherwise stated. We first
establish the basic properties of the width $w_n$ defined in
\eqref{eq:width}. Recall that $p(g)=\min\sec_g/\max\sec_g$ is the
global pinching ratio of a positively curved metric. It is continuous
in the $C^2$ topology and is unchanged by pullback or multiplication
of the metric by a positive constant.

\begin{proposition}\label{prop:width-laws}
The definition of $w_n(a)$ is independent of the diffeomorphism
$\varphi$ representing $a\in\Theta_n$ and of the round metric $q$.
It has the following properties.
\begin{enumerate}
\item[\textup{(i)}] For every $a\in\Theta_n$, one has $0\le w_n(a)\le1$.
Moreover, $w_n(0)=1$, and $w_n(a)>0$ if and only if $a\in E_n$.
\item[\textup{(ii)}] For $a,b\in\Theta_n$,
\begin{equation}\label{eq:width-laws}
 w_n(-a)=w_n(a),\qquad
 w_n(a+b)\ge\min\{w_n(a),w_n(b)\}.
\end{equation}
In particular $w_n(ka)\ge w_n(a)$ for $k\in\mathbb Z$, with
equality if $k$ is relatively prime to the order of $a$.
\item[\textup{(iii)}] The sets
\[
 E_n(\delta)=\{a\in\Theta_n:w_n(a)>\delta\},\qquad 0\le\delta<1,
\]
form a decreasing family of subgroups of $\Theta_n$, with
$E_n(0)=E_n$. A class $[\varphi]$ belongs to $E_n(\delta)$ if
and only if $q$ can be joined to $\varphi^*q$ by a path along
which $p>\delta$.
\end{enumerate}
The supremum in \eqref{eq:width} is unchanged if it is taken only
over smooth paths that are constant near both endpoints.
\end{proposition}

\begin{proof}
An isotopy from $\varphi$ to another representative gives a path
of round metrics between the corresponding pullbacks of $q$.
Appending this path does not change the minimum pinching.
Any other round metric can be written as $q'=c\zeta^*q$, where
$c>0$ and $\zeta$ preserves orientation; an orientation-reversing
$\zeta$ can be composed with a round reflection. Applying
$c\zeta^*$ to a path from $q$ to $\varphi^*q$ gives a path from
$q'$ to $(\zeta^{-1}\varphi\zeta)^*q'$ with the same pinching.
Since $\Theta_n$ is abelian, conjugation does not change the class
represented by $\varphi$.

Every path occurring in \eqref{eq:width} has a positive minimum
pinching, since its parameter interval is compact. This proves
the assertion about $E_n$, and the constant path gives $w_n(0)=1$.
Reversing a path from $q$ to $\varphi^*q$ and pulling it back by
$\varphi^{-1}$ gives a path representing $-a$. To prove the
inequality for addition, let $\gamma$ join $q$ to $\varphi^*q$
and let $\eta$ join $q$ to $\psi^*q$. Follow $\eta$ by
$\psi^*\gamma$. This path ends at $(\varphi\psi)^*q$, and its
minimum pinching is the smaller of the two original minima.
Taking suprema proves \eqref{eq:width-laws}.

Repeated addition, together with the identity for $-a$, gives
$w_n(ka)\ge w_n(a)$. If $k$ is relatively prime to the order of
$a$, choose an integer $\ell$ with $\ell ka=a$ and apply the
same inequality to $ka$. This gives equality. The identities in
\eqref{eq:width-laws} also show that each $E_n(\delta)$ is a
subgroup. The remaining assertions in \textup{(iii)} follow
directly from the definition of the supremum.

Finally, fix a path and choose $\delta$ below its minimum
pinching. Its image has a cover by convex neighborhoods contained
in the open set $\{p>\delta\}$. Subdividing the parameter
interval sufficiently finely and interpolating linearly gives a
piecewise linear path in this set with the same endpoints.
Reparametrize each segment smoothly so that it is constant near
its endpoints. The resulting path is smooth, is constant near
the two original endpoints, and still has $p>\delta$.
\end{proof}

\subsection*{Ricci flow and convergence to round metrics}
We use the convention
\[
                 R_{ijkl}=\langle R(e_i,e_j)e_l,e_k\rangle
\]
for an algebraic curvature tensor. Let $\mathcal C$ denote the closed convex cone
of tensors with nonnegative complex sectional curvature. This is
equivalent to nonnegative isotropic curvature after taking the
product with \(\R^2\), a condition also called weakly
$\mathrm{PIC2}$. For \(m\ge4\), membership in $\mathcal C$ is
characterized by the inequalities
\begin{equation}\label{eq:fourframe}
 \begin{aligned}
 \Phi_{\lambda,\mu}(R)
   &=R_{1313}+\lambda^2R_{1414}+\mu^2R_{2323}
     +\lambda^2\mu^2R_{2424}-2\lambda\mu R_{1234}\ge0
 \end{aligned}
\end{equation}
for every orthonormal four-frame and every
\(\lambda,\mu\in[-1,1]\). The cone is preserved by Hamilton's
curvature reaction and by Ricci flow \cite{BS,BSweak}.

Weakly quarter-pinched curvature tensors belong to $\mathcal C$.
Indeed, if the sectional curvatures at a point lie in \([k/4,k]\),
Berger's estimate gives
\(|R_{1234}|\le(2/3)(k-k/4)=k/2\). In the four-frame test for
\(\mathcal C\), it follows that
\begin{equation}\label{eq:berger-fourframe}
 \begin{aligned}
 \Phi_{\lambda,\mu}(R)
 &\ge \frac{k}{4}\bigl((1+\lambda^2)(1+\mu^2)-4|\lambda\mu|\bigr)\\
 &=\frac{k}{4}\bigl((1-|\lambda\mu|)^2+(|\lambda|-|\mu|)^2\bigr)\ge0 .
 \end{aligned}
\end{equation}

\begin{lemma}\label{lem:complex-flow}
Let \(g\) be a metric on a smooth homotopy \(m\)-sphere, where
\(m\ge4\). Suppose that \(K_g>0\) and \(R_g\in\mathcal C\).
Then the Ricci flow has curvature in the interior of
\(\mathcal C\) at every positive time. The normalized flow
preserves positive sectional curvature and converges smoothly
to a round metric.
\end{lemma}
\begin{proof}
Run the unnormalized flow on \([0,2\tau]\), choosing \(\tau>0\)
small enough that sectional curvature remains positive. The
curvature tensor remains in \(\mathcal C\). At time \(\tau\)
the metric is locally irreducible, since a local product has
mixed two-planes of zero sectional curvature. If the metric is
locally symmetric, positive sectional curvature forces it to
have rank one. Of the compact simply connected symmetric spaces
of rank one, only the round spheres have the cohomology of a
sphere \cite[Ch.~3]{Besse}.

In the nonsymmetric case, Berger's holonomy theorem gives the
full holonomy group \(\mathrm{SO}(m)\); we check the alternatives
as in \cite[proof of Proposition~11]{BSweak}. Positive Ricci
curvature excludes the Ricci-flat holonomy groups. Unitary
holonomy would give a nonzero parallel two-form and hence a
nonzero harmonic two-form, contrary to \(H^2(S^m;\R)=0\).
Holonomy \(\mathrm{Sp}(j)\mathrm{Sp}(1)\) in dimension
\(4j\ge8\) would similarly give a nonzero parallel four-form,
contrary to \(H^4(S^{4j};\R)=0\). In dimension \(4\), this
last group is \(\mathrm{SO}(4)\) itself.

Fix \(\lambda,\mu\). At any positive time, parallel transport
preserves the set of orthonormal four-frames on which
\(\Phi_{\lambda,\mu}\) vanishes \cite[Proposition~9]{BSweak}.
As in \cite[Proposition~10]{BSweak}, full holonomy implies that
if one such frame existed, then the two frames obtained by
cyclically permuting \(e_1,e_2,e_3\) would have the same
property. Set \(K_{ij}=R_{ijij}\). Adding the three equations
and using the first Bianchi identity gives
\[
 0=(1+\mu^2)\bigl(K_{12}+K_{13}+K_{23}
                   +\lambda^2(K_{14}+K_{24}+K_{34})\bigr)>0 .
\]
This contradiction shows that
\(R(\tau)\in\operatorname{int}\mathcal C\). In the locally
symmetric case, the metric is round and satisfies these strict
inequalities directly.

We next show that the strict inequalities persist. Reset the time
origin to a time when the curvature lies in the interior of
\(\mathcal C\), and choose \(b>0\) so that
\(R-bI\in\mathcal C\), where \(I\) is the curvature tensor of
constant sectional curvature \(1\). On a compact time interval
with bounded curvature, put \(b(t)=be^{-Ct}\). If \(\ell\) is
a supporting functional for \(\mathcal C\), normalized by
\(\ell(I)=1\), then at a point where
\(\ell(R-b(t)I)=0\) the reaction term satisfies
\[
 \ell(Q(R))+Cb(t)
 \ge \ell(Q(R-b(t)I))+(C-C_0)b(t)\ge0 .
\]
Here \(Q\) denotes Hamilton's curvature reaction. The constant
\(C_0\) can be chosen uniformly: the normalized supporting
functionals form a bounded set, since \(I\) lies in the interior
of \(\mathcal C\), and \(Q\) is Lipschitz on bounded sets.
The invariance of \(\mathcal C\) gives the final inequality
when \(C\ge C_0\). The tensor maximum principle now yields
\(R(t)-b(t)I\in\mathcal C\). In particular, taking
\(\lambda=\mu=0\) in \eqref{eq:fourframe} gives
\(K(t)\ge b(t)>0\). The initial choice of \(\tau\) was
arbitrary. Thus the curvature lies in the interior of
\(\mathcal C\) at every positive time. Positive rescaling
preserves these inequalities, and \cite[Theorem~3]{BS} gives
smooth convergence of the normalized flow to a round metric.
\end{proof}

\begin{lemma}[Ricci flow near the quarter-pinching threshold]\label{lem:round-basin}
For every $m\ge4$ there is an $\epsilon(m)\in(0,1/8)$ such that
the following holds. If $g$ is a positively curved metric on a
smooth homotopy $m$-sphere and
\[
                         p(g)>\tfrac14-\epsilon(m),
\]
then its normalized Ricci flow preserves positive sectional
curvature and converges smoothly to a round metric.

Moreover, on the standard sphere $S^m$, with $m\ge5$, the limit
rescaled to sectional curvature $1$ depends continuously on the
initial metric in this region, with respect to the $C^\infty$
topology.
\end{lemma}

\begin{proof}
We adapt the short-time compactness argument of Petersen and Tao
\cite{PT}. Suppose first that no constant $\epsilon(m)$ gives
the asserted preservation and convergence. Then there are metrics
$(X_i,g_i)$ on smooth homotopy $m$-spheres for which one of these
conclusions fails. After rescaling, we may assume that
$\max\sec_{g_i}=1$ and
\[
 \tfrac14-\delta_i\le\sec_{g_i}\le1,\qquad \delta_i\downarrow0 .
\]
We may also assume that $\sec_{g_i}\ge1/8$.

\emph{Uniform short-time estimates.}
Polarization gives a uniform bound on the curvature tensors,
and Myers' theorem gives a uniform diameter bound.
Since each $X_i$ is simply connected and $\pi_2(X_i)=0$, the
injectivity-radius estimate of Petrunin--Tuschmann
\cite[Theorem~0.4]{PetruninTuschmann} gives a uniform positive lower bound
for the injectivity radii. Indeed,
$\Ric_{g_i}\ge(m-1)g_i/8$ and $\sec_{g_i}\le1$, as required
for that estimate.

The unnormalized Ricci flows therefore exist on a common short
interval $[0,t_0]$ with a uniform curvature bound; see
\cite[Section~2]{PT}. We can choose
$t_0$ so that $\sec_{g_i(t)}\ge1/16$ on this interval. To see
this, write the curvature equation in evolving orthonormal frames as
\(\partial_t R=\Delta R+Q(R)\). If \(|Q(R)|\le C_m\) on the
bounded set under consideration, the tensor maximum principle
preserves the time-dependent convex condition
\(K_R\ge1/8-C_mt\). Reduce \(t_0\), if necessary, until
\(C_mt_0\le1/16\).

We also need a uniform estimate for the distance of the
curvature tensor from $\mathcal C$. Let $R_i(t)$ denote the
curvature tensor in evolving orthonormal frames, and put
\[
 b_i(t)=\frac43\delta_i e^{Ct},\qquad
 S_i(t)=R_i(t)+b_i(t)I,
\]
where $I$ is the tensor of constant sectional curvature $1$.
At the initial time, $S_i(0)$ is weakly quarter-pinched, since
\[
 \tfrac14-\delta_i+\tfrac43\delta_i
       =\tfrac14(1+\tfrac43\delta_i).
\]
Thus $S_i(0)\in\mathcal C$ by
\eqref{eq:berger-fourframe}.

First restrict to a time interval on which $b_i\le1$. The
uniform bound on $R_i$ then gives a uniform bound on $S_i$.
At a boundary point $S_i\in\partial\mathcal C$, let $\ell$
be a supporting functional that is nonnegative on $\mathcal C$
and satisfies $\ell(S_i)=0$. Normalize it by $\ell(I)=1$.
These normalized functionals have uniformly bounded norm because
$I$ lies in the interior of $\mathcal C$. Since $Q$ is
Lipschitz on bounded sets, there is a constant $C_0$, independent
of $i$, such that
\[
 \ell\bigl(Q(R_i)+Cb_iI\bigr)
 \ge \ell\bigl(Q(S_i)\bigr)+(C-C_0)b_i\ge0
 \qquad\text{if }C\ge C_0.
\]
The last inequality follows from invariance of $\mathcal C$
under the curvature reaction equation. Fix such a constant $C$.
Since $\delta_i\to0$, the bound $b_i\le1$ holds on all of
$[0,t_0]$ for sufficiently large $i$. The equation
\[
 (\partial_t-\Delta)S_i=Q(R_i)+Cb_iI
\]
and the tensor maximum principle now give
$S_i(t)\in\mathcal C$ throughout this interval. Consequently,
\[
 \operatorname{dist}(R_i(t),\mathcal C)
       \le b_i(t)|I|=O(\delta_i)
 \qquad(0\le t\le t_0),
\]
with a constant independent of $i$.

\emph{The limit at positive time.}
At time $t_0$, the sectional curvatures have a uniform positive
lower bound and a uniform upper bound. After one uniform rescaling,
\cite[Theorem~0.4]{PetruninTuschmann} gives a uniform positive
lower bound for the injectivity radii of $g_i(t_0)$.
Myers' theorem gives a uniform diameter bound. Together with the
positive-time derivative estimates
\(|\nabla^jR|\le C_jt_0^{-j/2}\), these bounds give smooth
convergence of a subsequence after pullback to a fixed closed
manifold $X$; see \cite[Section~2]{PT}. The pullbacks are by
diffeomorphisms $X\to X_i$, so $X$ is a smooth homotopy sphere.
The limiting metric $g_*$ satisfies
\[
                  K_{g_*}\ge1/16,\qquad R_{g_*}\in\mathcal C .
\]
By Lemma~\ref{lem:complex-flow}, we can choose $\tau>0$ so
that the flow starting at $g_*$ has positive sectional curvature
on $[0,\tau]$ and curvature in the interior of $\mathcal C$
at time $\tau$. Compactness gives a positive lower bound for
the sectional curvature on this interval and for the strict
inequalities at its endpoint. Smooth dependence on the initial
metric now implies that, for all sufficiently large $i$, the
flow starting at $g_i(t_0)$ has the same two properties.
Together with the estimate on $[0,t_0]$, this proves positive
sectional curvature up to time $t_0+\tau$. The preservation
argument in Lemma~\ref{lem:complex-flow} applies from that time
onward, and \cite[Theorem~3]{BS} gives convergence of the
normalized flow to a round metric. Passing between the normalized
and unnormalized flows only rescales the metric by a positive
factor and changes the time parameter. Hence neither conclusion
can fail for these $g_i$, a contradiction.

\emph{Continuous dependence of the round limit.}
Let $g_i\to g$ in the $C^\infty$ topology on $S^m$, where
$m\ge5$ and all these metrics satisfy the stated pinching
bound. Choose a finite time $T$ at which the normalized flow
from $g$ is strictly quarter-pinched. Smooth dependence implies
that $h_i=g_i(T)$ converges smoothly to $h=g(T)$ and is strictly
quarter-pinched for all sufficiently large $i$. Rescale these
metrics by setting
\[
       \widehat h_i=(\max\sec_{h_i})h_i,
       \qquad \widehat h=(\max\sec_h)h.
\]
Then $\widehat h_i\to\widehat h$, and all these metrics have
sectional curvatures in $(1/4,1]$. The family theorem of Farrell,
Gang, Knopf, and Ontaneda \cite[Theorem~1]{FGKO}, applied to
this convergent sequence together with its limit, shows that
their unit-round limits converge as well. Rescaling an initial
metric or starting its flow at a later time does not change
the limit after rescaling to sectional curvature $1$. Thus the
unit-round limits of $g_i$ converge to that of $g$. Since the
$C^\infty$ topology on the space of metrics is metrizable,
this proves the asserted continuity, and hence continuity on
every compact family.
\end{proof}

\begin{proof}[Proof of Corollary~\ref{thm:pin-realization}]
Set $\eta_m=\epsilon(m)$. The necessity follows from
Theorem~\ref{thm:realization}. For the converse, lift $g$ to
the universal cover and run the normalized Ricci flow there.
By hypothesis, this cover is a smooth homotopy sphere. Uniqueness
implies that every deck transformation $\sigma$ remains an
isometry along the flow and at its round limit:
\[
       \sigma^*\widetilde g(t)=\widetilde g(t),\qquad
       \sigma^*g_\infty=g_\infty .
\]
By Lemma~\ref{lem:round-basin}, the flow, followed by its limit
and a positive rescaling, gives a path of positively curved
metrics from the lifted metric $\widetilde g$ to a metric of
constant sectional curvature $1$. Choose an isometry from this
round sphere to $(S^m,q)$. In this parametrization, the reversed
path satisfies the hypotheses of Theorem~\ref{thm:construction}.
We obtain a metric on $D^{m+1}$ whose boundary is totally
geodesic and has the prescribed lifted metric.

If the cover has degree $1$, gluing two copies of the cap by
the identity on their boundaries gives a pair diffeomorphic to
$(S^{m+1},S^m)$. If it has degree $2$, the deck involution is
orthogonal in the chosen parametrization. Its $+1$ eigenspace
is zero, since the action on the sphere is free; hence the
involution is $-I$. The entire path is invariant under this
action. The equivariant construction gives a cap invariant
under the linear antipodal action on the disk. Identifying
antipodal boundary points gives a pair diffeomorphic to
$(\RP^{m+1},\RP^m)$. In each case, the metric induced on the
hypersurface is the original metric $g$.
\end{proof}

\begin{corollary}\label{cor:complex-realization}
Let $(M^m,g)$ be a closed connected manifold with positive
sectional curvature. Consider isometric totally geodesic
embeddings of $(M,g)$ as a hypersurface in a complete connected
manifold of positive sectional curvature without boundary.
\begin{enumerate}
\item[\textup{(i)}] If $m=2$ or $3$, then such an embedding exists if
and only if $|\pi_1(M)|\le2$.
\item[\textup{(ii)}] If $m\ge4$ and $R_g\in\mathcal C$, then such a
realization exists if and only if the universal cover of $M$
is a homotopy sphere and $|\pi_1(M)|\le2$.
\item[\textup{(iii)}] If $m\ge4$ and $R_g\in\operatorname{int}\mathcal C$,
then such a realization exists if and only if $|\pi_1(M)|\le2$.
\end{enumerate}
Whenever such an embedding exists, the smooth pair can be
chosen as in Corollary~\ref{thm:pin-realization}.
\end{corollary}
\begin{proof}
In dimension $2$, Hamilton's normalized Ricci flow preserves
positive Gauss curvature and converges to a round metric
\cite[Theorems~1.3, 3.2, and~3.5]{Ham2}. In dimension $3$, positive sectional curvature
is equivalent to positivity of the curvature operator. The normalized
Ricci flow preserves this condition and converges smoothly to a round
metric \cite[Corollaries~9.7, 17.10, and~17.11]{Ham3}.
In both dimensions, Myers' theorem
implies that the universal cover is compact, and the round
limit identifies it with a sphere. The construction in the
preceding proof is equivariant under the deck transformations
and gives the required realization.

For \textup{(ii)}, apply Lemma~\ref{lem:complex-flow} to the
lifted metric on the covering homotopy sphere and use the same
construction. Under the stronger hypothesis in \textup{(iii)},
\cite[Theorem~3]{BS} already shows that the universal cover is
diffeomorphic to a sphere. The necessity in every case follows
from Theorem~\ref{thm:realization}.
\end{proof}
For $m\ge4$, the pointwise quarter-pinching condition
\[
                 0<K_{\max}(x)/4\le K_{\min}(x)
\]
implies $R_g\in\mathcal C$ by \eqref{eq:berger-fourframe}, so
\textup{(ii)} applies. Under strict pointwise quarter pinching,
the existence criterion reduces to $|\pi_1(M)|\le2$. At the
quarter-pinching threshold, the Fubini--Study metric on $\CP^2$
shows that the condition on the universal cover is necessary.
Also, every positively curved metric on $S^3$ or $\RP^3$ has
the realization described above, whereas no positively curved
lens space with fundamental group of order greater than $2$
has such a realization.

\subsection*{Path components near quarter pinching}
Set $\epsilon_n=\epsilon(n-1)$, with $\epsilon(m)$ as in
Lemma~\ref{lem:round-basin}. Recall the spaces
\[
 \begin{split}
 \mathcal P_n&=\{g\in\cR^{\sec>0}(S^{n-1}):
                         p(g)>\tfrac14-\epsilon_n\},\\
 \mathcal Q_n&=\{h:\sec_h\equiv1\},
 \end{split}
\]
introduced before Corollary~\ref{cor:pinched-components}. Both
carry the $C^\infty$ topology. Let $r(g)$ be the limit of the
normalized Ricci flow starting at $g\in\mathcal P_n$, rescaled
to sectional curvature $1$.

\begin{proposition}\label{prop:round-retraction}
The map $r:\mathcal P_n\to\mathcal Q_n$ is a continuous
retraction and is equivariant under pullback by diffeomorphisms:
\[
 r(\varphi^*g)=\varphi^*r(g),\qquad
 r(h)=h\quad\text{for }h\in\mathcal Q_n.
\]
There is also a continuous choice of orientation-preserving
isometries
\[
 J_h:(S^{n-1},h)\longrightarrow(S^{n-1},q),
 \qquad h\in\mathcal Q_n,
\]
with $J_q=\mathrm{id}$. It induces a bijection
\begin{equation}\label{eq:round-components}
 \pi_0\mathcal Q_n\longrightarrow\Theta_n,
       \qquad [h]\longmapsto[J_h],
\end{equation}
whose inverse sends $[\varphi]$ to $[\varphi^*q]$. Under this
bijection, pullback by an orientation-preserving diffeomorphism
$\varphi$ acts by translation by $[\varphi]$.
\end{proposition}

\begin{proof}
Lemma~\ref{lem:round-basin} gives continuity of $r$.
Uniqueness of Ricci flow gives its equivariance. A unit round
metric is stationary under the normalized flow, so $r$ restricts
to the identity on $\mathcal Q_n$.

The continuous choice of isometries is
\cite[Lemma~1]{FGKO}. We recall the construction. Fix a point
$p\in S^{n-1}$ and an oriented $q$-orthonormal frame at $p$.
Applying Gram--Schmidt to this fixed frame with respect to $h$
gives an oriented $h$-orthonormal frame, continuously in $h$.
Let $A_h:T_pS^{n-1}\to T_pS^{n-1}$ take this frame to the
fixed one. There is a unique isometry $J_h$ fixing $p$ and
having differential $A_h$ there. In normal coordinates it
satisfies
\[
 J_h(\exp_p^h v)=\exp_p^q(A_hv),\qquad |v|_h<\pi.
\]
This formula gives $C^\infty$ continuity away from the antipode
of $p$. A second normal chart based at
$\exp_p^h(\pi e_1(h)/2)$, with the frame obtained by parallel
transport along the joining geodesic, gives continuity near the
antipode as well. These charts cover the sphere. Thus
$h\mapsto J_h$ is continuous, and the construction gives
$J_q=\mathrm{id}$.

Since $J_h^*q=h$, the map in \eqref{eq:round-components} has
the stated inverse. More explicitly, if $h=\varphi^*q$, then
$J_h\varphi^{-1}\in\mathrm{SO}(n)$, so
$[J_h]=[\varphi]$. The same observation shows that the component
$[J_h]$ is independent of the choice of an orientation-preserving
isometry from $h$ to $q$, because $\mathrm{SO}(n)$ is connected.
For an orientation-preserving diffeomorphism $\varphi$,
$J_h\varphi$ is an isometry from $\varphi^*h$ to $q$.
Consequently,
\[
             [J_{\varphi^*h}]=[J_h]+[\varphi],
\]
which proves the translation formula.
\end{proof}

\begin{proof}[Proof of Corollary~\ref{cor:pinched-components}]
Pullback preserves the pinching ratio. If $\varphi_t$ is an
isotopy, then $t\mapsto\varphi_t^*g$ is a path in
$\mathcal P_n$ for every $g\in\mathcal P_n$. Thus pullback
induces an action of $\Theta_n$ on $\pi_0\mathcal P_n$.
Suppose that $[\varphi]$ fixes the component of a metric $g$.
There is then a path in $\mathcal P_n$ from $g$ to
$\varphi^*g$. Applying $r$ gives a path in $\mathcal Q_n$
from $r(g)$ to $\varphi^*r(g)$. Under
\eqref{eq:round-components}, the two endpoints differ by
translation by $[\varphi]$. Since they belong to the same
component, $[\varphi]=0$. This proves that the action is free.

The retraction $r$ makes the inclusion
$\pi_0\mathcal Q_n\to\pi_0\mathcal P_n$ injective.
Every round metric can be rescaled to have sectional curvature
$1$ along a path with pinching ratio $1$. Therefore the
components of $\mathcal P_n$ that contain a round metric are
in bijection with $\pi_0\mathcal Q_n$, and their number is
$|\Theta_n|$. For $n=7$, this number is $28$ by \cite{KM}.

Finally, suppose that a path $\gamma$ from $g$ to
$\varphi^*g$ satisfied
$\min_t p(\gamma_t)>1/4-\epsilon_n$. The path would lie in
$\mathcal P_n$, so $[\varphi]$ would fix its component.
The freeness just proved would give $[\varphi]=0$. This proves
the asserted pinching bound for arbitrary endpoints.
\end{proof}

\begin{proof}[Proof of Theorem~\ref{thm:width}]
Apply Corollary~\ref{cor:pinched-components} to each path from
$q$ to $\varphi^*q$, with $[\varphi]\ne0$, and take the
supremum of its minimum pinching ratio. If no such path exists,
then $w_n([\varphi])=0$ by definition. In either case,
$w_n([\varphi])\le1/4-\epsilon_n$.
\end{proof}

\begin{remark}[A product description]\label{rem:round-product}
Let $F_n=r^{-1}(q)$. The choice of isometries in
Proposition~\ref{prop:round-retraction} gives a homeomorphism
\[
                 \mathcal P_n\cong\mathcal Q_n\times F_n.
\]
The maps in the two directions are
\[
 \begin{aligned}
 g&\longmapsto
      \bigl(r(g),(J_{r(g)}^{-1})^*g\bigr),\\
 (h,k)&\longmapsto J_h^*k.
 \end{aligned}
\]
Indeed, equivariance gives
\[
 r\bigl((J_{r(g)}^{-1})^*g\bigr)=q,
 \qquad r(J_h^*k)=J_h^*q=h.
\]
The displayed maps are therefore well defined, continuous, and
mutually inverse. This homeomorphism depends on the point and
frame used to choose $J_h$.

The component count in Corollary~\ref{cor:pinched-components}
concerns metrics on the fixed smooth sphere. All the metrics in
$\mathcal Q_n$ belong to one orbit under diffeomorphisms.
In the full space $\cR^{\sec>0}(S^{n-1})$, the components
containing a round metric are indexed by $\Theta_n/E_n$, as in
Corollary~\ref{cor:stabilizer}.
\end{remark}

\subsection*{Families of metrics and sphere bundles}
The retraction and the continuous choice of isometries give a
criterion for a family of round metrics to extend over a cone. For a space $X$, write
\[
 C X=(X\times[0,1])/(X\times\{1\}),
\]
and identify $X$ with the base $X\times\{0\}$ of this cone.

\begin{corollary}\label{cor:family-width}
Let $n\ge6$, let $X$ be a compact Hausdorff space, and let
$x\mapsto\varphi_x$ be a continuous map from $X$ to
$\Diff^+(S^{n-1})$. The following are equivalent.
\begin{enumerate}
\item[\textup{(i)}] The family $x\mapsto\varphi_x^*q$ extends to a
continuous family of positively curved metrics on $C X$, all
satisfying $p>1/4-\epsilon_n$.
\item[\textup{(ii)}] The map $x\mapsto\varphi_x$ is homotopic in
$\Diff^+(S^{n-1})$ to a map with image in a single right coset
$\mathrm{SO}(n)J$, for some $J\in\Diff^+(S^{n-1})$.
\item[\textup{(iii)}] The family $x\mapsto\varphi_x^*q$ extends to a
continuous family of unit round metrics on $C X$.
\end{enumerate}
If $\varphi_{x_0}=\mathrm{id}$ for some $x_0\in X$, then
$J=\mathrm{id}$ can be used in \textup{(ii)}.
\end{corollary}
\begin{proof}
Assume \textup{(i)}. Apply the retraction from
Proposition~\ref{prop:round-retraction} to the family on $C X$,
and denote the resulting round metrics by $r_z$. The same
proposition gives a continuous family of isometries satisfying
\[
 J_z^*q=r_z,\qquad J_z=\mathrm{id}\quad\text{if }r_z=q.
\]
For $x$ in the base of the cone, set
\[
       O_x=J_x\varphi_x^{-1}\in\mathrm{SO}(n),\qquad
       \varphi_x=O_x^{-1}J_x.
\]
Moving from the base to the vertex of the cone gives a homotopy
from $x\mapsto J_x$ to the constant map with value $J_*$ at
the vertex. Multiplication on the left by $O_x^{-1}$ gives a
homotopy from $\varphi_x$ to a map into $\mathrm{SO}(n)J_*$.
This proves \textup{(ii)}.

If $\varphi_{x_0}=\mathrm{id}$, then $J_{x_0}=\mathrm{id}$.
The segment of the cone joining $x_0$ to the vertex gives a
path from the identity to $J_*$. Reverse this path and multiply
it on the left by $O_x^{-1}$. Appending the resulting homotopy
moves the image from $\mathrm{SO}(n)J_*$ into
$\mathrm{SO}(n)$, proving the last assertion.

To prove \textup{(ii)}$\Rightarrow$\textup{(iii)}, pull $q$
back along the given homotopy. At the final parameter, all
pullbacks equal $J^*q$, since $\mathrm{SO}(n)$ preserves $q$.
The family therefore descends to $C X$. Finally,
\textup{(iii)} implies \textup{(i)} because unit round metrics
have pinching ratio $1$.
\end{proof}

\begin{remark}[Invariant metrics and free involutions]
Let $\sigma$ be a fixed-point-free involution of $S^{n-1}$.
If it preserves a metric with $p>1/4-\epsilon_n$, then it is
smoothly conjugate to the antipodal map. Indeed, uniqueness of
Ricci flow implies that $\sigma$ preserves every metric along
the flow and its round limit. An isometry from that limit to
$(S^{n-1},q)$ conjugates $\sigma$ to an orthogonal involution.
Such an involution has no $+1$ eigenvector, because its action
on the unit sphere is free, and hence it equals $-I$.
\end{remark}

\begin{corollary}[Sphere bundles]\label{cor:sphere-bundle}
Let $E\to B$ be a smooth $S^m$-bundle, where $m\ge5$ and
$B$ is paracompact and Hausdorff. Assume that the transition
maps are continuous in the $C^\infty$ topology. Then the
following are equivalent.
\begin{enumerate}
\item[\textup{(i)}] The fibers admit a continuous family of metrics
with $K>0$ and $p>1/4-\epsilon(m)$.
\item[\textup{(ii)}] The bundle $E\to B$ is isomorphic to the unit
sphere bundle of a Euclidean vector bundle of rank $m+1$.
\end{enumerate}
Here continuity of the metrics is understood in the $C^\infty$
topology in each local trivialization. If the sphere bundle is
oriented, its structure group reduces to $\mathrm{SO}(m+1)$.
On any subset where the given metrics are unit round, the
reduction agrees with the one defined by those metrics.
\end{corollary}
\begin{proof}
Let $r(g)$ be the round limit from
Lemma~\ref{lem:round-basin}, rescaled to sectional curvature
$1$. Uniqueness of Ricci flow implies
\[
             r(\psi^*g)=\psi^*r(g),\qquad r(q)=q.
\]
Apply this continuous map to the metrics on the fibers in each
local trivialization. The resulting round metrics agree on
overlaps, since the transition maps act by pullback.

For each $b\in B$, consider the isometries from the unit round
sphere to the fiber over $b$ with its new round metric. These
spaces form a principal $\mathrm{O}(m+1)$-bundle. To construct
local sections, fix a point and a frame in a local sphere
trivialization, orthonormalize the frame for the round metric,
and choose the isometry determined by these data. The
normal-coordinate formula in the proof of
Proposition~\ref{prop:round-retraction} shows that this isometry
depends continuously on $b$. The vector bundle associated to the
standard representation of $\mathrm{O}(m+1)$ is a Euclidean
vector bundle whose unit sphere bundle is $E$.

If $E$ is oriented, use oriented frames to obtain a reduction
to $\mathrm{SO}(m+1)$. Since $r$ fixes unit round metrics,
the reduction has the stated relative property. Conversely,
the Euclidean metric on a vector bundle induces unit round
metrics on its unit sphere bundle, and these have $p=1$.
\end{proof}
For strictly quarter-pinched metrics on the fibers, the
orthogonal reduction was proved by Farrell, Gang, Knopf, and
Ontaneda \cite{FGKO}. The pinching bound below $1/4$ here
comes from Lemma~\ref{lem:round-basin}.

\begin{remark}[Pointwise pinching with a scalar-curvature ratio bound]
Lemma~\ref{lem:round-basin} has a pointwise version if one
also controls the variation of the scalar curvature. Fix
$m\ge4$ and $L\ge1$. There is an
$\epsilon(m,L)\in(0,1/8)$ with the following property. Suppose
that a metric on a smooth homotopy $m$-sphere has positive
scalar curvature, that its maximum scalar curvature is at most
$L$ times its minimum, and that
\[
 K_{\min}(x)>\bigl(\tfrac14-\epsilon(m,L)\bigr)K_{\max}(x)
\]
at every point. Then its normalized Ricci flow preserves
positive sectional curvature and converges smoothly to a round
metric.

To prove this, take a contradiction sequence satisfying
$K_{\min}\ge(1/4-\delta_i)K_{\max}$, with
$\delta_i\downarrow0$, and normalize each metric so that
its maximum scalar curvature is $1$. The scalar-curvature
assumption gives $K_{\max}\ge1/(Lm(m-1))$. For
$\delta_i\le1/8$, we have $K_{\min}\ge K_{\max}/8>0$;
also, $K_{\max}\le1/2$, since scalar curvature is twice the
sum of the sectional curvatures of an orthonormal basis.
Thus the sectional curvatures have uniform positive lower and
finite upper bounds. Adding $(4\delta_i/3)I$ gives a weakly
quarter-pinched tensor at each point, because
\[
        \frac34\left(\frac{4\delta_i}{3}\right)
                  -\delta_i K_{\max}\ge0.
\]
The compactness and convergence argument of
Lemma~\ref{lem:round-basin} now applies without further changes.
\end{remark}

\subsection*{Primary decomposition and dimension seven}
For $a\ne0$, write $a=\sum_p a_p$ for its primary decomposition
in the finite abelian group $\Theta_n$; thus $a_p$ has order a
power of the prime $p$. Proposition~\ref{prop:width-laws} gives
\begin{equation}\label{eq:primary}
              w_n(a)=\min_{p\mid\operatorname{ord}(a)}w_n(a_p).
\end{equation}
The inequality for sums gives the lower bound. By the Chinese
remainder theorem, each $a_p$ is an integer multiple of $a$,
so the inequality for multiples gives
$w_n(a)\le w_n(a_p)$ for every $p$. This proves the reverse
inequality in \eqref{eq:primary}.

\begin{samepage}
\begin{corollary}\label{cor:width-seven}
Under the identification $\Theta_7\cong\mathbb Z/28$, one has
\[
 \begin{split}
 E_7(\delta)=\{0\}
   &\quad\Longleftrightarrow\quad
       w_7(14)\le\delta\ \text{and}\ w_7(4)\le\delta
       \qquad(0\le\delta<1),\\
 \max_{a\ne0} w_7(a)&=\max\{w_7(14),w_7(4)\}.
 \end{split}
\]
More precisely, let
\[
             u_2=w_7(14),\qquad u_4=w_7(7),\qquad u_7=w_7(4).
\]
Then $u_4\le u_2$, and the width of a class is determined by
its order as follows:
\[
\begin{array}{c|cccccc}
 \operatorname{ord}(a)&1&2&4&7&14&28\\ \hline
 w_7(a)&1&u_2&u_4&u_7&\min(u_2,u_7)&\min(u_4,u_7).
\end{array}
\]
Consequently, the following are equivalent:
\begin{enumerate}
\item[\textup{(i)}] Every homotopy $7$-sphere admitting a positively
curved metric with a closed totally geodesic hypersurface is
diffeomorphic to $S^7$.
\item[\textup{(ii)}] $w_7(14)=w_7(4)=0$.
\end{enumerate}
\end{corollary}
\end{samepage}

\begin{proof}
Kervaire and Milnor proved that \(\Theta_7\cong\Z/28\)
\cite{KM}. Every even-order subgroup contains the unique
element of order $2$, namely $14$, and every nonzero odd-order
subgroup is the subgroup $\langle4\rangle$ of order $7$.
Apply this observation to $E_7(\delta)$ to obtain the first
equivalence. If $a\ne0$, the same observation applied to
$\langle a\rangle$ shows that either $14$ or $4$ is a
multiple of $a$. Its width is therefore at least $w_7(a)$,
by Proposition~\ref{prop:width-laws}, which proves the formula
for the maximum. Taking $\delta=0$ and applying
Theorem~\ref{thm:clutch} gives the final equivalence.

For the table, Proposition~\ref{prop:width-laws} shows that
generators of the same cyclic subgroup have equal width.
The identity $2\cdot7=14$ gives $u_4\le u_2$, and
\eqref{eq:primary} gives the entries for elements of orders
$14$ and $28$.
\end{proof}

Gromoll proved a differentiable sphere theorem under a
dimension-dependent global pinching condition \cite[p.~370]{Gromoll}.
The width in \eqref{eq:width} measures the pinching along a
path of metrics on the sphere used to attach the two disks.
The optimal pinching of an individual manifold is discussed in
Remark~\ref{rem:individual-pinching}.

The two conditions in Corollary~\ref{cor:width-seven} can also
be written using explicit diffeomorphisms of $S^6$. Let
$\mathbb H$ denote the quaternions and identify
\[
 S^6=\{(p,w)\in\operatorname{Im}\mathbb H\oplus\mathbb H:
                             |p|^2+|w|^2=1\}.
\]
The Blakers--Massey map $b:S^6\to S^3\subset\mathbb H$ is
\[
 b(p,w)=
 \begin{cases}
  (w/|w|)e^{\pi p}(\overline w/|w|), & w\ne0,\\
  -1, & w=0.
 \end{cases}
\]
The map
\[
 \sigma(p,w)=\bigl(b(p,w)p\,b(p,w)^{-1},
                   b(p,w)w\,b(p,w)^{-1}\bigr)
\]
is a diffeomorphism representing a generator of $\Theta_7$
\cite{DMR}; see also \cite[\S2]{ADPR}.
To see smoothness at $w=0$, note that
$\sin(\pi|p|)/(1-|p|^2)$ extends smoothly across $|p|=1$.
The equivariance of $b$ under simultaneous conjugation by unit
quaternions gives $b\circ\sigma=b$. It follows that the
inverse of $\sigma$ is simultaneous conjugation by $b^{-1}$.

The two round metrics relevant to
Corollary~\ref{cor:width-seven} are $(\sigma^{14})^*q$ and
$(\sigma^4)^*q$. They can be expressed directly in terms of
$b$. For $j\ge1$, set $\beta=b^{-1}db$ and
\[
 \beta_j=(b^j)^{-1}d(b^j)
     =\sum_{\ell=0}^{j-1}\operatorname{Ad}_{b^{-\ell}}\beta.
\]
Here $\operatorname{Ad}_u(v)=uvu^{-1}$. Since
$b\circ\sigma=b$, one has
$\sigma^j(x)=b(x)^j x b(x)^{-j}$, where conjugation acts on
both coordinates of $x=(p,w)$. Differentiating and using the
orthogonality of conjugation gives, for $Y,Z\in T_xS^6$,
\[
 ((\sigma^j)^*q)_x(Y,Z)=
 \big\langle Y+[\beta_j(Y),x],\,Z+[\beta_j(Z),x]\big\rangle.
\]
The brackets denote quaternionic commutators in each coordinate.
Thus Corollary~\ref{cor:width-seven} says that $E_7=0$ if and
only if neither of these two round metrics can be joined to
$q$ through metrics of positive sectional curvature.

\begin{remark}[Pinching of an individual manifold]
\label{rem:individual-pinching}
For a closed manifold $M$ admitting a positively curved metric, set
\[
 \Pi(M)=\sup_{g\in\cR^{\sec>0}(M)}
 \frac{\min\sec_g}{\max\sec_g}.
\]
The number $\Pi(M)$ depends only on the diffeomorphism type
of $M$, since pullback preserves the pinching ratio. The round
metric realizes $\Pi(S^n)=1$.
By Petersen--Tao's almost quarter-pinching theorem
\cite[Theorem~1.1]{PT}, for each $n\ge6$ there is
$\eta_n\in(0,1/8)$ such that
\[
 \Pi(\Sigma^n)\le \frac14-\eta_n
\]
for every exotic homotopy $n$-sphere $\Sigma^n$ that admits
a positively curved metric. Indeed, if a metric had a larger
pinching ratio, rescaling it to have $\max\sec=1$ would put
it within the range of that theorem. The manifold would then
be diffeomorphic to a sphere or a compact rank-one symmetric
space. Its cohomology excludes every symmetric space in this
list other than the sphere.
\end{remark}

\section{Totally geodesic bordisms}\label{sec:boundary}

Let $H=\tr\II$ denote the mean curvature with respect to the
outward unit normal, where the trace is taken with respect to
the induced boundary metric. The restrictions on a bordism with
totally geodesic boundary follow from the boundary splitting theorem of
Ichida and Kasue \cite{Ichida,Kasue}, using the Bochner argument
in \cite{HangWang}.

\begin{proposition}[Ichida--Kasue boundary splitting]\label{prop:boundary-splitting}
Let $(W^n,G)$, $n\ge2$, be compact and connected, with smooth
disconnected boundary. If $\Ric_G\ge0$ and $H\ge0$, then
$W$ is isometric to a product
\[
                         (B,h)\times[0,L],
\]
where $B$ is a closed connected manifold and $L>0$. In
particular, $\partial W$ has exactly $2$ components, both
totally geodesic and isometric to $(B,h)$.
\end{proposition}

\begin{proof}
Prescribe the boundary value $0$ on one component and $1$ on
all the others, and let $u$ be the harmonic extension. Along
the boundary, $\nabla u=u_\nu\nu$, so the tangential part of
its Hessian is $u_\nu\II$. Since $u$ is harmonic,
\[
                   \frac12\partial_\nu|\nabla u|^2=-Hu_\nu^2.
\]
Integrating the Bochner formula therefore gives
\[
 0=\int_W \bigl(|\Hess u|^2+\Ric_G(\nabla u,\nabla u)\bigr)\,dV
       +\int_{\partial W}Hu_\nu^2\,dA.
\]
Every term is nonnegative, so $\nabla u$ is parallel. Its
length is a positive constant $c$, since the boundary values
are not all equal.

The flow of the unit vector field $\nabla u/c$ increases $u$
at speed $c$. The maximum principle gives $0<u<1$ in the
interior. Thus each trajectory starting on the component where
$u=0$ reaches the boundary where $u=1$ after time $1/c$.
Conversely, following the flow backward from any interior point
reaches the component where $u=0$. The flow therefore identifies
$W$ with $B\times[0,1/c]$, where $B$ is that component.
Because the vector field is parallel, this identification is
an isometry for the product metric.
\end{proof}

\begin{corollary}[Totally geodesic bordisms]\label{cor:bordism}
Let $(M_0^{n-1},g_0)$ and $(M_1^{n-1},g_1)$ be closed
connected positively curved manifolds, where $n\ge3$. Consider
compact Riemannian manifolds $W$ with
\[
                  \partial W=M_0\sqcup M_1,
\]
such that the boundary is totally geodesic and its induced
metrics are $g_0$ and $g_1$.
\begin{enumerate}
\item[\textup{(i)}] No connected such $W$ has positive sectional curvature.
\item[\textup{(ii)}] A connected such $W$ with nonnegative sectional
curvature exists if and only if $(M_0,g_0)$ and $(M_1,g_1)$
are isometric. Every such $W$ is isometric to a metric product.
\item[\textup{(iii)}] A possibly disconnected such $W$ with positive
sectional curvature exists if and only if each $M_i$ is
diffeomorphic to a standard sphere and $g_i$ can be joined to
a round metric through metrics of positive sectional curvature.
\end{enumerate}
\end{corollary}
\begin{proof}
For \textup{(i)} and \textup{(ii)}, apply
Proposition~\ref{prop:boundary-splitting}. A metric product has
mixed two-planes of zero sectional curvature, which proves
\textup{(i)}. Conversely, if the two boundary metrics are
isometric, their product with an interval gives the bordism in
\textup{(ii)}.

For \textup{(iii)}, every component of $W$ meeting the boundary
has only one boundary component, by \textup{(i)}. Theorem~\ref{thm:cap}
shows that it is diffeomorphic to a disk and gives the required
path from its boundary metric to a round metric. Conversely,
Theorem~\ref{thm:construction} fills each prescribed boundary
component by a positively curved disk. Their disjoint union
gives $W$.
\end{proof}

Thus connected nonnegatively curved bordisms with totally geodesic
boundary recover isometry of the boundary metrics. Positive
sectional curvature permits only separate fillings. A distance
comparison under a positive Ricci lower bound and signed
mean-curvature bounds is given in
Appendix~\ref{sec:boundary-distance}.

\section{Mean curvature and convexity}\label{sec:examples}

The weak convexity assumption in the cap theorem cannot be replaced
by positivity of the mean curvature. The examples below also have
isometric, positively curved boundaries, and the sum of the outward
second fundamental forms is positive definite after the boundaries
are identified.

\begin{proposition}\label{prop:cp-mean-convex}
Let \(P\) be \(\CP^m\), \(m\ge2\), \(\mathbb HP^j\),
\(j\ge2\), or the Cayley plane \(\mathbb OP^2\), and put
\(N=\dim_{\R}P\). There is a decomposition
\[
 P=W_0\cup_{S^{N-1}}W_1
\]
and metrics \(g_i\) on \(W_i\), \(i=0,1\), with the following
properties:
\begin{enumerate}
\item[\textup{(i)}] Each \(g_i\) has positive sectional curvature,
and the two metrics induce the same positively curved metric \(h\)
on the common boundary.
\item[\textup{(ii)}] Both boundaries have positive outward mean
curvature, and \(\II_0+\II_1>0\) under their identification.
\item[\textup{(iii)}] The manifold \(W_0\) is a disk. The manifold
\(W_1\) deformation retracts onto \(\CP^{m-1}\),
\(\mathbb HP^{j-1}\), or \(S^8\), respectively.
\end{enumerate}
\end{proposition}

\begin{proof}
Set \(d=2,4,8\) in the complex, quaternionic, and Cayley cases,
respectively. Normalize the symmetric metric on \(P\) so that
\(1\le K\le4\), and fix a point \(p\in P\). The radial curvature
endomorphism has eigenvalues \(1\) and \(4\), with multiplicities
\(N-d\) and \(d-1\). Before the cut locus, the Jacobi fields
that vanish at \(p\) have lengths proportional to \(\sin r\)
and \(\sin(2r)/2\) in these two eigenspaces \cite[Ch.~3]{Besse}.
Consequently, the geodesic sphere of radius \(r\in(0,\pi/2)\)
has principal curvatures, with respect to \(\partial_r\),
\[
 c=\cot r\quad(N-d\text{ times}),\qquad
 c-c^{-1}=2\cot(2r)\quad(d-1\text{ times}).
\]
The trace of its second fundamental form is
\((N-1)c-(d-1)c^{-1}\). It therefore vanishes at the unique
radius satisfying
\[
 c^2=\frac{d-1}{N-1}.
\]
Since \(N>d\), one has \(0<c^2<1\). At this radius, the least
eigenvalue of the Gauss correction on tangent bivectors is
\(c(c-c^{-1})=c^2-1\). The induced metric \(h\) thus satisfies
\[
 K_h\ge1+(c^2-1)=c^2>0.
\]

Let \(W_0\) and \(W_1\) be the closures of the inside and outside
regions. The first is a geodesic ball. Normal polar coordinates
about the cut locus identify the second with its normal disk
bundle. The cut locus is \(\CP^{m-1}\), \(\mathbb HP^{j-1}\),
or \(S^8\), respectively \cite[Ch.~3]{Besse}. Radial contraction in
this bundle gives the required deformation retraction. The two
outward second fundamental forms are opposites, and both have
zero trace.

In inward unit normal coordinates, write the two metrics as
\(dt^2+h_i(t)\), with \(h_i(0)=h\). Choose a smooth cutoff
\(\chi\) supported in this collar and equal to \(1\) near
\(t=0\). For \(\epsilon>0\), replace \(h_i(t)\) by
\[
 h_i(t)-2\epsilon t\chi(t)h.
\]
These perturbations tend to zero in \(C^2\) as \(\epsilon\to0\),
so they preserve positive sectional curvature for sufficiently
small \(\epsilon\). The boundary metric remains \(h\).
Since the outward second fundamental form is \(-h_i'(0)/2\),
the new form is \(\II_i+\epsilon h\). Its trace is
\((N-1)\epsilon>0\), and the sum of the two forms is
\(2\epsilon h>0\).
\end{proof}

\begin{corollary}\label{cor:projective-mean-convex}
No metric of positive sectional curvature on \(\CP^m\),
\(m\ge2\), \(\mathbb HP^j\), \(j\ge2\), or
\(\mathbb OP^2\) admits a closed embedded totally geodesic
hypersurface.
\end{corollary}

\begin{proof}
Each of these projective spaces is simply connected. A connected
component of such a hypersurface would therefore be two-sided
and separate the ambient manifold. The complementary closures
would be positively curved manifolds with totally geodesic
boundary, so Theorem~\ref{thm:cap} would make both of them disks.
Their union would have the homology of a sphere. This contradicts
the nonzero homology in degree \(2\), \(4\), or \(8\),
respectively.
\end{proof}

Thus strict mean convexity and positivity of \(\II_0+\II_1\)
do not suffice for the replacement conclusion of
Corollary~\ref{cor:seam}.

\begin{proposition}[A near-round example]\label{prop:clifford-near-round}
There is a sequence of metrics on \(S^5\) with positive curvature
operator converging smoothly to the unit round metric such that
the Clifford hypersurface \(S^2\times S^2\) is minimal and its
induced metric has positive sectional curvature. Both complementary
closures are diffeomorphic to \(S^2\times D^3\). The metrics can
be chosen to agree with the unit round metric outside any
prescribed neighborhood of the hypersurface.
\end{proposition}

\begin{proof}
Begin with the round metric \(G_0\) on \(S^5(\sqrt2)\) and its
Clifford hypersurface \(N=S^2(1)\times S^2(1)\). In signed unit
normal coordinates, write
\[
 G_0=ds^2+h(s),\qquad h_0=h(0),\qquad B_0=\tfrac12h'(0).
\]
The principal curvatures of \(B_0\) relative to \(h_0\) are
\(1/\sqrt2\) and \(-1/\sqrt2\), each with multiplicity \(2\).
In particular, \(\tr_{h_0}B_0=0\).

Burago and Qiu \cite[Theorem~II.1.1]{BQ} construct positively
curved metrics \(h_j\) on \(S^2\times S^2\) converging smoothly
to the unit round product \(h_0\). Choose a cutoff \(\chi\)
supported in the prescribed neighborhood and equal to \(1\)
near \(s=0\), and set
\[
 B_j=B_0-\tfrac14(\tr_{h_j}B_0)h_j,\qquad
 G_j=G_0+\chi(s)\bigl(h_j-h_0+2s(B_j-B_0)\bigr).
\]
Here the added tensor acts only in directions tangent to the
slices. The metrics \(G_j\) converge smoothly to \(G_0\), and
the first and second fundamental forms at \(s=0\) are
\(h_j\) and \(B_j\). By construction,
\(\tr_{h_j}B_j=0\); for large \(j\), the signature of \(B_j\)
is \((2,2)\). Positivity of the curvature operator follows from
its openness at \(G_0\). Moreover, the sectional pinching ratios
tend to \(1\).

To identify the complementary regions, write
\(S^5(\sqrt2)\subset\R^3\oplus\R^3\). The closure of
\(\{|x|>|y|\}\) is parametrized by
\[
 (u,y)\longmapsto(\sqrt{2-|y|^2}\,u,y),
 \qquad u\in S^2,\quad |y|\le1.
\]
Interchanging the factors gives the other region. Finally, pull
back by the radial homothety
\(S^5(1)\to S^5(\sqrt2)\) and multiply the metrics by \(1/2\).
The resulting sequence has the asserted limit on the unit sphere.
\end{proof}

Applying the collar perturbation of
Proposition~\ref{prop:cp-mean-convex} separately to the two
complementary regions makes both boundaries strictly mean convex
and makes the sum of their outward forms positive definite. The
perturbations can be chosen arbitrarily small, so the sectional
curvatures of both regions remain arbitrarily close to the same
positive constant. Neither region is a disk.

\begin{example}
A weakly convex boundary may have positive intrinsic sectional
curvature even when the nonnegatively curved manifold that it
bounds is not a disk. For \(m\ge1\), consider
\[
 (S^{2m+1}\times D^2)/S^1,
\]
where \(S^1\) acts by the Hopf action on the sphere and by rotation
on the flat disk. The quotient has nonnegative sectional curvature
and deformation retracts onto \(\CP^m\), by radial contraction
in the disk. The outward unit radial field is horizontal for the
quotient map. Thus the boundary second fundamental form is the
restriction of the nonnegative product boundary form to horizontal
vectors. At the boundary, projection of the horizontal space to
the sphere factor is injective, so O'Neill's formula also gives
positive sectional curvature for the induced boundary metric.
\end{example}

\subsection*{Round boundaries of Hopf disk bundles}

Cheeger's construction on projective spaces gives disk bundles
whose boundary is round and has a product collar \cite{Cheeger}.
Bettiol and Mendes proved strongly nonnegative curvature for the
corresponding connected-sum metrics \cite[\S4.2]{BMnonneg}.
We record the construction with the boundary radius and
parametrization specified.

\begin{proposition}\label{prop:hopf}
Let \(\mathbb F=\mathbb C\) or \(\mathbb H\), let
\(d=\dim_{\R}\mathbb F\), and put \(N=d(j+1)\), where
\(j\ge1\). The tautological \(\mathbb F\)-line disk bundle over
\(\mathbb FP^j\) admits a metric with strongly nonnegative
curvature for which the boundary is the unit round sphere
\(S^{N-1}\) and a neighborhood of the boundary is a product.

Gluing a disk to this boundary gives a metric with strongly
nonnegative curvature on \(\mathbb FP^{j+1}\) for which the
common sphere is totally geodesic. The metric on the added disk
has positive curvature operator on an open ball. No positively
curved metric on \(\mathbb FP^{j+1}\) can make this sphere
totally geodesic.
\end{proposition}

\begin{proof}
Let \(L=S^{d-1}\) be the group of unit scalars in \(\mathbb F\).
Decompose the unit round metric on the Hopf sphere
\(S^{N-1}\subset\mathbb F^{j+1}\) as
\(q=q_{\mathcal H}+q_{\mathcal V}\), where
\(\mathcal V\) is tangent to the Hopf fibers and
\(\mathcal H\) is its orthogonal complement. For \(s>1\)
sufficiently close to \(1\), the metric
\(q_s=q_{\mathcal H}+s^2q_{\mathcal V}\) still has positive
curvature operator. Choose \(r>0\) such that
\[
 s^{-2}+r^{-2}=1.
\]
Equip \(D^d\) with a rotationally symmetric metric of
nonnegative curvature operator whose boundary is \(L\) of
radius \(r\) and has a product collar. To obtain this metric,
straighten the equatorial collar of a round hemisphere as in
Lemma~\ref{lem:bend}, and then rescale. Both added blocks in
\eqref{eq:bending} are nonnegative operators, so this procedure
preserves nonnegative curvature operator. The metric remains
round near the pole.

Use unit-ball coordinates \(z\) on this disk. The free isometric
action
\[
 (p,z)\cdot h=(ph,h^{-1}z),\qquad h\in L,
\]
on \(S^{N-1}\times D^d\) has the tautological disk bundle as
its quotient, under the identification
\([p,z]\mapsto([p],pz)\). The product metric has nonnegative
curvature operator. Let \(\mathcal A\) denote O'Neill's
integrability tensor, regarded as a map from horizontal bivectors
to vertical vectors. O'Neill's formula expresses the quotient
curvature operator as the restriction of the product curvature operator
to horizontal bivectors, plus \(3\mathcal A^*\mathcal A\) and
a four-form \cite[\S2.2]{BM}. Thus the quotient has strongly
nonnegative curvature. The action preserves the radial coordinate,
so the quotient collar is a product.

Identify its boundary with \(S^{N-1}\) by
\([p,u]\mapsto pu\), where \(u\in L\). At \((p,1)\), a vector
in \(\mathcal H\) has its round length in the quotient. For a
vertical vector \(pU\), \(U\in\mathfrak l\), the squared
quotient norm is the minimum of the squared norms of its lifts:
\[
 \min_{V+Z=U}\{s^2|V|^2+r^2|Z|^2\}
 =\frac{s^2r^2}{s^2+r^2}|U|^2=|U|^2.
\]
The horizontal and vertical subspaces remain orthogonal.
Consequently, this boundary identification pulls the induced
metric back to \(q\).

Now attach a round hemisphere of dimension \(N\), with its
equatorial collar straightened and its boundary rescaled to
unit radius. The two collars have the same round product metric,
and the metric near the second pole has positive curvature
operator. In right homogeneous coordinates on
\(\mathbb FP^{j+1}\), the two pieces are given by
\[
 [p,z]\longmapsto[p:\bar z],\quad |p|=1,\ |z|\le1,
 \qquad
 x\longmapsto[x:1],\quad |x|\le1.
\]
On the boundary, \([p:\bar u]=[pu:1]\), which is exactly the
identification used above. Straightening the collars does not
alter these boundary parametrizations or the resulting smooth
pair.

The first piece retracts onto \(\mathbb FP^j\), whose homology
\(H_d(-;\mathbb F_2)\) is nonzero. If a metric of positive
sectional curvature made the common sphere totally geodesic,
Theorem~\ref{thm:cap} would imply that this piece is a disk.
This contradiction proves the last assertion.
\end{proof}

\section{Convexity of quaternionic quotient caps}\label{sec:quaternionic}

We now compute the individual boundary second fundamental forms
in the construction of Liu, Liu, and Yau
\cite[\S5.3, Proposition~5.1]{LLY}. Let \(V\) be an oriented
Euclidean space of dimension \(n\ge5\), and fix an orthogonal
representation \(\rho:S^3\to SO(V)\). We identify \(S^3\)
with the unit quaternions and write \(q\) for the unit round
metric on \(S(V)\).

Let \(W_N\) and \(W_S\) denote the northern and southern quotient
disks. Before taking the quotient, their boundaries are copies of
\(S(V)\times S^3\), with the auxiliary action
\[
 u\cdot(x,v)=(\rho(u)x,uv).
\]
The map \((x,v)\mapsto\rho(v^{-1})x\) identifies each quotient
boundary with \(S(V)\). The construction uses smooth maps
\(a,b:S(V)\to S^3\) satisfying
\[
 a(\rho(u)x)=ua(x)u^{-1},\qquad b(\rho(u)x)=b(x).
\]
In these boundary coordinates, the attaching diffeomorphism is
\[
 f(x)=\rho(b(x)a(x)^{-1})x.
\]
We express the boundary tensors in the common northern
trivialization, so that the southern tensors are pulled back by
\(f\).

The southern boundary is the slice \(t=t_0\) in polar
coordinates, where \(\pi/2<t_0<\pi\). Set
\[
 F_0=\sin t_0,\qquad c_0=|\cos t_0|,\qquad
 r_0^2=\varepsilon e^{\varepsilon A_0c_0}.
\]
Here \(A_0,\varepsilon>0\), and \(r_0\) is the radius of the
three-sphere fiber at the common boundary. The northern warping
function \(F\) is defined up to the boundary parameter \(\ell\),
with \(F(\ell)=F_0\) and \(F'(\ell)>0\). Define
\[
 q_s=\tfrac12\varepsilon A_0F_0,\qquad
 \mu_S=-c_0/F_0,\qquad \mu_N=F'(\ell)/F_0>0.
\]
Indeed, the southern fiber radius is
\(r_S(t)^2=\varepsilon e^{-\varepsilon A_0\cos t}\), so
\(q_s=(\log r_S)'(t_0)\). The common boundary metric before
quotienting is \(F_0^2q+r_0^2q_{S^3}\), where \(q_{S^3}\)
is unit round. The outward southern normal points in the
direction of decreasing \(t\).

\begin{proposition}\label{prop:quotient-convexity}
Let \(k_\rho\) be the largest absolute weight of the circle
\(t\mapsto e^{ti}\) acting on the complexification of \(V\).
The boundary of \(W_N\) is strictly convex. The boundary of
\(W_S\) is weakly convex if and only if
\[
 A_0k_\rho^2\sin^4t_0\,
 e^{-\varepsilon A_0|\cos t_0|}\le2|\cos t_0|.
\]
\end{proposition}

\begin{proof}
For \(x\in S(V)\) and \(A\in\operatorname{Im}\mathbb H\),
let
\[
 K_x(A)=\left.\frac{d}{dt}\right|_{t=0}\rho(e^{tA})x,
 \qquad \eta_0=F_0^2/r_0^2,\qquad C_x=I+\eta_0K_xK_x^*.
\]
The adjoint is taken with respect to the unit round inner
products. At \((x,1)\), write the horizontal lift of a tangent
vector \(Y\in T_xS(V)\) in normalized components as
\((X,U)\). Horizontality and differentiation of the quotient
map give
\[
 U=-\frac{F_0}{r_0}K_x^*X,\qquad
 Y=\frac{X}{F_0}-\frac{K_xU}{r_0}=F_0^{-1}C_xX.
\]
Thus the common quotient boundary metric is
\[
 h(Y,Z)=F_0^2\langle C_x^{-1}Y,Z\rangle.
\]

The radial unit normals are horizontal. Evaluated on the lift
\((X,U)\), the northern and southern boundary forms are,
respectively,
\[
 \mu_N|X|^2+q_s|U|^2,
 \qquad -\mu_S|X|^2-q_s|U|^2.
\]
The first is positive definite. In the common boundary coordinates,
the second is
\[
 (f^*\II_S)(Y,Z)=F_0^2
 \left\langle
 C_x^{-1}(-\mu_SI-q_s\eta_0K_xK_x^*)C_x^{-1}Y,Z
 \right\rangle.
\]
For an eigenvalue \(\lambda\) of \(K_xK_x^*\), the corresponding
southern principal curvature is therefore
\[
 \frac{-\mu_S-q_s\eta_0\lambda}{1+\eta_0\lambda}.
\]
All unit imaginary quaternions are conjugate, so
\[
 \max_{x\in S(V)}\|K_x\|_{\mathrm{op}}^2
 =\|d\rho(i)\|_{\mathrm{op}}^2=k_\rho^2.
\]
For the last equality, diagonalize the complexified skew-adjoint
operator \(d\rho(i)\); its eigenvalues are \(i\) times the circle
weights. Weak convexity is consequently equivalent to
\(-\mu_S\ge q_s\eta_0k_\rho^2\). Substituting the definitions
of \(\mu_S,q_s,\eta_0\) gives the stated inequality.
For simultaneous quaternionic conjugation on
\(\operatorname{Im}\mathbb H\oplus\mathbb H\), the largest
absolute weight is \(2\).
\end{proof}

Suppose the two quotient disks satisfy the curvature hypotheses
of Corollary~\ref{cor:seam} and the convexity inequality in
Proposition~\ref{prop:quotient-convexity}. Then their original
smooth gluing admits a metric of positive sectional curvature
for which the common boundary is totally geodesic and has its
original quotient metric. Under the strongly nonnegative and
strongly positive curvature assumptions of that corollary, the
new metric can be chosen to have strongly positive curvature.
The sum of the boundary forms is positive definite for all the
parameters above, since
\[
 (\II_N+f^*\II_S)(Y,Z)
 = (\mu_N-\mu_S)F_0^2\langle C_x^{-2}Y,Z\rangle.
\]
In particular, positivity of this sum imposes no condition on
the sign of the southern boundary form.

For \(k_\rho>0\), the convexity inequality is equivalent to
\begin{equation}\label{eq:eps-convexity}
 \varepsilon\ge\varepsilon_{\rm cvx}
 :=\frac{1}{A_0c_0}
 \max\!\left\{0,\log\frac{A_0k_\rho^2F_0^4}{2c_0}\right\}.
\end{equation}
For the trivial representation, set \(\varepsilon_{\rm cvx}=0\).
If the curvature estimates hold for
\(0<\varepsilon<\varepsilon_*\), with the geometric data fixed,
then a parameter satisfying both the curvature and convexity
conditions exists exactly when
\(\varepsilon_{\rm cvx}<\varepsilon_*\).

For fixed \(t_0,A_0,\rho\), weak convexity holds for every
sufficiently small positive \(\varepsilon\) if and only if
\(A_0k_\rho^2F_0^4\le2c_0\). The southern curvature estimate
also requires \(A_0c_0\ge\Lambda>0\), where \(\Lambda\)
is determined by the connection and curvature bounds
\cite[Corollary~2.3 and \S5.2]{LLY}. Combining these two
inequalities gives the necessary condition
\[
 \Lambda k_\rho^2F_0^4\le2c_0^2
\]
for this choice of parameters as \(\varepsilon\) tends to zero.
Both \(\Lambda\) and \(\varepsilon_*\) depend on the fixed
connection, cutoff, and cap. Thus, when \(n=7\) and the caps satisfy the hypotheses above,
\(\varepsilon_{\rm cvx}<\varepsilon_*\) is a sufficient
condition for the class of \(f:S^6\to S^6\) to belong to \(E_7\).
For a nonzero attaching class, verifying these inequalities for
the same geometric data would give an exotic homotopy $7$-sphere
with a positively curved metric and a totally geodesic hypersurface,
by Theorem~\ref{thm:clutch}.

\subsection*{Quotients by a compact Lie group}

The metric and shape-operator formulas extend to an orthogonal
action of any compact connected Lie group. They also give an
explicit path of strongly positively curved metrics from the
round metric to the quotient boundary metric.

Let \(L\) be a compact connected Lie group of positive dimension,
equipped with a bi-invariant metric \(g_L\). Let
\(\rho:L\to\mathrm O(V)\) be an orthogonal representation, with
\(\dim V\ge3\), and write \(q\) for the unit round metric on
\(S(V)\). As above, take the diagonal action on \(S(V)\times L\)
and identify its quotient with \(S(V)\) by
\((x,v)\mapsto\rho(v^{-1})x\). For \(U\) in the Lie algebra
of \(L\), define
\[
 K_x(U)=d\rho(U)x,\qquad P_x=K_xK_x^*,\qquad
 \ell_\rho=\max_{|U|=1}\|d\rho(U)\|_{\rm op}.
\]
The adjoint uses \(q\) and the inner product induced by \(g_L\).
The metrics \(h_t\) in the next proposition form the Cheeger
deformation of \(q\). Bettiol and Mendes proved that this
deformation preserves strongly positive curvature
\cite[Theorem~B]{BM}.

\begin{samepage}
\begin{proposition}\label{prop:group}
With the notation above, the following assertions hold.
\begin{enumerate}
\item[\textup{(i)}] The quotient of \(F^2q+r^2g_L\), for
\(F,r>0\), is \(F^2h_\eta\), where
\[
 h_\eta(Y,Z)=q((I+\eta P_x)^{-1}Y,Z),\qquad \eta=F^2/r^2.
\]
The path \(h_t\), \(0\le t\le\eta\), starts at \(q\) and
has strongly positive curvature. More precisely, there are
four-forms \(\omega_t\) such that, in \(h_t\)-orthonormal frames,
\[
 \mathcal R_{h_t}+\omega_t\ge(1+t\ell_\rho^2)^{-2}I.
\]
\item[\textup{(ii)}] For a collar metric
\(ds^2+F(s)^2q+r(s)^2g_L\), let \(\nu\) be the chosen unit
normal to a slice, and put
\(\mu=\partial_\nu\log F\) and
\(\beta=\partial_\nu\log r\). In a \(P_x\)-eigendirection
with eigenvalue \(\lambda\), the principal curvature of the
quotient slice is
\begin{equation}\label{eq:quotient-shape}
 \frac{\mu+\beta\eta\lambda}{1+\eta\lambda}.
\end{equation}
If \(\mu>0>\beta\), the whole slice is weakly convex with
respect to \(\nu\) if and only if
\(\mu+\beta\eta\ell_\rho^2\ge0\).
\end{enumerate}
\end{proposition}
\end{samepage}

\begin{proof}
For the metric \(q+t^{-1}g_L\), \(t>0\), a horizontal vector
at \((x,1)\) has the form \((X,-tK_x^*X)\). Its image under
the quotient map is \(Y=(I+tP_x)X\), and its squared length is
\[
 |Y|_{h_t}^2=|X|^2+t|K_x^*X|^2.
\]
This proves the quotient metric formula. Moreover,
\[
 |X|^2+t|K_x^*X|^2\le(1+t\ell_\rho^2)|X|^2.
\]
The least singular value of projection from the horizontal
space to the round sphere factor is therefore at least
\((1+t\ell_\rho^2)^{-1/2}\). On exterior squares, it is at
least \((1+t\ell_\rho^2)^{-1}\). The sphere has unit curvature
operator, and the bracket formula gives nonnegative curvature
operator for a bi-invariant group metric. Hence the restriction
of the product curvature operator to horizontal bivectors is
bounded below by \((1+t\ell_\rho^2)^{-2}I\). O'Neill's formula
adds \(3\mathcal A^*\mathcal A\) and a four-form
\cite[\S2.2]{BM}. Taking the negative of this four-form as
\(\omega_t\) proves the required bound. At \(t=0\), use
\(\omega_0=0\).

For the second assertion, the unit normal to a quotient slice
lifts to the unit normal in the product. The endomorphism
\(P_x\) is constant along a normal line, and the metric coefficient
on its \(\lambda\)-eigenspace is \(F^2/(1+\eta\lambda)\).
Its logarithmic normal derivative gives the principal curvature:
\[
 \frac12\partial_\nu\log\frac{F^2}{1+\eta\lambda}
 =\mu-\frac{\eta\lambda(\mu-\beta)}{1+\eta\lambda}
 =\frac{\mu+\beta\eta\lambda}{1+\eta\lambda}.
\]
Finally,
\[
 \max_{x\in S(V)}\lambda_{\max}(P_x)
 =\max_{|x|=|U|=1}|d\rho(U)x|^2=\ell_\rho^2.
\]
When \(\mu>0>\beta\), the numerator in
\eqref{eq:quotient-shape} is smallest at this maximum eigenvalue.
The denominator is positive, which proves the convexity criterion,
including its equality case.
\end{proof}

For \(L=S^3\) with the unit-quaternion normalization,
\(\ell_\rho=k_\rho\). Substituting
\[
 \mu=c_0/F_0,\qquad
 \beta=-\varepsilon A_0F_0/2,\qquad
 r^2=\varepsilon e^{\varepsilon A_0c_0}
\]
recovers Proposition~\ref{prop:quotient-convexity}. The path
\(h_t\), followed by constant rescaling, joins the round metric
to the northern boundary metric in its quotient parametrization.
Theorem~\ref{thm:construction} therefore gives a strongly
positively curved cap with this prescribed boundary metric.
In the southern boundary parametrization, the same path starts
at \((f^{-1})^*q\). Its initial round metric thus depends on
the attaching diffeomorphism, as in Theorem~\ref{thm:clutch}.

\section{Scalar curvature and the boundary marking}
\label{sec:scalar}

We compare the cap construction with the obstruction to extending
a boundary metric of positive scalar curvature. We first arrange
a product metric near the boundary. Throughout this section,
PSC abbreviates positive scalar curvature.

\begin{lemma}\label{lem:scalar-collar}
Let \((W^n,G)\), \(n\ge3\), be a compact Riemannian manifold
with positive sectional curvature and smooth weakly convex
boundary. In any prescribed neighborhood of the boundary, one
can modify \(G\) to a metric of nonnegative sectional curvature
and positive scalar curvature that induces the original boundary
metric and is a product near the boundary. The metric is unchanged
outside the prescribed neighborhood.
\end{lemma}

\begin{proof}
Apply Lemma~\ref{lem:bend} in the prescribed neighborhood. The
resulting metric has nonnegative sectional curvature, induces
the original boundary metric, and is a product near the boundary.
In the collar calculation \eqref{eq:bending}, the map \(J\)
is the identity on vectors tangent to a slice, and the added
curvature terms are nonnegative. Hence every tangential two-plane
has strictly positive sectional curvature: the contribution of
the original curvature tensor on that plane is strictly positive.
Since \(n\ge3\), each slice has a two-plane, so nonnegativity
of all sectional curvatures implies strict positivity of the
scalar curvature throughout the modified collar. Outside it,
the original positively curved metric is unchanged.
\end{proof}

\begin{corollary}\label{cor:scalar-nonnegative}
Let \((W^n,G)\), \(n\ge3\), be compact and connected, with
nonnegative sectional curvature and nonempty smooth weakly
convex boundary. If the induced boundary metric \(h\) has
positive scalar curvature, then \(h\) extends to a PSC metric
on \(W\) that is a product near the boundary.
\end{corollary}

\begin{proof}
By Lemma~\ref{lem:bend}, there is a metric \(g\) on \(W\)
with \(\operatorname{scal}_g\ge0\) and a product collar
\(dt^2+h\). Solve the Dirichlet problem
\[
 \Delta_gu=-1\quad\text{on }W,\qquad u=0\quad\text{on }\partial W,
\]
with \(\Delta=\operatorname{div}\nabla\). The maximum principle
gives \(u\ge0\). Choose a smooth cutoff \(0\le\chi\le1\)
that vanishes near the boundary, equals \(1\) outside the product
collar, and has its transition region inside that collar.
For \(v=1+\epsilon\chi u\), the conformal scalar-curvature
formula gives
\[
 v^{(n+2)/(n-2)}\operatorname{scal}_{v^{4/(n-2)}g}
 =-\frac{4(n-1)}{n-2}\Delta_gv+\operatorname{scal}_g\,v.
\]
Where \(\chi=1\), the right-hand side is at least
\(4(n-1)\epsilon/(n-2)>0\). On the compact transition region,
\(\operatorname{scal}_g=\operatorname{scal}_h\) has a positive
minimum, and the perturbation in this formula is
\(O(\epsilon)\). Thus the conformal metric has positive scalar
curvature for sufficiently small \(\epsilon>0\). On a smaller
boundary collar, \(v=1\), so the product metric \(dt^2+h\)
is preserved.
\end{proof}

We next recall the relative PSC bordism group
\(R_n^{\mathrm{Spin}}(X)\) \cite[\S5]{RosenbergStolz}.
A cycle consists of a compact spin \(n\)-manifold \(W\), a map
\(u:W\to X\), and a PSC metric \(g\) on \(\partial W\).
In a bordism between two such cycles, the remaining boundary
face carries a PSC metric that is a product near its intersections
with the two given ends. Closed cycles define a homomorphism
\[
 j:\Omega_n^{\mathrm{Spin}}(X)\longrightarrow R_n^{\mathrm{Spin}}(X).
\]

For a compact connected spin manifold \(W^n\), \(n\ge6\), let
\(u:W\to B\pi_1(W)\) classify its universal cover. The relative
extension theorem \cite[Theorem~5.1]{RosenbergStolz} states that a
prescribed PSC boundary metric \(g\) extends to a PSC metric on
\(W\), with a product boundary collar, if and only if
\[
 [W,u,g]=0\quad\text{in }R_n^{\mathrm{Spin}}(B\pi_1(W)).
\]
In particular, this criterion applies to a disk with its unique
spin structure and a fixed boundary parametrization. Denote the
real relative Dirac index by
\[
 \theta:R_n^{\mathrm{Spin}}(\mathrm{pt})\longrightarrow KO_n(\mathrm{pt}).
\]
The composite \(\theta\circ j\) is the closed spin Dirac index
\(\alpha\).

Fix the standard identification \(\partial D^n=S^{n-1}\). For
a PSC metric \(g\) on \(S^{n-1}\), define
\[
 c_n(g)=[D^n,g]\in R_n^{\mathrm{Spin}}(\mathrm{pt}),\qquad
 a_n(g)=\theta(c_n(g))\in KO_n(\mathrm{pt}).
\]
The subgroup arising from changes of the boundary parametrization
is
\[
 J_n=\operatorname{im}\bigl(\Theta_n\longrightarrow
 \Omega_n^{\mathrm{Spin}}(\mathrm{pt})
 \xrightarrow{j}R_n^{\mathrm{Spin}}(\mathrm{pt})\bigr).
\]

\begin{samepage}
\begin{proposition}\label{prop:scalar-marking}
Let \(n\ge6\), let \(g\) be a PSC metric on \(S^{n-1}\), and
let \(\varphi\in\Diff^+(S^{n-1})\). Then the following statements
hold.
\begin{enumerate}
\item[\textup{(i)}] For \(\Sigma_\varphi=D^n\cup_\varphi(-D^n)\),
\[
 \begin{aligned}
 c_n(\varphi^*g)-c_n(g)&=j[\Sigma_\varphi],\\
 a_n(\varphi^*g)-a_n(g)&=\alpha(\Sigma_\varphi).
 \end{aligned}
\]
\item[\textup{(ii)}] The metric \(g\) extends to a PSC metric on
\(D^n\) with a product boundary collar in the fixed boundary
parametrization if and only if \(c_n(g)=0\). Such an extension
exists for some boundary parametrization if and only if the
image of \(c_n(g)\) in
\(R_n^{\mathrm{Spin}}(\mathrm{pt})/J_n\) is zero.
\item[\textup{(iii)}] The index map restricts to an isomorphism
\(J_n\cong\alpha(\Theta_n)\). In particular, an extension as in
the second part of \textup{(ii)} implies that the image of
\(a_n(g)\) in \(KO_n(\mathrm{pt})/\alpha(\Theta_n)\) is zero.
\item[\textup{(iv)}] Suppose \(h\) is the boundary metric of a
weakly convex positively curved cap \(W\), and
\(b:S^{n-1}\to\partial W\) is the boundary restriction of a
diffeomorphism \(D^n\to W\). Then \(c_n(b^*h)=0\).
\end{enumerate}
\end{proposition}
\end{samepage}

\begin{proof}
Glue the boundary faces of \((D^n,\varphi^*g)\) and
\((-D^n,g)\) by the isometry \(\varphi\). The trace of this
gluing is an \(R\)-bordism to \(\Sigma_\varphi\). Explicitly,
take the cylinder on \(\Sigma_\varphi\) and remove a tubular
neighborhood of the gluing hypersurface in one boundary end,
with half-disks as normal sections. The new boundary face
carries the PSC product cylinder on the common boundary metric.
This proves the formula for \(c_n\); applying \(\theta\) proves
the formula for \(a_n\).

For completeness, the relative extension criterion for a disk
can be obtained by the following handle argument. Suppose
\([D^n,g]=0\). After rounding corners, a nullbordism gives a spin
bordism \(Z^{n+1}\) from a PSC filling \(V\) to \(D^n\), relative
to the cylinder on \(S^{n-1}\) with metric \(dt^2+g\). Retain
the component meeting \(D^n\). Interior surgeries on embedded
loops kill a finite generating set of \(\pi_1Z\); choose the
framings so that the spin structure extends. The group
\(\pi_2Z=H_2(Z;\Z)\) is now finitely generated. By general
position, its generators can be represented by disjoint embedded
two-spheres. Their oriented normal bundles have rank \(n-1\)
and satisfy
\[
 w_2(\nu)=w_2(TZ)|_{S^2}-w_2(TS^2)=0.
\]
Oriented bundles of this rank over \(S^2\) are classified by
\(\pi_1\mathrm{SO}(n-1)=\Z/2\), with the class detected by
\(w_2\). The normal bundles are therefore trivial, and framed
surgeries kill the chosen generators. The dual handles have
index \(n-1\ge5\), so they do not change the resulting first
or second homotopy groups. Consequently,
\(\pi_i(Z,D^n)=0\) for \(i\le2\).

Relative handle cancellation now gives a handle decomposition
from the disk end with all indices at least \(3\), leaving the
side face fixed \cite{RosenbergStolz}. Viewed from the \(V\)-end,
all handles have index at most \(n-2\). A handle of index
\(j\ge1\) induces surgery of codimension \(n-j+1\ge3\) on
the \(n\)-dimensional level. The positive-scalar-curvature
surgery theorem extends the metric over these handles away from
the side face; a newly created closed component is supplied
with a round metric. This produces a PSC metric on \(D^n\)
with the prescribed product collar. Conversely, an extension
provides the PSC face of the cylinder bordism, so
\([D^n,g]=0\).

Every oriented boundary parametrization differs from the fixed
one by some \(\varphi\in\Diff^+(S^{n-1})\), and every element
of \(\Theta_n\) is represented by a clutching map. The first
formula in \textup{(i)} therefore gives the quotient criterion
in \textup{(ii)}. Allowing orientation-reversing parametrizations
does not change the existence criterion: precomposition with
the restriction of a linear reflection of the disk reverses
the orientation and preserves extendibility.

A weakly convex positively curved cap is a disk by
Theorem~\ref{thm:cap}, and its boundary metric has positive
sectional curvature. Lemma~\ref{lem:scalar-collar} gives a PSC
metric on the cap with the same boundary metric and a product
collar. Pulling it back by the extending diffeomorphism
\(B:D^n\to W\), with \(B|_{\partial D^n}=b\), proves
\(c_n(b^*h)=0\).

Finally, if \(\alpha(\Sigma)=0\) for a homotopy sphere
\(\Sigma\), Stolz's theorem \cite{Stolz} gives a PSC metric on
\(\Sigma\). Using this metric on the remaining face of the
cylinder bordism shows that \(j[\Sigma]=0\). Conversely,
\(\theta(j[\Sigma])=\alpha(\Sigma)\). Since every element of
\(J_n\) is represented by a homotopy sphere, these two implications
prove \textup{(iii)}.
\end{proof}

Thus the relative class records the choice of boundary
parametrization even when a geometric filling is already known.
For \(n\ge6\), let \(h\) be the boundary metric of a weakly
convex positively curved cap \(W^n\), and let
\(b:S^{n-1}\to\partial W\) extend to a diffeomorphism of the
disk onto \(W\). For every
\(\varphi\in\Diff^+(S^{n-1})\),
\begin{equation}\label{eq:extending-marking}
 \begin{aligned}
 c_n(b^*h)&=0,\\
 c_n((b\circ\varphi)^*h)&=j[\Sigma_\varphi],\\
 a_n((b\circ\varphi)^*h)&=\alpha(\Sigma_\varphi).
 \end{aligned}
\end{equation}
By Corollary~\ref{cor:scalar-nonnegative}, the same formulas hold
for a weakly convex nonnegatively curved disk whose boundary
has positive scalar curvature.

For the round metric \(q\), a hemisphere and
Lemma~\ref{lem:scalar-collar} give \(c_n(q)=0\). Hence
\(c_n(\varphi^*q)=j[\Sigma_\varphi]\). For example, when
\(n=10\), choose \(\varphi\) with
\(\alpha(\Sigma_\varphi)\ne0\) \cite{Hitchin}. The metric
\(\varphi^*q\) is round and extends to a PSC disk after changing
the boundary parametrization. In the fixed parametrization,
however,
\[
 a_{10}(\varphi^*q)=\alpha(\Sigma_\varphi)\ne0,
\]
which obstructs such an extension. More generally,
Theorem~\ref{thm:clutch} and the closed Dirac obstruction imply
\[
 E_n\subseteq\ker(\alpha:\Theta_n\longrightarrow KO_n).
\]
The index detects the subgroup \(J_n\) exactly. The extension
criterion for a prescribed boundary metric is the vanishing
of its relative class \(c_n(g)\).

\begin{remark}[Pullbacks of the round metric in positive scalar curvature]
\label{rem:scalar-action}
For \(n\ge7\), the classes \([\varphi]\in\Theta_n\) for which
\(q\) and \(\varphi^*q\) can be joined through PSC metrics are
exactly \(\ker\alpha\). We explain both implications.

Let \(h_s\), \(0\le s\le1\), be a smooth PSC path that is
constant near its endpoints. On a cylinder of length \(L\), set
\[
 s=t/L,\qquad A=h_s^{-1}\partial_sh_s,\qquad
 G_L=dt^2+h_{t/L}.
\]
The shape operator of a slice is \(S=A/(2L)\). Writing
\(H=\tr S\), the contracted Gauss and radial equations give
\begin{align*}
 \operatorname{scal}_{G_L}
 &=\operatorname{scal}_{h_s}-H^2-|S|^2-2\partial_tH\\
 &=\operatorname{scal}_{h_s}
 -\frac{(\tr A)^2+\tr(A^2)+4\partial_s\tr A}{4L^2}.
\end{align*}
The scalar curvatures of \(h_s\) have a positive common lower
bound, and the numerator is bounded. For sufficiently large
\(L\), this is a PSC cylinder with product ends. If the path
joins \(q\) to \(\varphi^*q\), attach a PSC disk with unit round
boundary and a product collar at the \(q\)-end. Proposition~\ref{prop:scalar-marking} then gives
\(\alpha(\Sigma_\varphi)=0\).

Conversely, represent \([\varphi]\) by a diffeomorphism supported
in an embedded disk, and choose a lift to the unique spin structure
on \(S^{n-1}\). Its mapping torus is diffeomorphic, up to
the orientation convention, to
\[
 (S^{n-1}\times S^1)\mathbin{\#}\Sigma_\varphi.
\]
Indeed, the twist in the disk times an interval replaces one
\(n\)-ball by a ball with its boundary reglued by \(\varphi\).
The product \(S^{n-1}\times S^1\) bounds \(D^n\times S^1\)
for either spin structure on the circle. Thus the mapping torus
has spin bordism class \(\pm[\Sigma_\varphi]\).

Every homotopy sphere is stably parallelizable
\cite[Theorem~3.1]{KM}, so
its spin bordism class lies in the image of framed bordism.
The index \(\alpha\) detects this image. To see this at the
prime \(2\), use the Anderson--Brown--Peterson splitting
\cite{ABP}; see also \cite[\S2]{HopkinsHovey}.
The unit map from the sphere spectrum has zero
projection to every summand other than connective real
\(K\)-theory, since those summands have vanishing zeroth
homotopy group. At odd primes,
spin bordism is torsion free, so the positive-degree image of
framed bordism vanishes. Therefore
\(\alpha(\Sigma_\varphi)=0\) implies that the mapping torus
is spin nullbordant. Frenck's action theorem
\cite[Theorem~A]{Frenck} then shows that pullback by
\(\varphi\) is homotopic to the identity on the PSC metric
space of \(S^{n-1}\). Evaluating this homotopy at \(q\) gives
the required path. In particular, all pullbacks of \(q\) to
\(S^6\) lie in one PSC path component, since \(KO_7=0\).
\end{remark}

\appendix
\section{Smoothing across a level}\label{sec:smoothing}

A pointwise estimate for a smoothing error does not, by itself,
control the derivatives of that error. The following example
applies to the pointwise estimate used in
\cite[p.~571]{CKP}. For small \(x>0\), set
\[
 f(x)=x^2+x^6e^{-1/x^2}\sin\!\left(e^{1/(2x^2)}\right).
\]
Then \(|f(x)-x^2|\le e^{-1/x}\), but extending \(f\) by
\(x^2\) for \(x\le0\) gives a function whose second derivative
is discontinuous at \(0\).

To verify this, write \(f=x^2+a\sin b\), where
\(a=x^6e^{-1/x^2}\) and \(b=e^{1/(2x^2)}\). Direct
differentiation gives
\[
 a(b')^2=1,\qquad
 2a'b'+ab''=-(3+9x^2)e^{-1/(2x^2)},\qquad a''=o(1).
\]
It follows that
\[
 f''=2+(a''-1)\sin b+(2a'b'+ab'')\cos b
\]
has lower limit \(1\) and upper limit \(3\) as \(x\downarrow0\).
Thus \(f\) is strictly convex for all sufficiently small
\(x>0\), although the extension is not \(C^2\).
In the proof of Theorem~\ref{thm:cap}, the functions being joined
agree on an open collar of each joining level, so their derivatives
agree there as well.

\section{Distance between boundary components}\label{sec:boundary-distance}

Throughout this appendix, $H=\operatorname{tr}\II$ is computed with
respect to the outward unit normal, and distances are taken in the
intrinsic length metric of the manifold with boundary.

Under a positive lower bound on Ricci curvature, Kasue's
comparison theorem \cite[Theorem~B(2)]{Kasue} bounds the
distance between boundary components in terms of a common lower
bound on their outward mean curvature. The next result uses
the actual mean curvatures at the endpoints of a shortest
segment. In particular, it allows different signed lower bounds
at the two endpoints.

\begin{theorem}[Distance between boundary components]\label{thm:asymmetric-width}
Let $(W^n,G)$, $n\ge2$, be compact and connected, with smooth
disconnected boundary. Suppose that
$\Ric_G\ge(n-1)\kappa G$ for some $\kappa>0$.
Let $L$ be the least distance between distinct boundary
components, and choose $p_0,p_1$ on distinct components with
$\dist(p_0,p_1)=L$. Set $h_i=H(p_i)/(n-1)$. Then
\[
 0<\sqrt\kappa L\le
       \arctan\!\left(\frac{-h_0}{\sqrt\kappa}\right)
      +\arctan\!\left(\frac{-h_1}{\sqrt\kappa}\right)<\pi.
\]
Here the arctangents take values in $(-\pi/2,\pi/2)$.

If $h_i\ge-\varepsilon_i$, where $\varepsilon_0,\varepsilon_1$
are prescribed real numbers, then
\[
 \sqrt\kappa L\le
 \arctan\!\left(\frac{\varepsilon_0}{\sqrt\kappa}\right)
 +\arctan\!\left(\frac{\varepsilon_1}{\sqrt\kappa}\right).
\]
For every pair $\varepsilon_0,\varepsilon_1$ for which the
right-hand side is positive, equality is attained by a belt
in the round sphere of sectional curvature $\kappa$.
\end{theorem}

\begin{proof}
Let $\gamma:[0,L]\to W$ be a unit-speed curve realizing the
distance from $p_0$ to $p_1$. It cannot meet the boundary at
an interior parameter value: one of the two resulting subarcs
would be a shorter curve between distinct boundary components.
Thus $\gamma$ is an interior geodesic except at its endpoints.
Its initial and final subarcs minimize distance from the
corresponding boundary components, so $\gamma$ meets both
components orthogonally. Hence
$\dot\gamma(0)=-\nu_0$ and $\dot\gamma(L)=\nu_1$.

Let $E_1,\ldots,E_{n-1}$ be parallel orthonormal vector fields
perpendicular to $\dot\gamma$. For any smooth function $f$,
the fields $fE_j$ are admissible in the index form for
variations with endpoints on the boundary. Indeed, near each
endpoint such a field extends to a vector field tangent to
the boundary: in boundary coordinates, its normal component
along $\gamma$ vanishes at the endpoint and is therefore
divisible by a boundary defining function. A cutoff extends
the field along the remaining part of the segment. Its flow
then gives a variation within $W$.

The endpoint accelerations contribute
\[
 -\II_0(f(0)E_j(0),f(0)E_j(0))
 -\II_1(f(L)E_j(L),f(L)E_j(L))
\]
to the index form. Sum over $j$ and use the Ricci lower bound.
Since $\gamma$ minimizes the distance between the components,
the index form is nonnegative, and we obtain
\begin{equation}\label{eq:width-index}
 h_0 f(0)^2+h_1 f(L)^2
 \ \le\int_0^L\bigl((f')^2-\kappa f^2\bigr)\,dt.
\end{equation}
Put $x=\sqrt\kappa L$. The test function
$f(t)=\sin(\pi t/L)$ gives $x\le\pi$. If $x=\pi$, use
$f(t)=1+A\sin(\pi t/L)$. The integral on the right is then
$-\kappa L-4A\kappa L/\pi$, which tends to $-\infty$ as
$A\to\infty$, while the endpoint values are fixed. This
contradicts \eqref{eq:width-index}, so $x<\pi$.

For arbitrary endpoint values $a,b$, let $f$ solve
$f''+\kappa f=0$, $f(0)=a$, and $f(L)=b$. Integration by
parts shows that \eqref{eq:width-index}, restricted to these
solutions, is equivalent to positive semidefiniteness of
\[
 \begin{pmatrix}
 \sqrt\kappa\cot x-h_0&-\sqrt\kappa\csc x\\
 -\sqrt\kappa\csc x&\sqrt\kappa\cot x-h_1
 \end{pmatrix}.
\]
Since its off-diagonal entry is nonzero, its first diagonal
entry is positive. Thus $\sqrt\kappa\cot x>h_0$.
Set $\theta_i=\arctan(-h_i/\sqrt\kappa)$. This inequality
is equivalent to $\cos(x-\theta_0)>0$. Since $x\in(0,\pi)$
and $\theta_0\in(-\pi/2,\pi/2)$, it follows that
$x-\theta_0\in(-\pi/2,\pi/2)$.

Now take
\[
 f(t)=\frac{\cos(\sqrt\kappa t-\theta_0)}{\cos\theta_0}.
\]
Then $f'(0)=-h_0f(0)$ and $f(L)>0$. The integral in
\eqref{eq:width-index} equals $[ff']_0^L$, so the terms at
$0$ cancel and leave $h_1\le f'(L)/f(L)$. Consequently,
\[
             \tan(x-\theta_0)\le-h_1/\sqrt\kappa,
\]
and the stated ranges of the angles give
$x\le\theta_0+\theta_1$. Monotonicity of the arctangent
gives the bound in terms of $\varepsilon_0,\varepsilon_1$.

To prove sharpness, set
$a_i=\kappa^{-1/2}\arctan(\varepsilon_i/\sqrt\kappa)$ and
consider the metric
\[
 G=dt^2+\kappa^{-1}\cos^2(\sqrt\kappa t)\,q
 \quad\text{on }[-a_0,a_1]\times S^{n-1},
\]
where $q$ is the unit round metric. The outward principal
curvatures are $-\varepsilon_0$ on the first boundary
component and $-\varepsilon_1$ on the second. The boundary
distance is the length $a_0+a_1$ of the interval, so equality
holds.
\end{proof}

\begin{corollary}[Equality along a minimizing geodesic]\label{cor:width-equality}
Under the hypotheses of Theorem~\ref{thm:asymmetric-width},
suppose that equality holds in the bound involving the actual
mean curvatures $h_0,h_1$. Then every minimizing segment
$\gamma$ from $p_0$ to $p_1$ satisfies
\[
 R_{\dot\gamma}=\kappa I\ \text{on }\dot\gamma^\perp,\qquad
 S_{p_0}=h_0 I,\qquad S_{p_1}=h_1 I,
\]
where $S_{p_i}$ is the outward shape operator at $p_i$.
If equality holds in the bound involving prescribed lower
bounds $h_i\ge-\varepsilon_i$, then in addition
$h_i=-\varepsilon_i$ at both endpoints.
\end{corollary}
\begin{proof}
Use the test function
$f(t)=\cos(\sqrt\kappa t-\theta_0)/\cos\theta_0$ and the
parallel frame $E_j$ from the proof of the theorem. The
function $f$ is positive on $[0,L]$. Write $T=\dot\gamma$
and let $I$ denote the index form for variations with endpoints
on the boundary. Before discarding any nonnegative terms, the
calculation leading to \eqref{eq:width-index} reads
\begin{align}
 &\sum_{j=1}^{n-1}I(fE_j,fE_j)
   +\int_0^L f^2\bigl(\Ric(T,T)-(n-1)\kappa\bigr)\,dt \notag\\
 &\qquad=(n-1) f(L)^2
      \left(\frac{f'(L)}{f(L)}-h_1\right) \notag\\
 &\qquad=(n-1)\sqrt\kappa\, f(L)^2
        \bigl(\tan\theta_1-\tan(x-\theta_0)\bigr).
 \label{eq:index-defect}
\end{align}
The first equality uses $f''=-\kappa f$ and
$f'(0)=-h_0f(0)$. When $x=\theta_0+\theta_1$, the right-hand
side vanishes. Each term on the left is nonnegative, so
$I(fE_j,fE_j)=0$ for every $j$. For any admissible perpendicular
field $V$, the inequality
\[
                    I(fE_j+sV,fE_j+sV)\ge0\qquad(s\in\R)
\]
then implies $I(fE_j,V)=0$. Taking $V$ supported in the
interior gives the Jacobi equation
$f''E_j+fR_TE_j=0$. Allowing arbitrary endpoint values of
$V$ gives the boundary conditions
\begin{align*}
 f'(0)E_j(0)&=-f(0)S_{p_0}E_j(0),\\
 f'(L)E_j(L)&=\phantom{-}f(L)S_{p_1}E_j(L).
\end{align*}
Divide by $f$ to obtain the three asserted identities. Equality
for the prescribed lower bounds also requires equality in each
arctangent comparison. Since the arctangent is strictly
increasing, this gives $h_i=-\varepsilon_i$.
\end{proof}

When $\varepsilon_0=\varepsilon_1=\varepsilon\ge0$, the
distance bound becomes
$L\le2\arctan(\varepsilon/\sqrt\kappa)/\sqrt\kappa$.
There is also an estimate for the sum of the endpoint mean
curvatures. Substituting
$f(t)=\cos(\sqrt\kappa(t-L/2))/\cos(x/2)$ into
\eqref{eq:width-index} gives
\[
 H(p_0)+H(p_1)\le-2(n-1)\sqrt\kappa\,\tan(x/2).
\]
Under the stronger assumption $\sec_G\ge\kappa$, the same
argument can be applied to a single parallel perpendicular
unit field $E$, without summing over a frame. The distance
bound then holds with
$h_i=\II_i(E(iL),E(iL))$, for each such field $E$.

\subsection*{Global equality for two boundary components}
Kasue's theorem includes a warped-product rigidity statement
when the outward mean curvature has a common lower bound on
both boundary components \cite[Theorem~B(2)]{Kasue}.
Allowing different signed lower bounds gives the following form.

\begin{proposition}[Equality for signed mean-curvature bounds]\label{thm:band}
Let $(W^{m+1},G)$, $m\ge1$, be compact and connected, with
exactly two smooth boundary components $B_0,B_1$. Suppose that
\[
 \Ric_G\ge mk^2G,\qquad k>0,\qquad H|_{B_i}\ge mb_i,
 \qquad b_i\in\R.
\]
Set $L=\dist(B_0,B_1)$ and
$\theta_i=\arctan(-b_i/k)$. Then $kL\le\theta_0+\theta_1$.
Equality holds if and only if $W$ is isometric to
\begin{equation}\label{eq:warped-band}
 \bigl([0,L]\times B_0,dt^2+f(t)^2h\bigr),\qquad
 f(t)=\frac{\cos(kt-\theta_0)}{\cos\theta_0},\qquad
 L=\frac{\theta_0+\theta_1}{k}>0,
\end{equation}
with $B_0$ and $B_1$ corresponding to the two ends. Here $h$
is the induced metric on $B_0$, and it satisfies
\begin{equation}\label{eq:band-fiber-ricci}
                 \Ric_h\ge(m-1)(k^2+b_0^2)h.
\end{equation}
\end{proposition}

\begin{proof}
The inequality follows from Theorem~\ref{thm:asymmetric-width}
with $\kappa=k^2$. Suppose that equality holds. Define
$d_i=\dist(\,\cdot\,,B_i)$ and
\[
 Z=\{x\in\operatorname{int}W:d_0(x)+d_1(x)=L\},\qquad
 u_i(t)=-k\tan(kt-\theta_i).
\]
The triangle inequality gives $d_0+d_1\ge L$. The set $Z$
is relatively closed in $\operatorname{int}W$ and is nonempty,
since it contains the interior of a minimizing segment from
$B_0$ to $B_1$.

We first show that both distance functions are smooth near any
point of $Z$. Concatenating minimizing curves from such a point
to $B_0$ and $B_1$ gives a shortest curve between the boundary
components. Each subsegment remains minimizing beyond the
chosen interior point, so there is no focal point there. There
cannot be a second minimizing subsegment from the same boundary:
concatenating it with the subsegment to the opposite boundary
would produce a corner in a shortest curve unless the terminal
tangents agreed. In that case, uniqueness for the geodesic
equation makes the subsegments identical. Thus the normal
exponential maps are nonsingular and the minimizing subsegments
are unique. Both $d_i$ are therefore smooth on a neighborhood
of the chosen point. Shrink the neighborhood so that $0<d_i<L$.
Any minimizing subsegment in this neighborhood has length less
than $L$, so it cannot meet the opposite boundary component.

Along a regular inward normal geodesic, set
\[
 D_i=(\Hess d_i|_{\dot\gamma^\perp})^\sharp,
                  \qquad z_i=\tr D_i/m.
\]
The traced Riccati equation and the Ricci lower bound give
\[
 z_i'=-\frac{\tr D_i^2+\Ric(\dot\gamma,\dot\gamma)}m
       \le-z_i^2-k^2,\qquad z_i(0)=-H/m\le-b_i.
\]
The comparison function $u_i$ satisfies
$u_i'=-u_i^2-k^2$ and $u_i(0)=-b_i$. Its first pole occurs
after $L$, since $kL-\theta_i=\theta_{1-i}<\pi/2$.
Scalar comparison therefore gives
$\Delta d_i/m\le u_i(d_i)$ on the chosen neighborhood.
As $d_1\ge L-d_0$ and $u_1$ is decreasing,
\[
 \frac1m\Delta(d_0+d_1)
 \le u_0(d_0)+u_1(d_1)
 \le u_0(d_0)+u_1(L-d_0)=0.
\]
The strong minimum principle shows that $d_0+d_1=L$ on this
neighborhood. Hence $Z$ is also open. The interior of $W$ is
connected, so $Z=\operatorname{int}W$.

The preceding local argument now shows that both distance
functions are smooth throughout the interior, with
$d_1=L-d_0$. Their Laplacians sum to zero, and so do their
two comparison bounds. Each comparison must therefore be an
equality. Writing $t=d_0$, equality in the traced Riccati
equation and in the Cauchy--Schwarz inequality gives
\[
 D_0=u_0(t)I,\qquad \Ric(\nabla t,\nabla t)=mk^2.
\]
The flow of $\nabla t$ gives global product coordinates.
Near $B_0$ it is the inward normal flow, and near $B_1$ it
is the reverse of the inward normal flow. If $h_t$ is the
induced metric on the level $t$, then
\[
                        \partial_t h_t=2u_0(t)h_t.
\]
Integrating this equation gives \eqref{eq:warped-band}, with
$h=h_0$ the metric induced on $B_0$.

For this warping function,
$f''=-k^2f$ and $(f')^2+k^2f^2=k^2+b_0^2$. The radial
Ricci curvature is $mk^2$, the mixed components of the Ricci
tensor vanish, and the tangential part is
\[
 \Ric_G|_{TB_0}
 =\Ric_h-\{ff''+(m-1)(f')^2\}h
 =mk^2f^2h+\Ric_h-(m-1)(k^2+b_0^2)h.
\]
Thus the Ricci lower bound is equivalent to
\eqref{eq:band-fiber-ricci}. This proves the stated condition
on $h$ and also verifies the Ricci bound for the converse.
The outward mean curvatures of the displayed warped product
are $mb_0$ and $mb_1$. Every curve joining its ends has length
at least its total change in $t$, while a normal segment has
length $L$. Its boundary distance is therefore $L$, and
$kL=\theta_0+\theta_1$, proving the converse.
\end{proof}

For example, a sufficiently small constant rescaling of the
Fubini--Study metric on $\CP^2$ satisfies
\eqref{eq:band-fiber-ricci}. Thus equality can occur with a
nonspherical cross-section. The global rigidity statement uses
the mean-curvature lower bounds on all of $B_0$ and $B_1$.
Equality involving only the mean curvatures at one minimizing
pair gives the identities along the minimizing segment in
Corollary~\ref{cor:width-equality}.

\section*{Acknowledgments}
This work was partially supported by the National Key Research and Development Program of China (Grant No.~2024YFA1013201), the Natural Science Foundation of Chongqing (Grant No.~CSTB2024NSCQ-LZX0040), and the Special Project of Chongqing Municipal Science and Technology Bureau (Grant No.~2025CCZ015).

\section*{AI declaration}
ChatGPT was used as an auxiliary tool in preparing this manuscript.


\begin{thebibliography}{99}
\setlength{\baselineskip}{10.25pt}

\bibitem{ADPR}
U. Abresch, C. Durán, T. P\"uttmann, and A. Rigas,
\emph{Wiedersehen metrics and exotic involutions of Euclidean spheres},
J. Reine Angew. Math. \textbf{605} (2007), 1--21.

\bibitem{ABP}
D. W. Anderson, E. H. Brown, Jr., and F. P. Peterson,
\emph{The structure of the Spin cobordism ring},
Ann. of Math. (2) \textbf{86} (1967), 271--298.

\bibitem{BarHanke}
C. B\"ar and B. Hanke,
\emph{Local flexibility for open partial differential relations},
Comm. Pure Appl. Math. \textbf{75} (2022), 1377--1415.

\bibitem{Besse}
A.~L. Besse, \emph{Manifolds all of whose geodesics are closed},
Ergeb. Math. Grenzgeb. (2), vol.~93, Springer-Verlag,
Berlin--Heidelberg, 1978.

\bibitem{BM}
R.~G. Bettiol and R.~A.~E. Mendes,
\emph{Strongly positive curvature},
Ann. Global Anal. Geom. \textbf{53} (2018), 287--309.

\bibitem{BMnonneg}
R.~G. Bettiol and R.~A.~E. Mendes,
\emph{Strongly nonnegative curvature},
Math. Ann. \textbf{368} (2017), 971--986.

\bibitem{BSweak}
S. Brendle and R. Schoen,
\emph{Classification of manifolds with weakly $1/4$-pinched curvatures},
Acta Math. \textbf{200} (2008), 1--13.

\bibitem{BS}
S. Brendle and R. Schoen,
\emph{Manifolds with $1/4$-pinched curvature are space forms},
J. Amer. Math. Soc. \textbf{22} (2009), 287--307.

\bibitem{BQ}
D. Burago and H. Qiu,
\emph{Rigidity and positive curvature near product metrics on $S^2\times S^2$},
preprint, \href{https://arxiv.org/abs/2612.00394v1}{arXiv:2612.00394v1} (2026).

\bibitem{Cerf}
J. Cerf,
\emph{La stratification naturelle des espaces de fonctions différentiables
réelles et le théorème de la pseudo-isotopie},
Publ. Math. Inst. Hautes Études Sci. \textbf{39} (1970), 5--173.

\bibitem{Cheeger}
J. Cheeger,
\emph{Some examples of manifolds of nonnegative curvature},
J. Differential Geom. \textbf{8} (1973), 623--628.

\bibitem{CG}
J. Cheeger and D. Gromoll,
\emph{On the structure of complete manifolds of nonnegative curvature},
Ann. of Math. (2) \textbf{96} (1972), 413--443.

\bibitem{CKP}
H. I. Choi, S. M. Kim, and S. H. Park,
\emph{Remarks on sphere-type theorems},
Proc. Amer. Math. Soc. \textbf{125} (1997), 569--572.

\bibitem{DK}
D. M. DeTurck and J. L. Kazdan,
\emph{Some regularity theorems in Riemannian geometry},
Ann. Sci. Éc. Norm. Supér. (4) \textbf{14} (1981), 249--260.

\bibitem{DMR}
C. E. Durán, A. Mendoza, and A. Rigas,
\emph{Blakers--Massey elements and exotic diffeomorphisms of $S^6$ and
$S^{14}$ via geodesics}, Trans. Amer. Math. Soc. \textbf{356} (2004),
5025--5043.

\bibitem{EellsKuiper}
J. Eells, Jr., and N. H. Kuiper,
\emph{An invariant for certain smooth manifolds},
Ann. Mat. Pura Appl. (4) \textbf{60} (1962), 93--110.

\bibitem{FGKO}
F. T. Farrell, Z. Gang, D. Knopf, and P. Ontaneda,
\emph{Sphere bundles with $1/4$-pinched fiberwise metrics},
Trans. Amer. Math. Soc. \textbf{369} (2017), 6613--6630.

\bibitem{Frankel}
T. Frankel, \emph{Manifolds with positive curvature},
Pacific J. Math. \textbf{11} (1961), 165--174.

\bibitem{Frenck}
G. Frenck,
\emph{The action of the mapping class group on metrics of positive scalar curvature},
Math. Ann. \textbf{382} (2022), 1143--1180.

\bibitem{GorLyt}
C. Gorodski and A. Lytchak,
\emph{Isometric actions on spheres with an orbifold quotient},
Math. Ann. \textbf{365} (2016), 1041--1067.

\bibitem{GreeneWu}
R. E. Greene and H. Wu,
\emph{$C^\infty$ approximations of convex, subharmonic, and plurisubharmonic functions},
Ann. Sci. Éc. Norm. Supér. (4) \textbf{12} (1979), 47--84.

\bibitem{Gromoll}
D. Gromoll,
\emph{Differenzierbare Strukturen und Metriken positiver Krümmung auf Sphären},
Math. Ann. \textbf{164} (1966), 353--371.

\bibitem{Ham3}
R.~S. Hamilton,
\emph{Three-manifolds with positive Ricci curvature},
J. Differential Geom. \textbf{17} (1982), 255--306.

\bibitem{Ham2}
R.~S. Hamilton, \emph{The Ricci flow on surfaces},
in Mathematics and General Relativity, Contemp. Math., vol.~71,
Amer. Math. Soc., Providence, RI, 1988, pp.~237--262.

\bibitem{HangWang}
F. Hang and X. Wang,
\emph{Vanishing sectional curvature on the boundary and a conjecture of
Schroeder and Strake}, Pacific J. Math. \textbf{232} (2007), 283--287.

\bibitem{Hitchin}
N. Hitchin, \emph{Harmonic spinors},
Adv. Math. \textbf{14} (1974), 1--55.

\bibitem{HopkinsHovey}
M. J. Hopkins and M. A. Hovey,
\emph{Spin cobordism determines real $K$-theory},
Math. Z. \textbf{210} (1992), 181--196.

\bibitem{Ichida}
R. Ichida, \emph{Riemannian manifolds with compact boundary},
Yokohama Math. J. \textbf{29} (1981), 169--177.

\bibitem{Kasue}
A. Kasue,
\emph{Ricci curvature, geodesics and some geometric properties of
Riemannian manifolds with boundary},
J. Math. Soc. Japan \textbf{35} (1983), 117--131.

\bibitem{KM}
M. A. Kervaire and J. W. Milnor,
\emph{Groups of homotopy spheres. I},
Ann. of Math. (2) \textbf{77} (1963), 504--537.

\bibitem{Koiso}
N. Koiso, \emph{Hypersurfaces of Einstein manifolds},
Ann. Sci. \'Ec. Norm. Sup\'er. (4) \textbf{14} (1981), 433--443.

\bibitem{LLY}
K. Liu, Z. Liu, and S.-T. Yau,
\emph{Strongly positively curved homotopy spheres from quaternionic gluing},
preprint, \href{https://arxiv.org/abs/2612.01142v1}{arXiv:2612.01142v1} (2026).

\bibitem{Milnor}
J. Milnor, \emph{Lectures on the \(h\)-cobordism theorem},
notes by L. Siebenmann and J. Sondow,
Princeton University Press, Princeton, NJ, 1965.

\bibitem{Perelman}
G. Perelman,
\emph{Proof of the soul conjecture of Cheeger and Gromoll},
J. Differential Geom. \textbf{40} (1994), 209--212.

\bibitem{PT}
P. Petersen and T. Tao,
\emph{Classification of almost quarter-pinched manifolds},
Proc. Amer. Math. Soc. \textbf{137} (2009), 2437--2440.

\bibitem{PetruninTuschmann}
A. Petrunin and W. Tuschmann,
\emph{Diffeomorphism finiteness, positive pinching, and second homotopy},
Geom. Funct. Anal. \textbf{9} (1999), 736--774.

\bibitem{RodriguezVazquez}
A. Rodr\'iguez-V\'azquez,
\emph{Totally geodesic submanifolds and curvature},
lecture notes, September 19, 2024,
\href{https://nesinkoyleri.org/wp-content/uploads/2024/09/alberto-2024.pdf}{author's notes}.

\bibitem{RosenbergStolz}
J. Rosenberg and S. Stolz,
\emph{Metrics of positive scalar curvature and connections with surgery},
in Surveys on Surgery Theory, Vol.~2, Ann. of Math. Stud. 149,
Princeton University Press, Princeton, NJ, 2001, pp.~353--386.

\bibitem{Stolz}
S. Stolz,
\emph{Simply connected manifolds of positive scalar curvature},
Ann. of Math. (2) \textbf{136} (1992), 511--540.

\bibitem{Wu}
H. Wu, \emph{Manifolds of partially positive curvature},
Indiana Univ. Math. J. \textbf{36} (1987), 525--548.
\end{thebibliography}
\end{document}